\documentclass{article}

\usepackage[english]{babel}
\usepackage{csquotes}

\usepackage[letterpaper,top=2cm,bottom=2cm,left=3cm,right=3cm,marginparwidth=1.75cm]{geometry}

\usepackage{amsmath, mathtools}
\usepackage{amsthm}
\usepackage{amsfonts}
\usepackage{amssymb}
\usepackage{bbm}
\usepackage{stmaryrd}
\usepackage{graphicx}
\usepackage[colorlinks=true, allcolors=blue, breaklinks]{hyperref}
\usepackage[hyperpageref]{backref}
\usepackage{pdfpages}
\usepackage{comment}
\usepackage{dsfont}
\usepackage{ulem}
\usepackage{caption, subcaption}
\mathtoolsset{showonlyrefs}

\newcommand{\eps}{\varepsilon}
\newcommand{\weps}{\widetilde{\varepsilon}}

\newcommand{\pn}{{\scriptscriptstyle (n)}}

\theoremstyle{plain}

\newtheorem{lemma}{Lemma}[section] 
\newtheorem{theorem}[lemma]{Theorem}

\newtheorem{definition}[lemma]{Definition}
\newtheorem{remark}[lemma]{Remark}

\newcommand{\E}{\mathbb{E}}
\newcommand{\tin}{t^\pn_i}
\newcommand{\1}{\mathbbm{1}} 
\newcommand{\EE}[1]{\mathbb{E} \left[ #1 \right]}
\newcommand{\pp}[1]{\mathbb{P} \left( #1 \right)}

\newtheorem{Assumption}{Assumption}[section]

\newcommand{\mP}{\mathbb{P}}
\newcommand{\N}{\mathbb{N}}
\newcommand{\R}{\mathbb{R}}

\newcommand{\Lc}{\mathcal{L}}

\newcommand{\T}{\mathcal{T}}
\newcommand{\I}{\mathbf{\mathfrak{i}}}
\newcommand{\olambda}{\overline{\lambda}}

\title{Limiting sizes of supercritical branching populations in the power law mutation regime on a general finite trait space}
\author{Vianney Brouard\thanks{Department of Mathematical Sciences, University of Bath, Claverton Down, Bath, BA2 7AY, United Kingdom; E-mail: vb632@bath.ac.uk},~
Hélène Leman \thanks{Université de Lorraine, CNRS, Inria, IECL, F-54000 Nancy, France; E-mail: helene.leman@inria.fr}}

\begin{document}
\maketitle

\begin{abstract}
We consider an individual-based model of a cell population in which cells divide, die, and mutate along the edges of a finite directed graph. The process starts from a single wild-type cell. Motivated by typical parameter values in cancer cell populations, we study the model in the power-law mutation regime, parametrized by a scaling parameter $n$.

We establish first-order asymptotics of the time evolution of each mutant subpopulation size on the $\log n$ time scale. Going beyond the commonly studied stochastic exponent, which captures only the asymptotic power of $n$ governing population sizes, we identify an additional, potentially non-integer power of $\log n$ and, more importantly, characterize the asymptotic randomness. In addition to the stochasticity arising from the long-time asymptotics of the wild-type population, each successive selective mutation along a mutational pathway introduces a new source of asymptotic randomness governed by a non-integrable stable law. Although these elementary sources of randomness are mutually independent, the contributions of distinct mutational pathways are generally dependent, as they inherit common sources of randomness from their shared mutational histories. Our results identify the mutational pathways contributing to the first-order asymptotics and fully characterize the dependence structure between their contributions. To the best of our knowledge, this is the first process-level convergence result establishing the emergence of the stable laws arising in the long-time asymptotics of the Luria--Delbrück distribution directly from a fully stochastic individual-based model on a general mutational graph.

Our proof relies on a combination of probabilistic tools designed to overcome three major mathematical difficulties: the dependence structure between the asymptotic contributions of mutational pathways, the asymptotic non-integrability of the system and the diverging number of mutant lineages contributing to the growth of a selective trait. The latter difficulty is particularly subtle, as the emergence times of these lineages collapse to a single point on the $\log n$ time scale, making a finer temporal analysis essential to capture their collective contribution.
\end{abstract}

\textbf{MSC2020 subject classifications:} 60J80, 60J27, 60F99, 92D15, 92D25


\section{Introduction}
\label{Introduction}
Cancer is a genetic disease that results from accumulation of subsequent \textit{driver} mutations in a previously healthy cell. They trigger activation of oncogenes conferring a \textit{selective} growth advantage to tumor cells \cite{vogelstein2004cancer} resulting in abnormal growth. For that reason, we call them \textit{selective mutations} in the following. Other mutations called \textit{neutral} are also present in cancer evolution. Contrary to the selective ones, they do not provide any selective advantage to the growing cancer population but are retained because they are necessary mutations to later obtain a selective one, such as inactivation of the first copy of a tumor suppressor gene. The number of selective mutations triggering cancer formation is heterogeneous across cancer types. Hence, some of the key questions in cancer research involve uncovering the identities, the number, the order and the effects of specific selective mutations on tumorigenesis. In the present paper, we investigate a simple model of carcinogenesis within a finite genetic space with selective mutations.

\paragraph{Model description.} We consider a population of cells characterized by a phenotypic trait, where the trait space, denoted $V$, is finite. For all $v \in V$, we denote by $Z_{v}$ the number of cells of trait $v$ in the population. We denote the \textit{wild-type cells} by trait $0 \in V$ and all cells with trait $v \in V\backslash\{0\}$ are called \textit{mutant cells}. We assume 
\begin{align}
    \forall v \in V, Z_{v}(0)=\1_{\{v=0\}}, \text{ almost surely.}
\end{align}
The population dynamics follows a continuous-time branching process on $(\mathbb{N}_{0})^{V}$. More precisely, cells divide into two daughter cells and die with rates depending only on their phenotypic trait. The birth, death and growth rate functions are respectively
\begin{align}
    &\alpha : V \longrightarrow \mathbb{R}^{+}, \beta : V \longrightarrow \mathbb{R}^{+} \text{ and } \lambda:=\alpha-\beta.
\end{align}
We use the words “division" and “birth" synonymously. During a division event of a cell of trait $v \in V$, one, and only one, daughter cell may mutate. The mutation landscape across phenotypic traits is encoded via a directed graph structure $G=(V,E)$ on the trait space, where $E\subset \{(v,u), \forall v,u \in V^{2}\}$ is a set of ordered pairs over $V$. In addition, we assume that there is no self-loop or multiple edges in the graph, i.e. for all $v \in V$, $(v,v) \cap E=\emptyset$, and for all $u,v \in V^2, \,  \vert \{e \in E: e=(u,v)\} \vert \leq 1$. Without lack of generality, we assume that there exists a path from $0$ to $v$ within $E$. Hence, $G$ represents a finite directed graph without self-loops or multiple edges, with each vertex belonging to the connected component of $0$. Directed mutation from trait $u$ to trait $v$ is possible if and only if $(u,v) \in E$. Let $\mu: E \longrightarrow [0,1]$ be a mutation kernel satisfying 
\begin{align}
\label{total mutation proba}
    \forall u \in V, \, \overline{\mu}(u):=\sum_{v\in V: (u,v) \in E}\mu(u,v)\leq 1.
\end{align}
One of the two daughter cells mutates from its mother trait $u$ to trait $v$ with probability $\mu(u,v)$, meaning that $\overline{\mu}(u)$ is the total mutation probability during a division event of a cell of trait $u$. Notice that backward mutations are permitted in this model, potentially creating cycles in the graph $G$. Finally, the exact transition rates from a state $z=(z_v)_{v \in V} \in \mathbb{N}_{0}^{V}$ of the process $(Z_v)_{v\in V}$ are
\begin{align}
\label{processus markov tableau des taux}
z \mapsto 
\left\{ 
\begin{array}{l l l} 
&z-\delta_{v}, \mbox{ at rate } z_{v} \beta(v), \\ 
&z+\delta_{v}, \mbox{ at rate } z_{v}\alpha(v)\left(1-\overline{\mu}(v)\right)+\underset{u \in V: (u,v) \in E}{\sum} z_{u}\alpha(u)\mu(u,v),
\end{array} 
\right.
\end{align}
where $\forall v \in V, \, \delta_{v}=\left(\1_{\{u=v\}}\right)_{u \in V}$. Throughout the paper, the growth rate of the wild-type $\lambda(0)$ is assumed to be strictly positive, to ensure that the wild-type subpopulation survives with positive probability. This formalism corresponds to that found in \cite{brouard2025genetic}, except that only one of the daughter cells may mutate at the time of division, unlike the model described in \cite{brouard2025genetic} where the two daughter cells may mutate independently. This modification is not essential and serves merely to avoid cumbersome notation, see Remark \ref{RemarK post theorem} for more details.

We aim to capture the time dynamics of the genetic composition of a cell population during carcinogenesis. Tumors are typically detected when they reach a large size of cells, around $10^9$ cells. On the contrary, the mutation rates per base pair per cell division are small, generally estimated to be of order $10^{-9}$, see \cite{jones2008comparative,bozic2014timing}. Hence, we will study our process in the \textit{power law mutation regime}. More precisely, we use a parameter $n \in \mathbb{N}$ to quantify both the decrease of the mutation probabilities, expressed as a negative power of $n$, and the typical population size, expressed as a positive power of $n$, at which we are interested in understanding the genetic composition. 

To be more precise, let $L:=\{\ell(u,v)>0, \,  \forall (u,v) \in E\}$ be a set of strictly positive \textit{labels} on the edges of the graph $G$. We introduce a sequence of models $\big(\big(Z_{v}^{(n)}\big)_{v \in V}\big)_{n \in \N}$, where for each $n \in \mathbb{N}$, $(Z_v^{(n)})_{v \in V}$ follows the process described above with the mutation kernel $\mu^{(n)}:E \longrightarrow [0,1]$ satisfying
\begin{equation}
\label{mutation label regime}
    \forall (u,v) \in E, \, n^{\ell(u,v)} \mu^{(n)}(u,v) \longrightarrow \mu(u,n)\geq 0, \quad \text{ as } n \to \infty.
\end{equation}
We are interested in understanding the mutant population sizes at large times. More precisely, the cell population will be studied on the deterministic time scale $t \mapsto t \log n$, which is the typical time scale for birth and death branching processes to reach power of $n$ sizes.

\paragraph{Motivations and literature.} This regime was first introduced by Durrett and Mayberry in the seminal paper \cite{durrett2011traveling} in a context of population genetics. This approach has opened an active and dynamic line of research \cite{smadi2017effect, cheek2018mutation, bovier2019crossing, cheek2020genetic, champagnat2021stochastic, coquille2021stochastic, esser2024general,blath2021stochastic, paul2023canonical, gamblin2023bottlenecks, esser2025effective, esser2025crossing, brouard2025genetic, costa2026eco} studying diverse biological frameworks ranging from adaptive dynamics, horizontal gene transfer, dormancy, evolutionary suicide, population bottlenecks, fitness-valley crossing, fluctuations assays and Lotka-Volterra dynamic. We emphasise that this regime differs from the classical \textit{rare mutations limit}, which is generally studied in the context of adaptive dynamics to separate evolutionary and ecological scales, where $n$ represents the carrying capacity of the system (a good proxy for total population size) and where the mutation probabilities $\mu^{(n)}$ typically scale as $ e^{-Cn} \ll\mu^{(n)}\ll\frac{1}{n \log(n)}$, for some constant $C>0$; see \cite{champagnat2006microscopic,champagnat2006unifying} for instance.

In adaptive dynamics under the power law mutation regime, several mutant populations can now coexist and compete for fixation — a phenomenon known as \textit{clonal interference} — compared to the rare mutation regime. The macroscopic evolution is therefore influenced by the interactions of the mesoscopic mutant subpopulations. The key mathematical innovation in this context is the introduction of \textit{stochastic exponents} (or \textit{stochastic Hopf--Cole transforms}), which record population sizes through their leading powers of $n$ on the $\log n$ time scale. For a trait $v \in V$, they are defined by
\begin{align}\label{stochastic exponent}
H_v^{(n)}(t)
:=\frac{\log\!\left(1+Z_v^\pn(t\log n)\right)}{\log n}
\iff
Z_v^\pn(t\log n)=n^{H_v^\pn(t)}-1.
\end{align}
Their large-population limit ($n \to \infty$) admits a deterministic description through a system of continuous, piecewise-linear trajectories governed by explicit slope-update rules \cite{coquille2021stochastic}. They account for changes in the resident population, for the emergence or disappearance of mutant traits, and for mutation-driven growth rate increases. The main mathematical technique consists of approximating mutant populations by branching processes with immigration while they are competing for invasion. 

The present work studies directly branching processes in the power law mutation regime, neglecting any interactions between individuals. However, we obtain a much more precise asymptotic description compared to their leading-order given by the stochastic exponent, as we capture additional power of log n scaling factors, and more importantly we characterize the asymptotic randomness of all mutant populations.

In \cite{brouard2025genetic}, the first author of the present
paper studied the case of \textit{neutral} and
\textit{deleterious} cancer evolution, i.e.
$\lambda(v) \leq \lambda(0)$ for all $v \in V$.
The first author developed a martingale approach specifically
tailored to capturing the asymptotic stochasticity of the size of all mutant populations in this mutation regime. Surprisingly, the limiting randomness of
the whole system originates solely from the long-time asymptotic of the \textit{primary population}, the subpopulation of wild-type cells consisted of all cells that have no mutants in their ancestry tracing back to the initial cell. It was also pointed out in \cite[Remark 2.8, point 4]{brouard2025genetic} that the presence of selective mutations -- i.e. when there exists $v \in V$ such that $\lambda(v) > \lambda(0)$ --
poses substantial mathematical challenges, as the martingale technique
developed therein no longer suffices.

The present paper addresses the more general setting that includes selective cancer evolution. This inclusion gives rise to
qualitatively different probabilistic phenomena compared to \cite{brouard2025genetic}. First, selective mutations fundamentally alter the asymptotic stochastic structure of the branching system: each successive selective mutation along a mutational pathway introduces a new, independent source of asymptotic randomness governed by a non-integrable stable law. Second, selective mutations induce an amplification mechanism for the logarithmic exponents, which are no longer simply determined by the number of neutral mutations along a pathway and may now take non-integer values. Third, selective mutations affect the very structure of the \textit{evolutionary pathways}, i.e. the set of mutational pathways contributing to the first-order asymptotics. Unlike in the setting of neutral and deleterious cancer evolution, this set may now evolve over time. Our main result, Theorem \ref{Theorem: general finite graph}, provides a precise first-order asymptotic description of the dynamics of the mutant subpopulations by establishing the
convergence in probability of their suitably rescaled sizes, uniformly over appropriate compact time intervals. We state an informal version of this theorem below.

\paragraph{Informal version of Theorem
\ref{Theorem: general finite graph}.}
Let $v \in V \backslash \{0\}$. Many mutational pathways from the wild-type may lead to mutant trait $v$. Consequently, to understand the asymptotic growth of the mutant subpopulation of trait $v$, we first need to identify which of these mutational pathways are evolutionary pathways. However, since several mutational pathways may contribute simultaneously, we also need to understand the dependence structure between their respective contributions. Indeed, we show that the asymptotic randomness arising from the contribution along a mutational pathway is expressed as a functional of independent random variables originating from the long-time asymptotics of the primary population $Z_{(0)}^\infty$, and from the successive selective mutations along the pathway. Thus, beyond the common source of randomness $Z_{(0)}^\infty$, two mutational pathways share sources of asymptotic randomness whenever their common initial sub-path from the wild-type contains at least one selective mutation.

To describe this dependence structure, we introduce a
natural tree $\T_v$ associated with the walks in $G$ from
the wild-type to trait $v$; see Definition
\ref{Def: tree of correlations}. More precisely, each
root-to-leaf branch of the tree represents one of these
walks, with its leaf corresponding to trait $v$.
A common initial sub-walk of two walks in $G$ is thus
represented in $\T_v$ by the common initial segment of
their corresponding branches. A natural notion of selective traits arises in $\T_v$,
whose set is denoted by $S(\T_v)$. To each selective
trait $w \in S(\T_v)$, we associate an $\alpha_w$-stable
random variable $X_w$, with explicit parameters and in particular with an explicit stability index
$\alpha_w < 1$, making $X_w$ non-integrable. Moreover, the random variables
$Z_{(0)}^\infty$ and $(X_w)_{w \in S(\T_v)}$ are mutually independent.

The dependence between the contributions of distinct
mutational pathways is thus naturally encoded by the
tree structure: whenever two branches share a selective
trait $w$ along their common initial segment, their
respective contributions involve the same stable random
variable $X_w$. Finally, the first-order asymptotics of the
mutant subpopulation size of trait $v$ are obtained by
summing the contributions of all the branches of the tree.

We prove a convergence in probability for the mutant subpopulation size $Z_v^{(n)}$ rescaled by its typical size $n^{h_v(t)} \log^{\theta_v(t)}n$, where $h_v(t)>0$ and $\theta_v(t) \geq 0$ are explicit functions, uniformly on a collection of non-overlapping intervals $U_v$, after the emergence time $t(v)>0$, in the $\log n$ time scale. We denote the set of evolutionary pathways at time $t$ (in the $\log n$ time scale) by $\widetilde{\Gamma}_v^*(t)$. Our main theorem writes informally as
\begin{theorem}[Informal version of Theorem \ref{Theorem: general finite graph}]\label{informal main result}
    Let $\olambda(u)$ be the maximum of $\lambda$ over an evolutionary pathway $u \in \widetilde{\Gamma}_v^*(t)$. We can explicit some deterministic polynomial functions $P_u$ for any $u \in \widetilde{\Gamma}_v^*(t)$, such that 
    \begin{align}
        &\Big( \frac{Z_v^\pn ((t(v)+t) \log n)}{n^{h_v(t)} \log^{\theta_v(t)}n}\Big)_{t \in U_v} \underset{n \to \infty}{\longrightarrow}\Big(\sum_{u\in \widetilde{\Gamma}_v^*(t)} \Big( (Z_{(0)}^\infty)^{\frac{1}{\lambda(0)}} \prod_{w \in S(\T_v) \cap u}  X_w^{\frac{1}{\lambda(w)}}\Big)^{\olambda(u)} P_u(t(v)+t) \Big)_{t \in U_v}
    \end{align}
    in probability in $L^\infty (U_v)$.
\end{theorem}

\paragraph{Contributions.} While the stochastic exponent \eqref{stochastic exponent} captures only the leading power of $n$, i.e. $h_v(t)$, our result also identifies an explicit logarithmic correction $\log^{\theta_v(t)} n$ and the limiting randomness arising both from the long time asymptotics of the primary population $Z_{(0)}^\infty$ and the subsequent selective mutations $(X_w)_{w \in S(\T_v) \cap \Gamma_v^*(t)}$. Crucially, the logarithmic correction allows us to identify and quantify the contributions of the evolutionary pathways: only paths maximizing first the power of $n$, and then the power of $\log n$, contribute asymptotically. In particular, the set of evolutionary pathways may vary with time, unlike in the neutral and deleterious cancer evolution setting. This provides a substantially finer characterization of cancer formation.

In particular, to the best of our knowledge, this is the first process-level convergence result establishing the emergence of the stable laws arising in the long-time asymptotics of the Luria--Delbrück distribution directly from a fully stochastic individual-based model on a general mutational graph, suggested by cancer data and fluctuation assays in microbiology \cite{nicholson2023sequential, zhang2024accumulation}. This heavy-tailed behavior reflects the dominant contribution of the rare events of very early selective mutations to the asymptotic randomness of mutant population sizes. We provide more details in Section \ref{Section: Luria-Delbrück} on the natural connections of our result with the Luria-Delbrück distribution in the large population/long time asymptotics. 

There are two main mathematical difficulties arising from the selective mutations. First, the absence of asymptotic finite first moments due to the $\alpha-$stable distributions makes it particularly difficult to propagate the asymptotic analysis from one mutant population to subsequent mutant populations. Moreover, the limiting behavior of a selective mutant trait is shaped by an asymptotically infinite number of lineages whose emergence times all collapse to a single point on the logarithmic time scale $\log n$, making a finer temporal analysis essential to capture their collective contribution. We provide more details about this behavior of the model after Theorem \ref{Theorem: general finite graph}. We overcome mathematically these obstacles by combining several probabilistic techniques all together: truncating early mutation events, proving new Luria–Delbrück-type convergence arguments \cite{cheek2018mutation,cheek2020genetic}, and developing suitable couplings, martingale and Fourier-transform methods.

\section{Main results and biological interpretations}

Before introducing some definitions and notation, we provide some heuristics in the next section. 

\subsection{Heuristics} \label{Section: First Heuristics}

\begin{figure}[ht!]
\centering
\includegraphics[width=0.55 \linewidth]{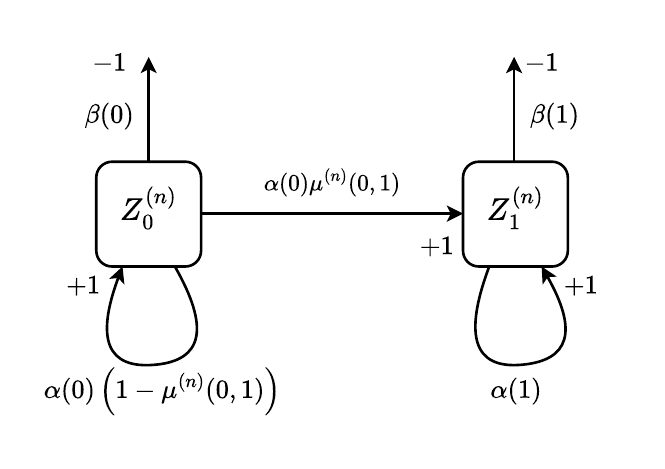}\caption{Graphical representation of the model with two traits and without backward mutation}
\label{Figures:Two_Trait_Representation}
\end{figure}

\begin{figure}[ht!]
\centering
\includegraphics[width=0.6 \linewidth]{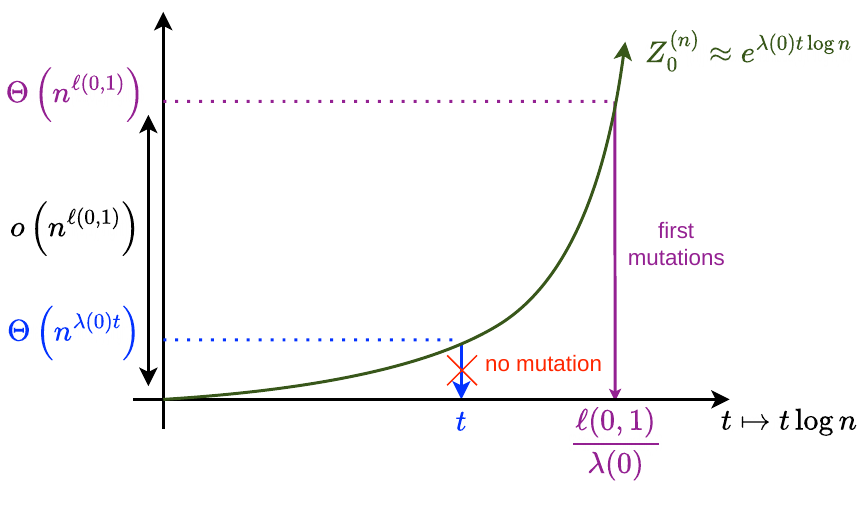}\caption{Heuristics for the first-occurrence time of mutant cells}
\label{Figure: Heuristic_Emergence_Time}
\end{figure}

\begin{figure}[ht!]
\centering
\includegraphics[width=0.9 \linewidth]{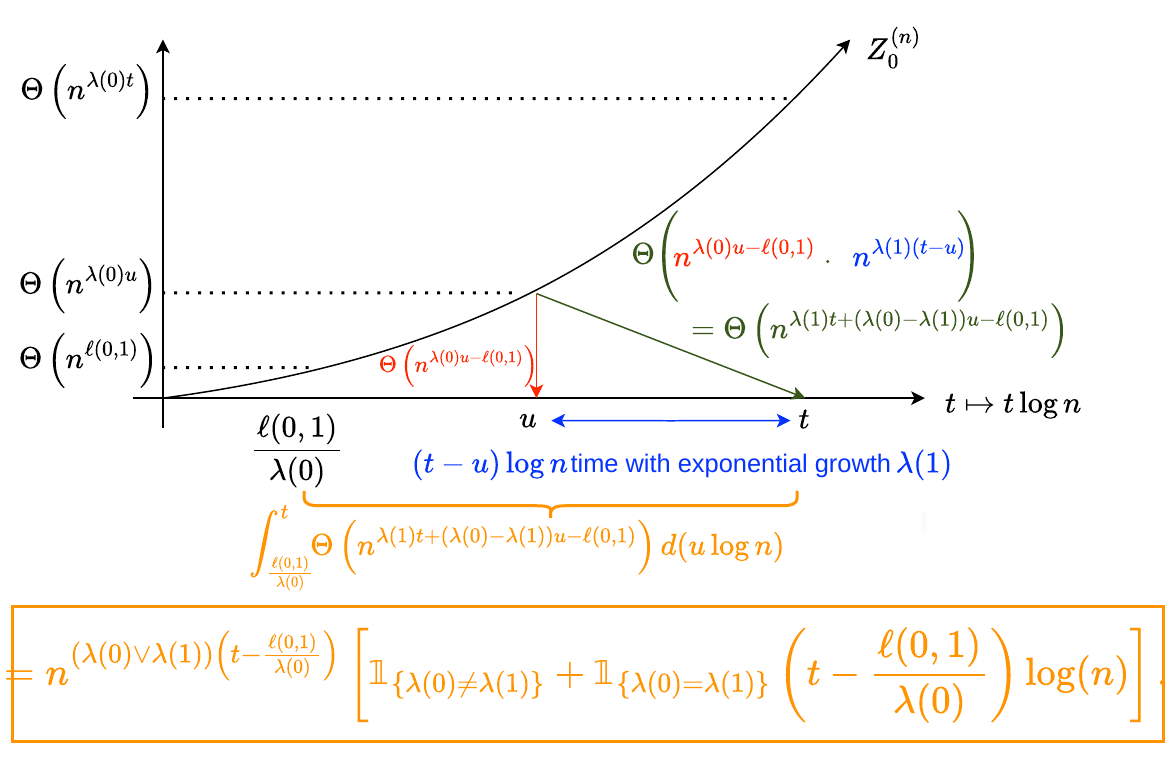}\caption{Heuristics for the size of the mutant subpopulation after time $\frac{\ell(0,1)}{\lambda(0)} \log n$}
\label{Figure: schema taille pop}
\end{figure}

We consider the simplest possible graph: a wild-type and a mutant population where only mutations from wild-type to mutant cells are considered. Specifically, we consider the graph $(V,E,L)=\left(\{0,1\}, \{(0,1)\},\{\ell(0,1)\}\right)$, as illustrated in Figure \ref{Figures:Two_Trait_Representation}. We provide heuristics on this simple graph for the first-order asymptotics of the mutant population. Then, we use these heuristics as an elementary building block for developing heuristics on a path graph representing a mutational pathway. However, we do not develop the case of a general finite directed graph. We refer to Section \ref{Section: Second Heuristics} for heuristics on the asymptotic stochasticity arising from selective mutations.
\paragraph{Heuristics on the two traits model.} In the power law mutation regime, the intrinsic birth and death rates of the wild-type subpopulation are $\alpha(0)\left(1-\mu^{(n)}(0,1)\right)$ and $\beta(0)$ respectively. Since the mutation probability $\mu^\pn(0,1)$ converges to $0$, the natural martingale associated to $Z_{0}^{(n)}$ asymptotically behaves like that of a birth and death process with rates $\alpha(0)$ and $\beta(0)$; see Lemma \ref{Lem:control primary pop}. Hence, we approximate the growth of the wild-type population as an exponential growth with parameter $\lambda(0)$. Then, conditioned on survival, at time $t \log n$, its size is of order $\Theta\left(n^{ \lambda(0) t}\right)$, where we use the standard Landau notation for $\Theta$. Consequently, the natural time to wait before observing any mutations is $\frac{\ell(0,1)}{\lambda(0)} \log n$. Indeed, with a mutation probability $\mu^\pn(0,1)$ scaling as $n^{-\ell(0,1)}$, the total mutation probability up to time $t \log n$ scales as 
\begin{align} \label{Eq: Heuristics time mutation occurence}
    \int_0^{t} n^{ \lambda(0) u}n^{-\ell(0,1)}d\big{(}u\log n\big{)}=\frac{n^{-\ell(0,1)}}{\lambda(0)}\left(n^{\lambda(0) t}-1\right)
\end{align}
which starts to be of order $1$ for $t \geq \frac{\ell(0,1)}{\lambda(0)}$. This is formalized by D. Cheek and T. Antal in \cite{cheek2018mutation, cheek2020genetic}. An illustration is provided in Figure \ref{Figure: Heuristic_Emergence_Time}. 
Now we derive some heuristics for the size of the mutant subpopulation at time $t \log n$ for $t \geq \frac{\ell(0,1)}{\lambda(0)}$. For any $\frac{\ell(0,1)}{\lambda(0)} \leq u \leq t$, the number of new mutations generated at time $u\log n$ scales as $\Theta \big(\exp\big{(}\lambda(0)\big(u-\frac{\ell(0,1)}{\lambda(0)}\big)\log n\big{)}\big)$. The remaining time for these new mutant cells to grow exponentially at rate $\lambda(1)$ until time $t \log n$ is $(t-u) \log n$. This implies that their lineages reach a total size at time $t \log n$ of order 
\begin{align}
\label{size order mut pop}
    \Theta \Big{(}\exp \Big{(}\left[\lambda(1)t+(\lambda(0)-\lambda(1))u-\ell(0,1)\right]\log n\Big{)}\Big{)}.
\end{align}
Three scenarios are then possible depending on the values of $\lambda(0)$ and $\lambda(1)$:
\begin{itemize}
    \item If $\lambda(1)<\lambda(0)$: \eqref{size order mut pop} is maximized for $u=t$ and equals $n^{\lambda(0) t-\ell(0,1)}$. Therefore, the size of the mutant population is overwhelmingly represented by the mutation generated at time $t \log n$. In other words, its dynamics is driven by mutations from the wild-type population rather than by its inherent growth. More precisely, its size order at time $t \log n$ is determined by the mutations generated at that time -- and so is of order $n^{ \lambda(0)t-\ell(0,1)}$ -- and not by the lineages arising from mutations at earlier times $u < t$. We call these mutations \textit{deleterious}.
    \item If $\lambda(1)=\lambda(0)$: \eqref{size order mut pop} becomes independent of $u$ and now equals $\Theta\left(n^{\lambda(0)t-\ell(0,1)}\right)$ for any $\frac{\ell(0,1)}{\lambda(0)} \leq u \leq t$. This indicates that lineages of mutant cells generated from mutations at any time between $\frac{\ell(0,1)}{\lambda(0)} \log n$ and $t \log n$ have the same order of size at time $t \log n$. In other words, there is a perfect balance in the dynamics of the mutant subpopulation between the contributions of mutations and its intrinsic growth. This is a natural consequence of assuming $\lambda(1)=\lambda(0)$. The total size of the mutant subpopulation at time $t \log n$ is obtained by integrating the contribution of all lineages resulting from mutational events over the time $u \log n,$ for $\frac{\ell(0,1)}{\lambda(0)} \leq u \leq t$. This gives exactly the order $\Theta\left( \big(t-\frac{\ell(0,1)}{\lambda(0)}\big) \log(n) n^{\lambda(0)t-\ell(0,1)}\right)$. We call these mutations \textit{neutral}.
    \item If $\lambda(1)>\lambda(0)$: \eqref{size order mut pop} is maximized for $u=\frac{\ell(0,1)}{\lambda(0)}$ and equals $\Theta \big(n^{\lambda(1)\big(t- \frac{\ell(0,1)}{\lambda(0)}\big)}\big)$. The size of the mutant population at time $t \log n$ is given by the contribution of the mutant lineages generated at time $\frac{\ell(0,1)}{\lambda(0)} \log n$. Hence, the inherent growth of the mutant population overcomes the mutation influx from the wild-type population. We call these mutations \textit{selective}. 
\end{itemize}
Consequently, for this simple graph, the size of the mutant population after time $t \log n$ scales as
\begin{align}
\label{Equation: heuristic size mutant pop}
    \Theta\Big{(}n^{(\lambda(0) \vee \lambda(1)) \big(t-\frac{\ell(0,1)}{\lambda(0)} \big)}\left[\1_{\{\lambda(0)\neq \lambda(1)\}}+\1_{\{\lambda(0)=\lambda(1)\}}\Big(t-\frac{\ell(0,1)}{\lambda(0)}\Big)\log n\right]\Big{)}.
\end{align}
The mutant subpopulation exhibits exponential growth at rate $\lambda(0) \vee \lambda(1)$ after time $\frac{\ell(0,1)}{\lambda(0)} \log n$, as indicated by the factor $n^{(\lambda(0) \vee \lambda(1)) \big(t-\frac{\ell(0,1)}{\lambda(0)} \big)}$. An illustration of this heuristic can be found in Figure \ref{Figure: schema taille pop}, which visually represents the growth dynamics of the mutant population over time.

\paragraph{Heuristics on a path graph.} The heuristics developed on this simple graph can serve as an elementary building block for deriving heuristics on a path graph, representing a mutational pathway leading to a mutant trait $v \in V \backslash \{0\}$. Indeed, the previous heuristics concerning the time $\frac{\ell(0,1)}{\lambda(0)} \log n$ required for mutations to occur \eqref{Eq: Heuristics time mutation occurence}, the subsequent exponential growth at rate $\lambda(0) \vee \lambda(1)$, and the additional multiplicative $\log n$ factor in the case of a neutral mutation \eqref{Equation: heuristic size mutant pop}, can be iteratively applied along a path graph $G=(\N_0, \{(i,i+1): i \in \N_0\})$.

In this latter case, for any $v \in \N_0$, we denote by $\olambda(v):=\max_{0 \leq j \leq v}\lambda(j)$ the maximal growth rate encountered along the path up to trait $v$. The sum of the labels of the edges along this path is referred to as its \textit{length}. On the $\log n$ time scale, the typical time $t(v)$ at which the first cell of trait $v \in \N$ appears along this path graph is thus given, to leading order, by $ t(v)=\sum_{j=0}^{v-1}\frac{\ell(j,j+1)}{\olambda(j)}.$ This formula admits a natural interpretation as the arrival time of a walker traveling along the path. The walker starts at vertex $0$ at time $0$ with an initial speed $\lambda(0)$, and the label of each edge represents the distance to be traveled along that edge. Whenever the walker reaches a new vertex, it updates its speed to the maximum of its current speed and the growth rate associated with that vertex.

After time $t(v)\log n$, the mutant subpopulation of trait $v$ grows exponentially at the effective rate $\olambda(v)$. To determine the order of magnitude of its size, however, we also need to account for the multiplicative powers of $\log n$. The heuristics leading to \eqref{Equation: heuristic size mutant pop} show how such a factor arises in the case of a neutral mutation. There is, however, an additional mechanism that cannot be captured directly by these elementary heuristics: the amplification of previously accumulated logarithmic factors upon the occurrence of a selective mutation. To illustrate this mechanism, assume that the mutation leading to trait $v$ is the first selective mutation along the path and that $i$ neutral mutations have occurred before reaching trait $v$. At time $(t(v-1)+t)\log n$, the subpopulation of trait $v-1$ is then of order $n^{\olambda(v-1)t}\log^i n$. The typical additional time $s$, in the original time scale, required for this subpopulation to reach a size of order $n^{\ell(v-1,v)}$ is obtained by solving
\begin{align}
    &e^{\olambda(v-1)s}\log^i n=n^{\ell(v-1,v)} \iff s=\frac{\ell(v-1,v)}{\olambda(v-1)}\log n -\frac{i}{\olambda(v-1)}\log\log n.
\end{align}
Thus, the logarithmic factors accumulated through previous neutral mutations induce a $\log\log n$ correction to the mutation occurrence time: the first cells of trait $v$ typically appear earlier than predicted by the leading-order approximation $t(v)\log n$. Consequently, at time $(t(v)+t)\log n$, the mutant cells of trait $v$ generated around time $t(v)\log n-\frac{i}{\olambda(v-1)}\log\log n$ have an additional $\frac{i}{\olambda(v-1)}\log\log n$ units of time to grow exponentially at rate $\olambda(v)=\lambda(v)$. The resulting order of magnitude of the mutant subpopulation size is therefore
\begin{align}
    &\Theta \Big(\exp\Big(\lambda(v)\Big(t\log n+\frac{i}{\olambda(v-1)}\log\log n\Big)\Big)\Big)=\Theta\Big( n^{\lambda(v)t}\log^{\frac{\lambda(v)}{\olambda(v-1)}i}n \Big).
\end{align}
In other words, the selective mutation amplifies the power of $\log n$ inherited from the preceding neutral mutations by a factor $\frac{\lambda(v)}{\olambda(v-1)}>1$. More generally, denoting by $\theta(v)$ the exponent of the multiplicative $\log n$ factor associated with trait $v$, the above heuristics can be summarized through the following recursion
\begin{align}
    \theta(v+1)=
    \begin{cases}
        \theta(v),
        & \text{if } \lambda(v+1)<\olambda(v), \\[5pt]
        \theta(v)+1,
        & \text{if } \lambda(v+1)=\olambda(v), \\[5pt]
        \displaystyle
        \frac{\lambda(v+1)}{\olambda(v)}\theta(v),
        & \text{if } \lambda(v+1)>\olambda(v).
    \end{cases}
\end{align}
Iterating this identity, starting from $\theta(0)=0$, we obtain
\begin{align}
    \theta(v)=\olambda(v)\sum_{j=0}^{v-1}\frac{1}{\olambda(j)}\1_{\{\lambda(j+1)=\olambda(j)\}}.
\end{align}
Summing up, the size of the mutant population $t \log n$ time after $t(v) \log n$ scales as $\Theta (n^{\olambda(v) t} \log^{\theta(v)} n)$.

\subsection{Notation} \label{Section: Notation}
Throughout what follows, all processes and random variables are defined on the same filtered probability space $(\Omega,\mathcal{F},(\mathcal{F}_t)_{t\geq 0}, \mP)$, unless otherwise stated.

For any mutant trait $v \in V \backslash \{0\}$, we define by $W_0(v)$ the set of walks in $G$ from the wild-type to $v$, seen as \textit{mutational pathways}. A mutational pathway is a biological terminology, where in the nomenclature of graph theory, this is described as a \textit{walk}. In the following, we will therefore use equivalently these two terms. Potentially many different walks $\gamma \in W_0(v)$ could drive the mutant subpopulation growth of trait $v$. Now, we introduce the necessary definitions to capture which ones of these walks contribute asymptotically. We call them \textit{evolutionary pathways}. We also quantify their contributions. However, we might meet two problems when precisely describing the asymptotic behavior of $Z_v^\pn$. Broadly speaking, the $L^\infty$ convergence is automatically lost at the times at which the set of evolutionary pathways evolves and we have to characterize the asymptotic dependence between the evolutionary pathways.

To overcome the first difficulty, we simply identify all these aforementioned times and we exclude them in our convergence theorem; see Theorem \ref{Theorem: general finite graph}. However, in Remark \ref{RemarK post theorem}, we explain that we could have included them if we were considering an $M_1-$convergence in the adapted Skorokhod space instead. For dealing with the correlations of the evolutionary pathways, we introduce a specific tree, called \textit{tree of correlations}, from which we easily describe them. 

Let $v \in V \backslash \{0\}$ be fixed in the remaining of this section, for which we want to capture the asymptotic behavior of $Z_v^\pn$. First, we prune our graph $G$ to only keep the vertices and edges relevant for understanding $Z_v^\pn$. 

\begin{definition}[Simplified graph associated to v]\label{Def: simplified graph}
    We define the graph $G_v:=(V_v,E_v)$ composed only of the vertices and edges visited by a walk $\gamma \in W_0(v)$. In addition, for each $u \in V_v$, we order arbitrarily its outward edges and we assign a \textit{length} to each edge $(u,w) \in G_v$ as $\ell(u,w)$.
\end{definition}
For the remaining of this section, we consider $G_v$ only. Note that the definition of $W_0(v)$ remains unchanged. We now introduce the \textit{tree of correlations} $\T_v$ between the walks in $W_0(v)$ aforementioned. It will be useful for two reasons. First, due to possible cycles in the graph $G_v$, there might be infinitely many walks in $W_0(v)$. However, at a finite time in the $\log n $ time scale, the population of trait $v$ sees mutant cells only through a finite number of them. Therefore, we need to control that, with high probability, almost all of them (in particular an infinite number) don't generate mutant cells of trait $v$ up to the time considered. We will use the time-continuous construction of the tree  from which we can cut all the branches that are longer than the time at which we want to understand $Z_v^\pn$. Hence, this construction provides a powerful argument to control with high probability the infinite number of mutational pathways that have yet not generated mutant cells.

In addition, the structure of $\T_v$ is specifically tailored for properly defining the evolutionary pathways with their correlations. Basically, each root-to-leaf branch of $\T_v$ represents one of walks in $W_0(v)$, with its leaf corresponding to trait $v$. A common initial sub-walk of two walks in $W_0(G)$ is thus represented in $\T_v$ by the common initial segment of their corresponding branches. The dependence between the contributions of distinct mutational pathways is thus naturally encoded by the tree structure of $\T_v$: whenever two branches share a selective trait $w$ along their common initial segment, their respective contributions on $Z_v^\pn$ involve the same stable random variable $X_w$ with stable parameter $\alpha_w<1$.

The next definition provides the precise construction of $\T_v$ derived from the genealogies associated to a specific deterministic branching walk. 
\begin{definition}[Tree of correlations $\T_v$] \label{Def: tree of correlations}
We define the following time-continuous deterministic branching walk on $G_v$ according to: 
\begin{enumerate}
    \item At time $t=0$, each outward edge of vertex $0$ has a particle attached to it.
    \item Each initial particle travels along its assigned edge at speed $\lambda(0)$. 
    \item Every time a particle reaches a vertex $u \in V_v \backslash \{v\}$, it instantly branches into the number of outward edges of $u$, and each of the offspring particles is attached to one of its outward edges. In addition, all the offspring share the same speed being the max between their mother's speed and $\lambda(u)$. 
    \item The mechanism differs slightly when a particle reaches the vertex $v$. Instead of branching into the number of outward edges of $v$, denoted $d_{out}(v)$, it branches into $d_{out}(v)+1$. Then, each of the first $d_{out}(v)$ offspring particles is attached to one of the $d_{out}(v)$ outward edges. Also, all of these offspring share the same speed being the max between their mother's speed and $\lambda(v)$. The last particle acts differently and serves another aim: it instantly dies. It was created as this particle generates an extra branch of length $0$ in the associated tree forming the genealogies of this branching walk. 
\end{enumerate}
From this time-continuous deterministic branching walk on $G_v$, we define $\T_v$ as the genealogies associated to the particles. Notice that $\T_v$ is an infinite tree whenever there is at least one cycle in $G_v$. Since we ordered the outward edges of each vertices, $\T_v$ has a natural Ulam-Harris notation. For each leaf of $\T_v$, there is a natural identification between the branch of $\T_v$ starting from the root and leading to this leaf, and the walk in $W_0(v)$ used by the particle (in the branching walk) forming this branch. In addition, we identify the vertices along this branch as the vertices visited by the associated particle. We denote by $\Lc_v$ the set of the leaves of $\T_v$, each representing $v$. We add an extra label to each vertex of $\T_v$ consisting of the growth rate of its associated trait in $G_v$. We call $\T_v$ the tree of correlations between the walks in $W_0(v)$. For any $t \geq 0$, we call $\mathcal{T}_v(t)$ the sub-tree of $\mathcal{T}_v$ obtained when $\T_v$ is stopped at time $t$. More precisely, we prune all the branches of $\mathcal{T}_v$ whose leaves appear after time $t$. 
\end{definition}
In the following, we identify each branch of $\T_v$ by its leaf. More importantly, using the identification between the branches of $\T_v$ and the walks in $W_0(v)$, we also identify the walks in $W_0(v)$ by the leaf of its associated branch in $\T_v$. The next definition serves at introducing the set of selective vertices in $\T_v$, from which the non-integrable stable random variables will asymptotically appear.
\begin{definition}[Selective vertices of $\T_v$]
    For any leaf $u=(u_0=0, u_1, \cdots, u_i) \in \mathcal{L}_v$, we use the simplified notation $u_j:= (0, u_1, \cdots, u_j)$ for any $0 \leq j \leq i$, and $u_j \in u$ meaning vertex/walk up to $u_j$ is part of the walk $u$. We define the maximal growth rates along the branch leading to $u$ as $\olambda(u_j):= \max_{k \le j} \lambda(u_k)$. For any $1 \leq j \leq i$, we say that vertex $u_j$ is selective if and only if $\lambda(u_j) > \olambda(u_{j-1})$, and we denote by $N_S(u)$ the number of selective mutations along $u$. Note that the leaf $u$ can also be selective. We define the sequence of indexes of the selective mutations along $u$ w as: set $S(0)=0$ and for any $k \in \{1, \cdots, N_S(u)\}$, define 
        \begin{align}
            S(k)=\inf \{j >S(k-1): \lambda(u_j) >\lambda(u_{S(k-1)})\}=\inf \{j >S(k-1): \lambda(u_j) > \overline{\lambda}(u_{j-1})\},
        \end{align}
        with the convention $\inf \emptyset=\infty$. In addition, we denote by $S(\T_v)$ the set of all selective traits on $\T_v$. 
\end{definition}

We now introduce the different quantities used to describe the asymptotic contribution of a walk in $W_0(v)$ to the subpopulation growth of trait $v$.
\begin{definition}  Let $u=(0, u_1, \cdots, u_i) \in \Lc_v$. We define:
    \begin{itemize}
        \item  the deterministic leading-order of the emergence time (in the $\log n$ time scale) associated to $u$ as $$t(u):= \sum_{j=0}^{i-1} \frac{\ell(u_j,u_{j+1})}{\olambda(u_j)}.$$
        \item the asymptotic parameter associated to the power of $\log n$ as $$\theta(u):= \sum_{j=0}^{i-1} \frac{1}{\olambda(u_j)} \1_{\{\lambda(u_{j+1})=\olambda(u_j)\}},$$
        such that  $\overline{\lambda}(u) \theta(u)$ corresponds to the power of $\log n$ for the subpopulation associated to $u$. 
        \item the time-dependent function $I_u(t)$: if $u \notin S(\T_v)$, set $\phi(u):= \vert \{ S(N_S(u)) +1\leq j \leq u: \lambda(u_j)=\olambda(u) \} \vert$ as the number of neutral mutations between the last selective mutation $u_{S(N_S(u))}$ and $u$. Let $\sigma$ be an increasing function from $\{1, \cdots,\phi(u)\}$ to $\{S(N_S(u))+1, \cdots, i \}$, such that $u_{\sigma (j)}$ is the j-th neutral vertex between $u_{S(N_S(u))}$ and $u$. For all $t>0$, the multiple integral $I_{u}(t)$ writes
        \begin{align}
    I_{u}(t):=\int_{t(u_{\sigma (\phi(i))})}^{t \vee t(u_{\sigma(\phi(i))})}\int_{t(u_{\sigma (\phi(u)-1)})}^{s_1} \cdots \int_{t (u_{\sigma (\phi(u)-k)})}^{s_k}\cdots \int_{t(u_{\sigma(1)})}^{s_{\phi(u)-1}}ds_{\phi(u)}\cdots ds_1.
\end{align}
If $u \in S(\T_v)$, $I_u(t):=\1_{ \{t\geq t(u) \}}$. 
        \item the asymptotic weights $L_u(t), \tilde{L}_u(t(u)),$ and $P_u(t(u)+t)$: for all $k\in \{1, \cdots ,i\}$, 
        \begin{align}
            L_{u_k}(t)&:=I_{u_k}(t) \prod_{S(N_S(u_k))+1\leq j \leq k: \, \lambda(j)< \lambda (u_{S(N_S(u_k))})} \frac{\alpha_{j-1} \mu_{j-1}}{\lambda(u_{S(N_S(u_k))})-\lambda(j)} \\
            &\hspace{2cm} \times \prod_{S(N_S(u_k))+1 \leq j \leq k: \, \lambda(j)=\lambda(u_{S(N_S(u_k))})} \alpha_{j-1} \mu_{j-1},
        \end{align} 
        with the convention $\prod_{\varnothing}=1$. Moreover, for all $k\in \{1, \cdots, i\}$, such that $u_k \in S(\T_v)$, define
        \begin{align}
         \tilde{L}_{u_k}(t(u_k)):= \left(\frac{\alpha(u_k)}{\lambda(u_k)}\right)^{\frac{\olambda(u_{i-1})}{\lambda(u_k)}}\frac{\alpha(u_{k-1})\mu (u_{k-1},u_k)}{\alpha(u_k)}\frac{\pi}{\sin\big(\pi\frac{\olambda(u_{k-1})}{2\lambda(u_k)}\big)} L_{u_{k-1}}(t(u_k)).
         \end{align}
         Finally, we set
        \begin{align}
            P_u(t(u)+t):= L_u(t(u)+t)\prod_{j \in \{S(1), \cdots, S(N_S(u))\}} \big(\tilde{L}_{u_j}(t({u_j}))\big)^{\frac{\olambda(u)}{\olambda(u_{j-1})}}.
            \end{align}
    \end{itemize}
\end{definition}
We now define the sequence $(t_v^c(i))_{i \geq 0}$ of deterministic times at which the set of evolutionary pathways changes. These can be seen as \textit{crossing times} of the asymptotic \textit{stochastic exponents} given by the different walks, explaining the use of the upper-script $c$.
\begin{definition}[Crossing times] \label{Def: crossing times}
For any leaf $u \in \Lc_v$ we define the exponent $h_u(t):= \olambda(u) (t-t(u))_+$, where $x_+:=x \vee 0$. We also define the exponent associated to trait $v$ as $h_v(t):= \max_{u \in \Lc_v} h_u(t)$, and $\Gamma_v(t):= \{u \in \Lc_v: h_u(t)=h_v(t)\}$ the set of walks sharing the same exponent as $v$. We introduce the sequence 
\begin{align}
    &t_v^c(0):= t(v):= \min_{u \in \Lc_v} t(u), \\
    &t_v^c(i+1):= \inf \{t \geq t_{v}^c(i): \, \max_{u \in \Lc_v \backslash \Gamma_v(t)} h_u(t) \geq h_v(t)\},
\end{align} 
with the convention $\inf \emptyset=\infty.$
\end{definition}
This define a finite deterministic sequence $t_v^c(0)=t(v) < t_v^c(1) < \cdots < t_v^c(N_v^c)<\infty$, where $N_v^c$ is the number of crossing times, i.e. $t_v^c(N_v^c+1)=\infty$. Indeed, $N_v^c<\infty$ as there is a finite number of vertices in $G_v$, implying that the set of growth rate is also a finite set. Therefore, after some time, no walk $u \in \Lc_v$ has an exponent growing sufficiently fast to overcome the exponent $h_v$. These crossing times are essential as our theorem states the convergence in probability of the first asymptotic order of the subpopulation size of trait $v$ in the $L^\infty$ norm for some time intervals outside of these crossing times. 

The next definition is dedicated to introduce the evolutionary pathways associated to $v$. Between two consecutive crossing times $t_v^c(i)$ and $t_v^c(i+1)$, the set of evolutionary pathways remains the same as by definition the asymptotic leading order of $Z_v^\pn$, i.e. $h_v$, remains unchanged. 
\begin{definition}[Evolutionary pathways $\widetilde{\Gamma}_v^*$] \label{Def: evolutionary pathways}
    For any $0 \leq i < N_v^c$, we define the time interval $U_v(i):= [t_v^c(i), t_v^c(i+1)]$ and $U_v(N_v^c):=[t_v^c(N_v^c),+\infty)$. Moreover, we also define the sets  
\begin{align}
    &\Gamma_v(i):=\{u \in \mathcal{L}_v: h_u(t)=h_v(t), \forall t \in U_v(i)\},\\
    & \Gamma_v^*(i):= \{u \in \Gamma_v(i): \theta(u)= \max_{ \tilde{u} \in \Gamma_v(i)} \theta(\tilde{u})\}, \\
    & \widetilde{\Gamma}_v^*(t):= \Gamma_v^*(i) \iff t \in U_v(i), \quad  \forall t \geq 0. 
\end{align}
$\Gamma_v^*(i)$ corresponds to the set of evolutionary pathways in the time interval $U_v(i)$ and $\widetilde{\Gamma}_v^*(t)$ as its time-continuous version. We also define the asymptotic parameters associated to the exponential growth $\lambda_v^*(i)$ and the logarithmic corrections $\theta_v(i)$ in the time interval $U_v(i)$, and $\widetilde{\lambda}_v^*(t)$ and $\widetilde{\theta}_v(t)$ their respective time-continuous version, as 
\begin{align}
    &\lambda^*_v(i):=\lambda(u\in \Gamma^*_v(i)) \quad \text{ and } \quad \theta_v(i):= \theta(u \in \Gamma_v^*(i)), \\
    &\widetilde{\lambda}^*_v(t)=\lambda_v^*(i) \iff t \in U_v(i) \quad \text{ and } \quad \widetilde{\theta}_v(t)=\theta_v(i) \iff t \in U_v(i).
\end{align}
\end{definition}
\subsection{Main result}
In the next definition, we provide the exact time intervals on which we are proving the convergence for the mutant subpopulation of trait $v$. We have to exclude the times $(t_v^c(i))_{i \leq N_v^c}$ as explain before, constructed from $(U_v(i))_{i \leq N_v^c}$ where we exclude their lower and upper endpoints through a small parameter $\delta>0$. After the last crossing time $t_v^c(N_v^c)$, we can track the mutant population size up to any arbitrary finite time $T>0$.
\begin{definition}[Intervals of convergence] \label{Def: intervals of convergence}
    Let $\delta>0$ such that $2\delta <\min_{ 0\leq i \leq N_v^c-1} \vert t_v^c(i+1)-t_v^c(i) \vert$ and $T>\delta$. We denote by 
    \begin{align}
        U_v(\delta, T) := \Big(\bigcup_{i=0}^{N_c(v)-1} U_v^i(\delta)\Big)\cup U_v^{N_v^c}(T),
    \end{align}
with $U_v^i(\delta):=[t_v^c(i)+\delta , t_v^c(i+1)-\delta]-t(v)$ and $U_v^{N_v^c}(T):=[t_v^c(N_v^c) +\delta , t_v^c(N_v^c) +T]-t(v)$.
\end{definition}
We can now state our main result. 
\begin{theorem}\label{Theorem: general finite graph}
    There exist $Z_{(0)}^\infty:\overset{d}{=} Bin \big( \frac{\lambda(0)}{\alpha(0)}\big) \otimes Exp \big( \frac{\lambda(0)}{\alpha(0)}\big)$ and for any $w=(w_0, \cdots, w_i) \in S(\T_v) \cap  \Big( \bigcup_{i=0}^{N_v^c}\Gamma_v^*(i) \Big),$ $X_w:\overset{d}{=} \frac{\olambda(w_{i-1})}{\lambda(w)}-$ stable distribution, which are mutually independent, such that for any $\delta>0$ satisfying $2\delta <\min_{ 0\leq i \leq N_c(v)-1} \vert t_v^c(i+1)-t_v^c(i) \vert$ and $T>\delta$,
    \begin{align}
        &\Big( \frac{Z_v^\pn ((t(v)+t) \log n)}{n^{ \widetilde{\lambda}^*_v(t)t} \log^{\widetilde{\lambda}^*_v(t) \widetilde{\theta}_v(t)}n}\Big)_{t \in U_v(\delta,T)} \\
        & \hspace{2cm} \underset{n \to \infty}{\longrightarrow} \Big(Z_v^\infty(t(v)+t):= \sum_{u\in \Gamma_v^*(t)} \Big( (Z_{(0)}^\infty)^{\frac{1}{\lambda(0)}} \prod_{w \in S(\T_v) \cap u}  X_w^{\frac{1}{\lambda(w)}}\Big)^{\olambda(u)} P_u(t(v)+t) \Big)_{t \in U_v(\delta,T)},
    \end{align}
    in probability in $L^\infty (U_v(\delta,T))$.
\end{theorem}
The limiting random variables $Z_{(0)}^\infty$ and $X_w$ for any $w \in S(\T_v) \cap  \Big( \bigcup_{i=0}^{N_v^c}\Gamma_v^*(i) \Big)$ are properly constructed in Sections \ref{Section: approximate primary pop} and \ref{Section: Identification limit}.  The convergence in probability stated in Theorem \ref{Theorem: general finite graph} holds apriori only for our construction of the model, see Section \ref{SubSection: Mathematical construction on graph}. However, with any other construction, the convergence holds at least in distribution in $\mathbb{D}(U_v(\delta,T), \R)$. We now state multiple remarks arising from this result.

\begin{remark}\label{RemarK post theorem}
\begin{itemize}
    \item The asymptotic random variable $Z_{(0)}^\infty$ is exactly the long-time asymptotic random variable associated to the primary population, denoted $Z_{(0)}^\pn$, i.e. the subpopulation among the wild-type cells whose ancestry is composed only of wild-type cells. The $Bin \big( \frac{\lambda(0)}{\alpha(0)}\big)$ random variable encodes the survival of this population. Under the event $\big\{Bin \big( \frac{\lambda(0)}{\alpha(0)}\big)=0\big\}$, the primary population dies in finite time, implying that its size will not reach any power of $n$ with high probability. Consequently, it will not generate any mutant cells, which ultimately implies that under this event, $Z_v^\pn ((t(v)+t) \log n)\to 0$ for any $t \geq 0$ and any trait $v \in V \backslash \{0\}$. The $Exp \big( \frac{\lambda(0)}{\alpha(0)}\big)$ quantifies the typical asymptotic growth associated to the primary population conditioned to survive. More precisely, for any $t_n \to \infty$, $e^{-\lambda^\pn(0) t_n}Z_{(0)}^\pn(t_n) \to Exp \big( \frac{\lambda(0)}{\alpha(0)}\big)$, as $n \to \infty$, with $\lambda^\pn(0)=\alpha(0)(1-\overline{\mu}^\pn(0))-\beta(0)$; see Lemma \ref{Lem:control primary pop}. 
    \item The stable distributions appearing in the $Z_v^\infty(t(v)+t)$ have all a stability parameter $\frac{\olambda(w_{i-1})}{\lambda(w)}$ strictly smaller than $1$ for any $w \in S(\T_v) \cap \Big( \bigcup_{i=0}^{N_v^c} \Gamma_v^*(i)\Big)$. In particular, this implies that they are all non-integrable, i.e. $\E[X_w]=\infty$. This property is natural. Indeed, a stable distribution appears when a selective mutant trait $u \in S(\T_v)$ is visited. Intuitively, as $u$ is a selective trait, the inherent growth of $u$ overcomes the mutation flux of new clones, and ultimately only the early clones are contributing. In particular, this explains the asymptotic tail behavior, as in the event where a clone is generated earlier than the typical emergence time, its growth contribution is so big that it creates an asymptotic power law tail for the size of trait $u$. More precisely, an infinite asymptotic number of mutant lineages whose emergence times collapse to the single point $t(v)$ in the $\log n$ time scale generate the asymptotic stable distribution: the very early clone(s) explain(s) the tail of the stable distribution, when the infinite asymptotic number of clones counts for the bulk of the distribution.  
    \item In the literature of power law mutation regime, the classic quantity studied is the stochastic exponent of the mutant populations \eqref{stochastic exponent}, i.e. the power of $n$ of the mutant population sizes. This corresponds to asymptotically capture $\widetilde{\lambda}^*_v(t)t$. We derive much more precision in the asymptotic description of $Z_v^\pn ((t(v)+t) \log n)$. In particular, we obtain an extra $\log^{\widetilde{\lambda}^*_v(t) \widetilde{\theta}_v(t)} n$ factor, we identify the evolutionary pathways given by the set $\widetilde{\Gamma}_v^*(t)$ and their asymptotic contribution. These later are expressed through a functional of random variables arising from the long-time asymptotic of the primary population $Z_{(0)}^\infty$ and from the subsequent visits of selective mutations along the mutational pathway under consideration. Each visit generates an independent stable distributions. In addition, we capture an additional deterministic polynomial function $P_u(t(v)+t)$. Moreover, we use a tree $\T_v$ for characterizing the dependence between the mutational pathways, and ultimately between the evolutionary pathways. In Section \ref{Section: Generalisation Theorem all traits}, we explain that one can be more precise by deriving an asymptotic results not only for one mutant trait $v$, but for every mutant trait in the population, generalizing Theorem \ref{Theorem: general finite graph}. The difficulty is to characterize the dependence between all the mutational pathways appearing in the limits. However, we detail that one can introduce a multidimensional tree on which the common structure between each one dimensional tree is used for writing the correlations.      
    \item In \cite{brouard2025genetic}, the case of neutral and deleterious cancer evolution is studied, assuming $\lambda(v) \leq \lambda(0)$ for every $v \in V$. The behavior of the model is different is this setting. First, the power of $\log n$ in the mutant population sizes are all integer-valued and independent from the time parameter $t$, counting the number of neutral mutations in the evolutionary pathways. More importantly, the only source of asymptotic randomness is given by the long-time asymptotics of the primary population $Z_{(0)}^\infty$.  
    \item We could have considered a slightly different model where at each cell division of a cell of trait $u$, each of the daughter cells mutates independently from each other along an edge $(u,v) \in E$, with probability $\mu^\pn(u,v)$. This model corresponds exactly to the one considered in \cite{brouard2025genetic}. In the present paper, for the sake of simplicity, we studied the model when only one of the daughter cell can mutate with probability $\mu^\pn(u,v)$. However, the two models behave asymptotically similarly with only one minor asymptotic difference: for any $u \in V$, every time the birth rate $\alpha(u)$ appears in the limit it becomes $2\alpha(u)$ instead. Indeed, the rate at which a cell of trait $u$ divides and generates one daughter cell of trait $v$ and another of trait $u$ is $2 \alpha(u) \mu^\pn(u,v) (1-\mu^\pn(u,v))$ and the factor $(\mu^\pn(u,v))^2$ disappears asymptotically, so that the limiting constant appearing through these events is $2 \alpha(u) \mu(u,v)$. In addition, the events where both daughter cells mutates, which happens at probability $\alpha(u) (\overline\mu^\pn(u))^2$, don't change the asymptotic dynamics, as they are negligible events. 
    \item Each mutant trait $u$ can be of different nature depending on the mutational pathway on which it is considered. Indeed, it could happen that one trait $u \in V \backslash \{0\}$ is deleterious for a mutational pathway $\gamma_1$, neutral for a mutational pathway $\gamma_2$, and selective for a mutational pathway $\gamma_3$. Another interesting asymptotic feature is that a mutant trait $u \in V \backslash \{0\}$ can potentially generate two independent stable random variables $X_u^1$ and $X_u^2$ appearing in the limit $Z_v^\infty(t(v)+t)$. Indeed, for instance, if two evolutionary pathways $\gamma_1$ and $\gamma_2$ are initially composed of different edges of the graph, but then meet along the same walk from which $u$ belongs and is selective for both $\gamma_1$ and $\gamma_2$, then asymptotically two independent non-integrable stable random variables $X_u^1$ and $X_u^2$ are generated. 
\item At the crossing times $t_v^c(i)$, we can not obtain a convergence result for the $L^\infty$-norm. Indeed, at these time, the set of evolutionary pathways changes. This means that around time $t_v^c(i) \log n$, the population size of trait $v$ is driven both by the evolutionary pathways in $\Gamma_v^*(i-1)$ and the ones in $\Gamma_v^*(i)$. However, one could consider the $M_1$-Skorokhod topology for describing the asymptotic jump at time $t_v^c(i)$ for the properly rescaled population size $Z_v^\pn((t(v)+t) \log n)$. In particular, the techniques developed in \cite{boenkost2026logarithmic} could be adapted to this specific case for obtaining the convergence.  
\end{itemize}
\end{remark}

\subsection{Heuristics on the non-integrable stable distributions} \label{Section: Second Heuristics}

We now provide heuristics on the stable distributions arising asymptotically from the selective mutations. We consider again the two traits model from Section \ref{Section: First Heuristics}. In addition, assume $\lambda(1)>\lambda(0)$. Up to time $(\frac{\ell(0,1)}{\lambda(0)}+t) \log n$ the number of mutant cells generated from a division event of a wild-type cell is of order $\Theta (Z_{0}^\infty n^{\lambda(0) t})$, where $Z_0^\infty$ is the long-time limit of the renormalized wild-type population. More precisely we can approximate 
\begin{align}
    \frac{N\Big(\int_0^{\big( \frac{\ell(0,1)}{\lambda(0)}+t\big) \log n} \alpha(0) \mu^\pn(0,1) Z_0^\pn(s) ds\Big)}{n^{\lambda(0) t}} \approx \frac{\alpha(0) \mu(0,1)}{\lambda(0)} Z_{0}^\infty,
\end{align}
and 
\begin{align}
    &\Big(\Big( \frac{\ell(0,1)}{\lambda(0)}+t\Big)\log n -T_k^\pn\Big)_{k \in \N}\\
    & \quad := \Big( \Big( \frac{\ell(0,1)}{\lambda(0)}+t\Big)\log n - \inf \{s \geq 0: N\Big( \int_0^s \alpha(0) \mu^\pn(0,1) Z_0^\pn(u)du\Big) \geq k\}\Big)_{k \in \N} \\
    & \quad \approx (\xi_k^*)_{k \in \N},
\end{align}
where $(\xi_k^*)_{k \in \N}$ is the ordered set of an i.i.d. sequence $(\xi_k)_{k \in \N}$ of $Exp(\lambda(0))$ random variables, using classical result on Poisson processes (see \cite{renyi1953theory} or \cite[Lemma 9.6]{cheek2018mutation}), and with more precision given in Lemma \ref{lemma_coninitiale}. From these approximations, by mixing the mutant lineages we can approximate the rescaled mutant population by  
\begin{align*}
    \frac{Z_1^{(n)}((\frac{\ell(0,1)}{\lambda(0)}+t)\log n)}{n^{\lambda(1) t}}
    &\overset{d}{\approx} \frac{1}{n^{\lambda(1) t}}\sum_{k=1}^{ \frac{\alpha(0) \mu(0,1)}{\lambda(0)}Z_0^\infty n^{\lambda(0) t}} \widetilde{Y}_k ( \xi_k ),
\end{align*}
where $(\widetilde{Y}_k)_{k \in \N}$ is a sequence of i.i.d. birth and death branching processes with rates $\alpha(1)$ and $\beta(1)$ respectively. In particular, since $\lambda(1)>\lambda(0)$, we have $\mathbb{E}[\widetilde{Y}_1(\xi_1)]=\infty$. Consequently, we can't apply a law of large numbers, and instead we look at the tail behavior of $\widetilde{Y}_1(\xi(1))$, which satisfies (see \cite[Remark 4.4]{cheek2018mutation})
\begin{align*}
    \mathbb{P}(\widetilde{Y}(\xi_1) \geq i) \asymp_i i^{-\frac{\lambda(0)}{\lambda(1)}}.
\end{align*}
In particular this implies that 
\begin{align*}
    \mathbb{P} \Big( \sum_{k=1}^{ \frac{\alpha(0) \mu(0,1)}{\lambda(0)}Z_0^\infty n^{\lambda(0) t}} \widetilde{Y}_k(\xi_k) \geq  n^{\lambda(1) t} i \vert Z_0^\infty\Big) &\asymp_i \mathbb{E} \Big[Bin \Big( \frac{\alpha(0) \mu(0,1)}{\lambda(0)}Z_0^\infty n^{\lambda(0) t}, n^{-\lambda(0) t} i^{-\frac{\lambda(0)}{\lambda(1)}} \Big)  \Big\vert Z_0^\infty \Big]\\
    &=\frac{\alpha(0) \mu(0,1)}{\lambda(0)}Z_0^\infty i^{- \frac{\lambda(0)}{\lambda(1)}}.
\end{align*}
We thus deduce that $Z_1^{(n)} ((t_1+t) \log n)/n^{\lambda_1 t}$ should converge to an $\frac{\lambda(0)}{\lambda(1)}-$stable distribution mixed with $Z_0^\infty$. 

\subsection{Link with the large population/long time asymptotics of the Luria-Delbrück distribution} \label{Section: Luria-Delbrück}

We discuss in this section the connection between our main result, Theorem \ref{Theorem: general finite graph}, and the Luria--Delbrück distribution. Since its introduction in \cite{luria1943mutations}, the original model of Luria and Delbrück has motivated a substantial body of literature under various mathematical assumptions; see, in particular, \cite{lea1949distribution,armitage1952statistical,kendall1960birth,zheng1999progress,hamon2012statistics,keller2015mutant,kessler2015scaling,cheek2018mutation,cheek2020genetic}. In the case of a selective mutant, the generalized Luria--Delbrück distribution belongs to the domain of attraction of a non-integrable stable law \cite{mandelbrot1974population,durrett2010evolution,durrett2015branching}. The emergence of such stable laws in the large-population, or equivalently long-time, regime is the main focus of this section, as these are the elementary asymptotic distributions arising in Theorem \ref{Theorem: general finite graph}, denoted by $X_w$ for any selective mutation $w$. 

In \cite{cheek2018mutation,cheek2020genetic}, Cheek and Antal study a fully stochastic individual-based model in the power law mutation regime. Their results describe, in particular, the sizes of the mutant subpopulations around the \textit{emergence time}, i.e. the random time at which the wild-type population reaches the typical size required for mutations to occur. In the genetic model considered in \cite{cheek2020genetic}, they establish the joint convergence in distribution of site-specific mutation counts to independent generalized Luria--Delbrück random variables; see \cite[Theorem 5.1]{cheek2020genetic}. The limiting distributions at emergence time can be understood through two features. First, the number of mutant lineages initiated by the wild-type population up to emergence time converges to a Poisson random variable. Second, the ages of these lineages at emergence time are asymptotically exponentially distributed. These results thus provide a rigorous derivation of generalized Luria--Delbrück distributions directly from a fully stochastic individual-based model. In contrast, our focus is on the subsequent evolution of the mutant subpopulations, beyond their emergence time, when an asymptotically diverging number of mutant lineages contributes to their growth. This setting corresponds to the long-time asymptotics of the Luria--Delbrück distribution. It has been investigated through several approaches, which we discuss below.

In \cite{durrett2010evolution,durrett2015branching}, Durrett and Moseley obtain one-sided $\alpha$-stable laws, with $\alpha \in (0,1)$, by replacing the wild-type population size with its asymptotic exponential growth and extending the mutation times to the negative half-line. The latter modification allows mutations to occur arbitrarily early, giving rise to mutant lineages whose exceptionally large sizes account for the heavy tail of the limiting distribution. 

In \cite{keller2015mutant}, Keller and Antal establish convergence in distribution towards $\alpha$-stable random variables, including the non-integrable case $\alpha<1$. Their model assumes from the outset that the wild-type population grows deterministically, while the mutant lineages evolve stochastically. Furthermore, the stable limiting distributions are obtained through two alternative successive limiting procedures. The first consists in taking the large-population limit at a fixed mutation rate, followed by the small-mutation limit. The second consists in taking the joint large-population and small-mutation limit while keeping the product of the population size and the mutation rate fixed, and subsequently letting this product tend to infinity. In contrast, our result is obtained directly from a fully stochastic individual-based model through a single scaling parameter governing both the mutation rates and the observation times.

The work of Nicholson, Cheek, and Antal \cite{nicholson2023sequential} is particularly close in spirit to ours, as it considers successive mutations with arbitrary fitness effects along a path graph. In order to characterize the limiting random amplitudes associated with successive selective mutations, the authors introduce an auxiliary model in which the mutation intensities are replaced by their long-time asymptotic expressions. Although these expressions retain a random amplitude, the fluctuations of the underlying populations around their asymptotic growth are no longer taken into account in the mutation intensities. The authors conjecture that the limiting distributions of the random amplitudes in the original and auxiliary models coincide in the small-mutation regime. Our approach, in contrast, establishes convergence directly from the original individual-based dynamics and allows us to characterize the asymptotic randomness generated by successive selective mutations without introducing such an approximation at the model level.

In \cite{kessler2013large,kessler2015scaling}, Kessler and Levine start from the exact equations governing the fully stochastic two-type model. By retaining the leading-order terms in the large-population and small-mutation regime, they derive scaling solutions exhibiting stable limiting distributions. Their approach is based on the asymptotic analysis of generating-function equations, rather than on a probabilistic convergence theorem controlling the evolution of the rescaled population sizes. Another noteworthy contribution is \cite{angerer2010proliferation}, in which Angerer establishes a probabilistic limit theorem yielding a stable random variable directly from Bellman--Harris models of cell proliferation, although in the neutral case.

Of particular relevance to the present work is \cite{antal2011exact}, in which Antal and Krapivsky derive the exact generating function of a fully stochastic two-type branching process. In a simultaneous small-mutation and large-time regime, they obtain a Mittag--Leffler limiting distribution. This limiting random variable can be expressed as the product of a positive $\alpha$-stable random variable and an independent exponential random variable raised to the power $1/\alpha$, up to a deterministic multiplicative constant. This representation is closely related to the decomposition of the asymptotic randomness obtained in our main result. Their analysis, however, concerns the distribution of the rescaled mutant population size at a single observation time in a two-type model.

Theorem \ref{Theorem: general finite graph} goes beyond the above results in several fundamental directions. First, we establish convergence directly from a fully stochastic individual-based model in a simultaneous small-mutation and long-time regime, using the framework of power law mutation regime. Second, rather than establishing convergence in distribution at a single observation time, we obtain convergence in probability at the process level, uniformly over suitable compact time intervals. Third, we consider any finite directed graph, allowing us to account for successive selective mutations along potentially competing mutational pathways.

The latter generalization raises an additional probabilistic question that does not arise in two-type models or along a single mutational pathway: the dependence structure between the asymptotic contributions of distinct mutational pathways. Despite the generality of the underlying mutational graph, our result yields an explicit and tractable description of the limiting process. For each mutant trait $v$, the tree $\T_v$ encodes the shared mutational histories of the mutational pathways leading to $v$. Independent non-integrable stable random variables are associated with the selective traits of this tree. Its structure then determines how these elementary sources of randomness are shared among the contributions of different mutational pathways.

To the best of our knowledge, Theorem \ref{Theorem: general finite graph} is the first result providing such a process-level characterization of the stable randomness arising in the long-time asymptotics of the Luria--Delbrück distribution directly from a fully stochastic individual-based model on a general mutational graph.

\subsection{Asymptotic correlations between the mutant traits} \label{Section: Generalisation Theorem all traits}

Theorem \ref{Theorem: general finite graph} provides the asymptotic growth of the mutant subpopulation of trait $v$, for any $v \in V \backslash \{0\}$. However, it does not capture the asymptotic dependence between the growth of the different mutant traits. Indeed, the tree structure $\T_v$ is specifically designed for expressing the asymptotic dependence between the mutational pathways leading to $v \in V \backslash \{0\}$ only. More precisely, from each subsequent selective mutation along a mutational pathway in the graph $G$, a new independent non-integrable stable random variables arise asymptotically that can influence the growth dynamics of different mutant traits along this mutational pathways. Therefore, in order to provide a generalization of Theorem \ref{Theorem: general finite graph} capturing the joint asymptotic growth of all the mutant subpopulations sizes, we need to capture the common asymptotic structure between the mutational pathways.   

In the following, we explain the construction of a multidimensional version of the \textit{tree of correlations} that we use to express the the asymptotic dependence structure between all mutant traits. For simplicity, we denote by $(v_1, \cdots, v_k)$ all the mutant traits in $V\backslash \{0\}$. We define a new branching walk process, more general than the one from Definition \ref{Def: tree of correlations}, from which we construct the multidimensional tree of correlations. 

\begin{definition}[Multidimensional tree of correlations $\T_G$]
    We define the following time-continuous deterministic branching walk on $G$ satisfying 
\begin{itemize}
    \item each initial particle bears a mark for each of the mutants $v_1, \cdots,v_k$.
    \item the dynamics proceed the same as the one in Definition \ref{Def: tree of correlations}, except when meeting one of the mutant trait $v_1, \cdots, v_k$: instead of dying, the particle drops the mark associated to the mutant trait met.
    \item in the case where at particle division, one of the offspring particle is attached to an outward edge from which it becomes impossible for the particle to visit a specific vertex for which it still as the associated mark attached to it, then it instantly drop the mark. 
    \item a particle dies when it does not have any mark left. 
\end{itemize}
We define the multidimensional tree of correlations $\T_G$ associated to this branching particle system as the genealogies associated to the particles and their associated marks. 
\end{definition}
This construction of the tree $\T_G$ provide the natural structure from which we can express the asymptotic dependence between the different mutant trait $v_1, \cdots, v_k$.  

\section{Convergence proof for a path graph} \label{Section: Convergence line}
In order to prove Theorem~\ref{Theorem: general finite graph}, we will start by proving it in the case of a simple path graph. Indeed, as seen previously, to understand the total size of a mutant $v$, we use the simplified graph and the associated tree of correlation (see Definitions~\ref{Def: simplified graph} and~\ref{Def: tree of correlations}), such that each branch of the tree gives a specific contribution, potentially correlated with other branches. Hence, the path graph is an essential component of the proof.

To avoid cumbersome notations, we choose to simplify them for this specific case and rewrite below the main theorem. The vertices are listed in order $0, v_1, v_2, v_3,...$, starting from the root and, in the following, the mutant $v_i$ is only referred to by the integer $i\in \N$. And for any $i\in \N$, we set
\begin{align}
   \mu_i:=\mu(v_i,v_{i+1}), \; \ell_i:=\ell(v_i,v_{i+1}), \; \lambda_i:=\lambda(v_i),\; \alpha_i:=\alpha(v_i) \text{ and }\beta_i:=\beta(v_i).
\end{align}
We also assume that $\vert \{\lambda_i: i \in \N_0\} \vert <\infty$ and $ \vert \{ \ell_i: i \in \N_0\} \vert<\infty$. These two assumptions are natural, as we will use the path graph study to analyze the contribution of a walk in the original graph $G$, for which these two assumptions are automatically satisfied as $G$ is a finite graph. We assume them to ensure that the sequence of emergence times $(t(v))_{v \in \N}$, defined below, goes to infinity with $v$. 

Now, to state the main theorem for this path graph, we explicit what becomes the different definitions introduced in Section \ref{Section: Notation} in this specific case.
\begin{definition}
    \begin{itemize}
        \item \textbf{Maximal growth rate:} For any $i \in \N_0,$ $\overline{\lambda}_i:=\max _{j \leq i} \lambda_j$ is the maximum of the growth rate up to type $i$. 
        \item \textbf{Sequence of selective mutations:} Set $S(0)=0$. For any $i \in \N$, define 
        \begin{align}
            S(i)=\inf \{j >S(i-1): \lambda_j >\lambda_{S(i-1)}\}=\inf \{j >S(i-1): \lambda_j > \overline{\lambda}_{j-1}\}
        \end{align}
        as the index of the $i$-th selective mutation on the graph, with the convention $\inf \emptyset=\infty$.
        \item \textbf{Number of selective mutations:} For any $i \in \N$, define $N_S(i):=\sup \{j \geq 0: S(j) \leq i\}$ as the number of selective mutations on the subset $\{1, \cdots,i\}$. 
        \item \textbf{Deterministic leading-order of the emergence time:} for any $i \in \N$, we define $t_i:= \sum_{j=0}^{i-1} \frac{\ell_j}{\overline{\lambda}_j}$ as the time in the $\log n$ time scale at which the subpopulation of type $i$ starts to grow exponentially.
        \item \textbf{Power of the $\log n$ term:} we define for any $i \in \N$ the parameter $\theta_i=\sum_{j=0}^{i-1} \frac{1}{\overline{\lambda}_j} \1_{\{\lambda_{j+1}=\overline{\lambda}_j\}}$, such that  $\overline{\lambda}_i \theta_i$ corresponds to the power of $\log n$ for the subpopulation of type $i$. 
        \item \textbf{Emergence time with $\log\log n$ correction:} for all $i\geq 1$, we define the emergence time at the second order of the subpopulation of trait $i$ as $t^\pn_i:=t_i \log n-\theta_{i-1}\log\log n$, with the convention $\theta_0:=0$. 
        \item \textbf{The time dependence:} For any $i \in \N$, if $i\neq S(N_S(i))$ (i.e. $i$ is not a selective trait), define $\phi(i):= \vert \{ S(N_S(i)) +1\leq j \leq i: \lambda(j)=\lambda(S(N_S(i))) \} \vert$ as the number of neutral mutations between the last selective mutation $S(N_S(i))$ and $i$. Let $\sigma$ be an increasing function from $\{1, \cdots,\phi(i)\}$ to $\{S(N_S(i))+1, \cdots, i \}$, such that $\sigma (j)$ is the j-th neutral vertex between $S(N_S(i))$ and $i$. For all $t>0$, define the multiple integral $I_{i}(t)$ as
        \begin{align}
    I_{i}(t):=\int_{t_{\sigma (\phi(i))}}^{t \vee t_{\sigma(\phi(i))}}\int_{t_{\sigma (\phi(i)-1)}}^{u_1} \cdots \int_{t_{\sigma (\phi(i)-k)}}^{u_k}\cdots \int_{t_{\sigma(1)}}^{u_{\phi(i)-1}}du_{\phi(i)}\cdots du_1.
\end{align}
If $i=S(N_S(i))$, $I_i(t):=\1_{ \{t\geq t_i \}}$. 
        \item \textbf{Weights:} We define for all $i\in \N$, 
        \begin{align}
            L_i(t):=I_i(t) \prod_{S(N_S(i))+1\leq j \leq i: \, \lambda_j< \lambda_{S(N_S(i))}} \frac{\alpha_{j-1} \mu_{j-1}}{\lambda_{S(N_S(i))}-\lambda_j} \prod_{S(N_S(i))+1 \leq j \leq i: \, \lambda_j=\lambda_{S(N_S(i))}} \alpha_{j-1} \mu_{j-1},
        \end{align} 
        with the convention $\prod_{\varnothing}=1$. Moreover, for all $i\in \N$, such that $i=S(N_S(i))$ (i.e. $i$ is a selective trait), define
        \begin{align}
         \tilde{L}_i(t_i):= \left(\frac{\alpha_i}{\lambda_i}\right)^{\frac{\olambda_{i-1}}{\lambda_i}}\frac{\alpha_{i-1}\mu_{i-1}}{\alpha_i}\frac{\pi}{\sin(\pi\frac{\olambda_{i-1}}{2\lambda_i})} L_{i-1}(t_i).
         \end{align}
         Finally, we set
        \begin{align}
            P_i(t_i+t):= L_i(t_i+t)\prod_{j \in \{S(1), \cdots, S(N_S(i))\}} \big(\tilde{L}_{j}(t_{j})\big)^{\frac{\olambda_i}{\olambda_{j-1}}}.
            \end{align}
    \end{itemize}
\end{definition}
We now state the result for this simple model of subsequent mutations on $\mathbb{N}_0$, that will help us to generalize the result to a general graph in the next Section.
\begin{theorem} \label{theo: main th for a path graph} Let $i\in \N$ be a vertex of a path graph. There exist $Z_{0}^\infty$, $ X_{S(1)}^\infty, \cdots,  X_{S(N_S(i))}^\infty$ some independent random variables such that $Z_{0}^\infty \sim Bin\big(\frac{\lambda_0}{\alpha_0} \big) \otimes Exp \big( \frac{\lambda_0}{\alpha_0}\big)$ and $ X_{S(k)}^\infty \sim \frac{\lambda_{S(k-1)}}{\lambda_{S(k)}}-$stable distribution (with parameters $\beta=0$, $c=1$, and $\mu=0$), such that for any $0<T_1<T_2$,
\begin{align}
    &\left( \frac{Z_i^{(n)} ((t_i+t) \log n)}{n^{\olambda_{i} t} \log^{\olambda_i\theta_i} n}\right)_{t \in [T_1,T_2]} \underset{n \to \infty}{\longrightarrow}  \\
    &\hspace{2cm}\Big(Z_i^\infty(t_i+t):=  (Z_0^\infty)^{\frac{\lambda_{S(N_S(i))}}{\lambda_0}}\prod_{j \in \big\{S(1),...,S(N_S(i))\big\}} \Big( X_{j}^{\infty}\Big)^{\frac{\lambda_{S(N_S(i))}}{\lambda_{j}} } P_i(t_i+t)\Big)_{t \in [T_1,T_2]},
\end{align}
in probability in $L^\infty([T_1,T_2])$.
\end{theorem}
The convergence in probability holds apriori only for the mathematical construction of $\big( (Z_i^\pn)_{i \in \N_0}\big)_{n \in \N}$ given in the following Section~\ref{SubSection: Mathematical construction on line}.

\subsection{Mathematical definition of the model}
\label{SubSection: Mathematical construction on line}
In this section we mathematically construct the model in the case of the path graph described above. The sequence $\left(\left(Z^\pn_{i}\right)_{i \in \N_0}\right)_{n \in \mathbb{N}}$ is mathematically constructed using Poisson Point Measures (PPMs), Poisson processes and birth and death branching processes, all of which are independent from each others.

More precisely, let
\begin{align}
(Q_{i}^b(ds,d\theta))_{i \in \N_0}, (Q_{i}^{d}(ds,d\theta))_{i \in \N_0}, \left(Q_{i}^{m}(ds,d\theta) \right)_{i \in \N_0}, (Q_{i,k}^{b}(ds,d\theta))_{i,k \in \N}, (Q_{i,k}^{d}(ds,d\theta))_{i,k \in \N},
\end{align}
be independent PPMs with intensity $dsd\theta$ and $(N_{i})_{i \in \N_0 }$ be a sequence of independent Poisson processes of intensity $1$. 
We construct $(Y_{i,k}^\pn)_{(i,k,n) \in \N  \times \N  \times \N}$ some birth and death branching processes with rates $\alpha_i^\pn:=\alpha_i(1-\mu_i^\pn)$ and $\beta_i$, all starting with one individual at time $0$ almost surely, as for all $i,k,n\in \N$ and $t\geq 0$,
\begin{equation} \label{Eq: Yikn}
    Y_{i,k}^\pn(t):=1+\int_{0}^{t}\int_{\mathbb{R}^{+}} \1_{\left\{\theta \leq \alpha_i^\pn Y_{i,k}^\pn(s^{-})\right\}}Q_{i,k}^{b}(ds,d\theta)-\int_{0}^{t}\int_{\mathbb{R}^{+}}\1_{\left\{\theta \leq \beta_i Y_{i,k}^\pn(s^{-}) \right\}}Q_{i,k}^{d}(ds,d\theta),
\end{equation}
which will represent the subpopulation issued from the $k^\text{th}$ mutation from trait $i-1$ to trait $i$. 

The population of wild-type cells (i.e. primary subpopulation) is constructed as 
\begin{align} \label{Eq: def Z 0 n}
&Z_{0}^\pn(t):=1+\int_{0}^{t}\int_{\mathbb{R}^{+}} \1_{\left\{\theta \leq \alpha_0^\pn Z_{0}^\pn(s^{-})\right\}}Q_{0}^{b}(ds,d\theta)-\int_{0}^{t}\int_{\mathbb{R}^{+}}\1_{\left\{\theta \leq \beta_0Z_{0}^\pn(s^{-}) \right\}}Q_{0}^{d}(ds,d\theta).
\end{align}
Let $i \geq 1$. We construct the population $Z_{i}^\pn$ by induction as 
\begin{equation}
    Z^\pn_i(t):=\left\{
    \begin{aligned}
    &Z^\pn_{i,1}(t) & \text{ if } t\leq t^\pn_i\\
     &Z^\pn_{i,2}(t-t^\pn_i) & \text{ if } t\geq t^\pn_i
    \end{aligned}
    \right.
\end{equation}
with
\begin{align} \label{Eq: def Z i 1 and K i-1 1}
    &Z_{i,1}^\pn(t):=\sum_{k=1}^{K_{i-1,1}^\pn(t)}Y_{i,k}^\pn \left( t-T_{i-1,k}^\pn\right), \\
    &K_{i-1,1}^\pn(t):=N_{i-1} \left( \int_{0}^{t }\alpha_{i-1}\mu_{i-1}^\pn Z_{i-1}^\pn(s)ds\right), \\
    &\forall k \in \N, \ T_{i-1,k}^\pn:=\inf \left\{ t\geq 0: K_{i-1,1}^\pn(t)\geq k\right\}. \\
\end{align}
and for any $t \geq 0$,
\begin{align}
    &Z_{i,2}^\pn(t):=Z^\pn_i(t^\pn_i)+K^\pn_{i-1,2}(t)+\int_{0}^{t} \int_{\mathbb{R}^{+}} \1_{\left\{\theta \leq \alpha_i^\pn Z_{i,2}^\pn(s-)\right\}}Q^b_i(ds,d\theta)\\ \label{def_Z_2}
    & \qquad \qquad \qquad-\int_{0}^{t} \int_{\mathbb{R}^{+}}\1_{\left\{ \theta \leq \beta_i Z_{i,2}^\pn(s-)\right\}} Q_i^d(ds,d\theta), \\
    &K_{i-1,2}^\pn(t):=\int_{0}^{t} \int_{\mathbb{R}^{+}} \1_{\left\{\theta \leq \alpha_{i-1} \mu_{i-1}^\pn Z_{i-1}^\pn(t_i^\pn+s-)\right\}}Q_{i-1}^m(ds,d\theta).
\end{align}
Notice that, for $i\geq 1$, we give two different constructions of the population depending whether we are interested in a time  $t\leq t^\pn_i$ or $t\geq t^\pn_i$. Both constructions coincide at point $t^\pn_i$. These constructions are necessary in the following since the proofs developed for the initial phase of expansion of population $i$ and the one developed for the final phase use different probabilistic tools. This is explained in details in Section~\ref{SubSec: proof strategy}.

\subsection{Approximate primary subpopulation} \label{Section: approximate primary pop}
Let $(Z_{0}(t))_{t \in \mathbb{R}^{+}}$ be the birth-death branching process with rates $\alpha_{0}$ and $\beta_{0}$ respectively, constructed in the following way 
\begin{align}
\label{Eq: Z 0}
    Z_{0}(t):=1+\int_{0}^{t}\int_{\mathbb{R}^{+}} \1_{\left\{\theta \leq \alpha_{0}Z_{0}(s^{-})\right\}}Q_{0}^{b}(ds,d\theta)-\int_{0}^{t}\int_{\mathbb{R}^{+}} \1_{\left\{ \theta \leq \beta_{0}Z_{0}(s^{-})\right\}} Q_{0}^{d}(ds,d\theta).
\end{align}
Notice that by using the same two independent PPMs $Q_0^b(ds,d\theta)$ and $Q_0^d(ds,d\theta)$ to construct the birth and death events both in $Z_0$ and in the sequence of processes $(Z_0^\pn)_{n \in \N}$, it immediately follows the monotone coupling, as $\alpha_0^\pn \leq \alpha_0 $,
\begin{align}
\label{C4:Eq: monotonecoupling}
    \forall t \geq 0, Z_{0}^\pn(t) \leq Z_{0}(t) \  a.s.
\end{align}
Denote by 
\begin{align}
\label{Chapter4: W def}
    Z_0^{\infty}:=\lim_{t \to \infty} e^{-\lambda_{0} t}Z_{0}(t),
\end{align}
the almost sure limit of the positive martingale $\left( e^{-\lambda_{0} t}Z_{0}(t)\right)_{t \in \mathbb{R}^{+}}$, whose law is
\begin{align}
\label{C4:Eq: distribution W}
    Z_0^{\infty}\overset{law}{=}Ber\left(\frac{\lambda_{0}}{\alpha_{0}}\right)\otimes Exp \left( \frac{\lambda_{0}}{\alpha_{0}}\right),
\end{align}
see \cite[Section 1.1]{durrett2010evolution}, or  \cite[Theorem 1]{durrett2015branching}. In the following we need to extend the r.v. $Z_0^\infty$ to a process, using the trivial construction $Z_0^\infty(t):=Z_0^\infty$ for all $t \geq 0$. 

Using the same PPMs $Q_{0}^{b}$ and $Q_{0}^{d}$ in the construction of $\big{(}Z_{0}^{(n)}\big{)}_{n \in \mathbb{N}}$ and $Z_0$ (see Equations \eqref{Eq: def Z 0 n} and \eqref{Eq: Z 0}) allows us to control the size dynamics of the previous sequence over time by comparing it with the size of $Z_0$. More precisely, we show that the natural martingale associated with $Z_{0}^{(n)}$ can be compared to the natural one of $Z_0$. This comparison follows from the fact that $\big{(}\alpha_{0}^{(n)}, \beta^{(n)}_{0}\big{)} \to(\alpha_0,\beta_0)$ as $n \to \infty.$ The control is obtained along the entire trajectory and in probability. The rate of convergence is quantified to be at most of order $\mathcal{O}\big{(}\mu^{(n)}_{0}\big{)}$.
\begin{lemma}
\label{Lem:control primary pop}
There exist $C(\alpha_{0},\lambda_{0})>0$ and $N \in \mathbb{N}$ such that for all $\varepsilon>0$ and $n \geq N$, 
\begin{align}
    \mathbb{P}\Big{(} \sup_{t \in \mathbb{R}^{+}} \Big{\vert} e^{-\lambda_{0}t}Z_{0}(t)-e^{-\lambda_{0}^{(n)}t}Z_{0}^{(n)}(t)\Big{\vert} \geq \varepsilon\Big{)} \leq \frac{ C(\alpha_{0},\lambda_{0})}{\varepsilon^{2}} \mu_{0}^{(n)} \underset{n \to \infty}{\longrightarrow}0.
\end{align}
\end{lemma}
The proof of this lemma can be found in \cite[Lemma 3.1]{brouard2025genetic}.

\subsection{Proof strategy of Theorem~\ref{theo: main th for a path graph}}\label{SubSec: proof strategy}

We develop a proof by induction where the inductive assumption is the following one:
\begin{Assumption}[Inductive assumption for $i-1\geq 1$] \label{ass: induction}
    There exists a polynomial function $P_{i-1}(t)$ and a r.v. $\hat{Z}_{i-1}^\infty<\infty$ a.s. such that for any $\weps>0$, $0<t_{i-1}<T_1<T_2$,
    \begin{align}
    \lim_{n\to \infty}\mP\left( \sup_{t \in [0,T_2]}\Big\vert \frac{Z_{i-1}^\pn (t \log n)}{d^\pn_{i-1} (t,T_1)}-\1_{\{t \geq T_1\}}Z_{i-1}^{\infty}(t)\Big\vert \leq \widetilde{\varepsilon}\right)\underset{t\to \infty}{\longrightarrow} 1,
\end{align}
with $Z^\infty_{i-1}(t):=\1_{ \{t\geq t_{i-1} \}}\hat{Z}_{i-1}^\infty P_{i-1}(t-t_{i-1})$ and 
\begin{align}
    d^\pn_{i-1}(t,T_1):=\1_{\left\{t \in [0,T_1)\right\}}n^{\overline{\lambda}_{i-1} (T_1-t_{i-1})}\log^{\olambda_{i-1}\theta_{i-1} +1}(n)+\1_{\left\{t \geq T_1\right\}}n^{\overline{\lambda}_{i-1} (t-t_{i-1})}\log^{\olambda_{i-1}\theta_{i-1}}(n).
\end{align}
\end{Assumption}
Notice that the first part of the inductive assumption is sufficient to deduce the existence of the convergence in Theorem~\ref{theo: main th for a path graph} as soon as it is proven up to step $i$. It will then remain to give an explicit form of the law of the limiting r.v. and the polynomial function.

In all what follows, we will separate the proofs for the case $i=1$ and the case $i\geq 2$, as the first case is the initialization step of the induction.

Our first step is to prove that, with high probability, no mutation appears too early. Avoiding the event on which mutations appear early is essential, since it coincides with the event on which the limiting values are of a higher order than expected, which makes their limiting expectation infinite.

\subsection{Cutting-off early mutations}

We start this section by showing that $t^\pn_i$ is a good deterministic approximation for the waiting time to first cell of trait $i$. Indeed, in the next Lemma we show that for all $\varepsilon>0$ and $i \in \mathbb{N}$, there exists a time constant $T>0$ and an integer $N \in \N$ such that for all $n\geq N$, there is no mutant cell in the subpopulation $Z_j^\pn$ up to time $t^\pn_j-T$ for all traits $j \leq i$ with probability at least $1-\varepsilon$. To state the Lemma, we introduce for all $i \in \mathbb{N}$, $T>0$ and $n \in \mathbb{N}$ the event
\begin{align}
    E_{i}^\pn(T):= \bigcap_{j=1}^i\Big\{ K_{j-1,1}^\pn(t^\pn_j-T)=0\Big\}.
\end{align}
\begin{lemma}\label{Lem: no early mutant}
    Let $i \in \mathbb{N}$ and $\eps>0$. For $i \geq 2$, assume the assumption~\ref{ass: induction} at trait $i-1$. Then, there exist $T>0$ and $N \in \N$ such that for all $n\geq N$,
    \begin{align} \label{bigsetEi}
        \mP \big(E_{i}^\pn(T)\big) \geq 1-\varepsilon, 
    \end{align}
    Moreover, we can find $T>0$ and a sequence $(n_k)_{k\geq 1}\in \N$ that converges to $\infty$, such that
    \begin{align}\label{set_Fi}
        \mP \big(F_{i}\big) \geq 1-\varepsilon, \text{ with } F_{i}=\bigcap_{k\geq 0} E_{i}^{(n_k)}(T).
    \end{align}
\end{lemma}

\begin{proof} 
We structure the proof into 3 steps. In the two first steps, we prove \eqref{bigsetEi} starting by treating the case $i=1$ before moving on to $i \geq 2$ assuming \ref{ass: induction} up to trait $i-1$. The main idea consists of bounding the intensity of the mutation process $K_{i-1,1}^\pn$ at time $\tin-T$ by a r. v. independent from $n$. We then proceed by showing that the process $N_{i-1}$ evaluated at this latter r.v. is w.h.p., with respect to $T$, null. In the third step, we then prove \eqref{set_Fi}.

    \textbf{Step 1: Case $i=1$:} 
By definition, $E^\pn_1(T)=\big{\{} K_{0,1}^\pn\big(t_1\log n-T\big)=0\big{\}}$. For all $\widetilde{\varepsilon}>0$ and $t >0$, let $C_{\widetilde{\varepsilon},t}:=\big{\{} \sup_{s \in [t,\infty]} \big{\vert}e^{-\lambda_0 s}Z_{0}(s)-Z_0^\infty\big{\vert}\leq \widetilde{\varepsilon}\big{\}}.$ As $Z_0^\infty$ is the almost sure time limit of the positive martingale $(e^{-\lambda_0 s}Z_{0}(s))_{s \geq 0}$, it follows that there exists $t>0$ such that 
\begin{align} \label{Eq:difference Z_0 and Z_0_infty}
    \mP \big( C_{\widetilde{\varepsilon},t}\big) \geq 1-\frac{\varepsilon}{2}.
\end{align}
Using the a. s. bound \eqref{C4:Eq: monotonecoupling}, on $C_{\widetilde{\varepsilon},t}$, we a.s. have for any $n \in \N$
\begin{align}
\label{Eq:7}
    &K_{0,1}^\pn( t_1 \log n -T) \leq N_0 \Big( t \alpha_0 \mu_0^\pn \sup_{s \in [0,t]} Z_0(s) +\int_t^{t_1\log n-T} \alpha_0 \mu_0^\pn e^{\lambda_0 s}(Z_0^\infty+\weps) ds\Big).
\end{align}
Since $t$ is fixed, the r.v. $\sup_{v \in [0,t]}Z_{0}(v)$ is finite a. s., implying that
\begin{align}
    t \alpha_0 \mu_0^\pn \sup_{s \in [0,t]} Z_0(s) \longrightarrow 0, \quad \text{a.s. as } n \longrightarrow \infty,
\end{align}
because $\mu_0^\pn \to 0$ when $n \to
\infty$. Additionally, by definition of $t_1=\ell_0/\lambda_0$,
\begin{align}
    \int_t^{t_1 \log n -T} \alpha_0 \mu_0^\pn e^{\lambda_0 s} (Z_0^\infty+\weps) ds \leq \frac{\alpha_0 (Z_0^\infty+\weps)}{\lambda_0} \big( \mu_0^\pn n^{\ell_0}\big) e^{-\lambda_0 T}.
\end{align}
Since $\mu_0^\pn n^{\ell_0} \to \mu_0$ when $n \to \infty$, there exists $N \in  \mathbb{N}$ such that for all $n \geq N$, on $C_{\widetilde{\varepsilon},t}$, we have
\begin{align} \label{Eq:K01_leq_N0}
    K_{0,1}^\pn(t_1 \log n -T) \leq N_0 \Big( 2\frac{\alpha_0 \mu_0 (Z_0^\infty+\weps)}{\lambda_0} e^{-\lambda_0 T}\Big). 
\end{align}
As $N_0 \big( 2\frac{\alpha_0 \mu_0 (Z_0^\infty+\weps)}{\lambda_0} e^{-\lambda_0 T}\big)$ is a mixed Poisson random variable, and since $Z_0^\infty$ and $N_{0}$ are independent, we write
\begin{align}
    &\mathbb{P} \Big( N_0 \Big(  2\frac{\alpha_0 \mu_0 (Z_0^\infty+\weps)}{\lambda_0} e^{-\lambda_0 T}\Big) =0\Big)= \frac{\beta_0}{\alpha_0}\exp \Big(- 2\frac{\alpha_0 \mu_0 \widetilde{\varepsilon}}{\lambda_0} e^{-\lambda_0 T} \Big)  \\
    & \quad + \frac{\lambda_0}{\alpha_0} \int_0^\infty  \frac{\lambda_0}{\alpha_0} e^{-\frac{\lambda_0}{\alpha_0} w}\exp \Big( - 2\frac{\alpha_0 \mu_0 (w+\weps)}{\lambda_0} e^{-\lambda_0 T} \Big) dw \\
    & \quad \geq \exp \Big(- 2\frac{\alpha_0 \mu_0 \widetilde{\varepsilon}}{\lambda_0} e^{-\lambda_0 T} \Big)  \Bigg[ \frac{\beta_0}{\alpha_0}+\Big(\frac{\lambda_0}{\alpha_0}\Big)^2 \frac{1}{\frac{\lambda_0}{\alpha_0}+ \frac{2 \alpha_0 \mu_0 }{\lambda_0} e^{-\lambda_0 T}  }  \Bigg] \\
    & \quad \underset{T \to \infty}{ \longrightarrow} 1\label{Eq: no mutant cell computation},
\end{align}
where the first term comes from the event $\{Z_0^\infty=0\}$, which happens with probability $\beta_0/ \alpha_0$, and the second one from $\{Z_0^\infty>0\}$, which happens with probability $\lambda_0/\alpha_0$. Consequently, there exists $T>0$ such that 
\begin{align}
    \mathbb{P} \Big( N_0 \Big(  2\frac{\alpha_0 \mu_0 (Z_0^\infty+\weps)}{\lambda_0} e^{-\lambda_0 T}\Big) =0\Big) \geq 1- \frac{\varepsilon}{2}. 
\end{align}
Combining \eqref{Eq:difference Z_0 and Z_0_infty}, \eqref{Eq:K01_leq_N0} and \eqref{Eq: no mutant cell computation} we derive 
\begin{align}
    \forall \varepsilon>0, \, \exists \,  N  \in \mathbb{N}, \, \exists \, T>0, \text{ such that } \forall n\geq N \mP (E_{1}^\pn(T)) \geq 1-\varepsilon.
\end{align}

\textbf{Step 2: Case $i \geq 2$:} Let $i \geq 2$ and $\widetilde{t}_{i}:=(t_{i}+t_{i-1})/2>t_{i-1}$. By using the induction assumption~\ref{ass: induction} with $T_1=\tilde{t}_i$, we have that
\begin{align} \label{Eq: C widetilde(varepsilon)}
    \forall \widetilde{\varepsilon}>0, \, \lim_{n \to \infty}\mP \big( C_{\widetilde{\varepsilon},i-1}^\pn \big) \geq 1-\frac{\varepsilon}{2},
\end{align}
where 
\begin{align}
    C_{\widetilde{\varepsilon},i-1}^\pn:= \Big\{ \sup_{t \in [0,t_{i}]}\Big\vert \frac{Z_{i-1}^\pn (t \log n)}{d^\pn_{i-1} (t)}-\1_{\{t \geq \widetilde{t}_{i}\}}Z_{i-1}^{\infty}(t)\Big\vert \leq \widetilde{\varepsilon}\Big\},
\end{align}
and 
\begin{align}
    d^\pn_{i-1}(t):=\1_{\left\{t \in [0,\widetilde{t}_{i})\right\}}n^{\overline{\lambda}_{i-1} (\widetilde{t}_{i}-t_{i-1})}\log^{\olambda_{i-1}\theta_{i-1} +1}(n)+\1_{\left\{t \in \left[\widetilde{t}_{i},t_{i}\right]\right\}}n^{\overline{\lambda}_{i-1} (t-t_{i-1})}\log^{\olambda_{i-1}\theta_{i-1}}(n).
\end{align}
Let $\widetilde{\varepsilon}>0$. On $C_{\widetilde{\varepsilon},i-1}^\pn$, we a.s. have for all $n \in \N$ 
\begin{align}
\label{Eq:16}
    K_{i-1,1}^\pn \Big(t^\pn_{i}-T\Big) \leq N_{i-1} \Bigg( &\widetilde{t}_{i}  \alpha_{i-1} \Big( \mu_{i-1}^\pn n^{\ell_{i-1}}\Big) \widetilde{\varepsilon} n^{- \ell_{i-1}/2}\log^{\olambda_{i-1}\theta_{i-1}+2}(n) \\
    &  + \int_{\widetilde{t}_{i} \log n}^{t^\pn_{i} -T}\alpha_{i-1}\mu_{i-1}^\pn\left(Z_{i-1}^\infty(t_{i})+\weps\right)e^{\overline{\lambda}_{i-1} u}n^{- \overline{\lambda}_{i-1}t_{i-1}}\log^{\olambda_{i-1}\theta_{i-1}}(n) du \Bigg),
\end{align} 
where we use that $n^{\overline{\lambda}_{i-1} (\widetilde{t}_{i}-t_{i-1})}= n^{\ell_{i-1}/2}$ and that $Z_{i-1}^\infty$ is non-decreasing almost surely. Additionally, using that $n^{\overline{\lambda}_{i-1} (t^\pn_{i}-t_{i-1})} \log^{\olambda_{i-1} \theta_{i-1}}(n) =n^{\ell_{i-1}}$, we derive
\begin{align}
    &\int_{\widetilde{t}_{i} \log n}^{t^\pn_{i} -T}\alpha_{i-1}\mu_{i-1}^\pn\left(Z_{i-1}^\infty(t_{i})+\weps\right)e^{\overline{\lambda}_{i-1} u}n^{- \overline{\lambda}_{i-1}t_{i-1}}\log^{\olambda_{i-1}\theta_{i-1}}(n)du\\
    &\quad \leq  \frac{\alpha_{i-1}\Big(\mu_{i-1}^\pn n^{\ell_{i-1}}\Big)\left(Z_{i-1}^\infty(t_{i})+\weps\right)}{\overline{\lambda}_{i-1}}  e^{-\overline{\lambda}_{i-1} T}.
\end{align}
Since $\mu_{i-1}^\pn n^{\ell_{i-1}} \to \mu_{i-1}$ when $n \to \infty$, there exists $N \in \mathbb{N}$ such that for all $n \geq N$, on $C_{\widetilde{\eps},i-1}^\pn$, we have
\begin{align} \label{Eq:Ki1_leq_Ni}
    K_{i-1,1}^\pn \big(t^\pn_{i}-T\big) \leq N_{i-1} \Big( 2\frac{\alpha_{i-1}\mu_{i-1}\left(Z_{i-1}^\infty(t_{i})+\weps\right)}{\overline{\lambda}_{i-1}}  e^{-\overline{\lambda}_{i-1} T}\Big).
\end{align}
Similarly to \eqref{Eq: no mutant cell computation}, we obtain 
\begin{align}
    \mP\Big(N_{i-1} \Big( 2&\frac{\alpha_{i-1}\mu_{i-1}\left(Z_{i-1}^\infty(t_{i})+\weps\right)}{\overline{\lambda}_{i-1}}  e^{-\overline{\lambda}_{i-1} T}\Big)=0\Big)\geq\exp\Big(-2\frac{\alpha_{i-1}\mu_{i-1}\widetilde{\varepsilon}}{\overline{\lambda}_{i-1}}  e^{-\overline{\lambda}_{i-1} T}\Big) \Bigg[ \mP (Z_{i-1}^\infty(t_{i})=0)\\
    &\quad +\mP (Z_{i-1}^\infty(t_{i})>0)\int_{0}^{\infty} f_{Z_{i-1}^\infty (t_{i})}(w)\exp\Big(- 2\frac{\alpha_{i-1}\mu_{i-1} w }{\overline{\lambda}_{i-1}}  e^{-\overline{\lambda}_{i-1} T}\Big)dw \Bigg]\\
    &\quad \underset{T\to \infty}{\longrightarrow}1,
\end{align}
where $f_{Z_{i-1}^\infty(t_{i}) }$ denotes the density of $Z_{i-1}^\infty (t_{i})$ conditionally on $\{Z_{i-1}^\infty(t_{i}) >0 \}$, and the convergence is obtained using the dominated convergence theorem. 
Consequently, there exists $T>0$ such that 
\begin{align} \label{Eq:E widetilde(varepsilon)}
    \mP\Big(N_{i-1} \Big( 2\frac{\alpha_{i-1}\mu_{i-1}\left(Z_{i-1}^\infty(t_{i})+\weps\right)}{\overline{\lambda}_{i-1}}  e^{-\overline{\lambda}_{i-1} T}\Big)=0\Big) \geq 1- \frac{\varepsilon}{2}.
\end{align}
Combining \eqref{Eq: C widetilde(varepsilon)}, \eqref{Eq:Ki1_leq_Ni}, and \eqref{Eq:E widetilde(varepsilon)} we derive 
\begin{align}
    \forall \varepsilon>0, \, \exists \, N \in \N, \, \exists \, T>0, \text{ such that } \forall n\geq N, \; \mP \big(E_{i}^\pn(T)\big) \geq 1-\varepsilon.
\end{align}

\textbf{Step 3: Proof of \eqref{set_Fi}:}
Notice that the upper bounds in \eqref{Eq:K01_leq_N0} and \eqref{Eq:Ki1_leq_Ni} are independent from $n$. Hence, to obtain \eqref{set_Fi}, it suffices to find a set large enough where these bounds are true for an infinite sequence of integers $n$. We detail the proof in the case $i\geq 2$, and the case $i=1$ is similar (using the sets $(C_{\weps,t})_{t\geq 0}$). As in \eqref{Eq: C widetilde(varepsilon)}, according to the inductive assumption~\ref{ass: induction}, for all $k\in \N$, we can find $n_k\in \N$ such that for all $n\geq n_k$,
\begin{align}
    \mP \big( C_{\widetilde{\varepsilon},i-1}^\pn \big) \geq 1-\frac{\varepsilon}{2^{k+2}}.
    \end{align}
Without loss of generality, we can assume that $n_k$ is increasing and converges to $\infty$. Then by setting $C_i=\bigcap_{k\geq 0} C_{\widetilde{\varepsilon},i-1}^{(n_k)}$, we have that $\mP(C_i)\geq 1-\eps/2$ and  \eqref{Eq:Ki1_leq_Ni} is true for all $n_k$. Combining with \eqref{Eq:E widetilde(varepsilon)}, we deduce \eqref{set_Fi}.
\end{proof}
In the next Lemma we provide a useful bound on the mean value of the processes $Z_{i}^\pn(\tin + \cdot)$ conditioning on $E_{i}^\pn (T)$. More precisely, by this conditioning, it is not possible anymore for a mutant to appear so early that, in the case of a selective mutation, the growth reward counterbalance the probability cost of such event. Therefore, we capture a more accurate first-order approximation of the process $Z_i^\pn (\tin +\cdot)$ by cutting some negligible events. More precisely, the next Lemma shows that the conditional expectancy behaves with the same asymptotic growth as the one we want to capture for the subpopulation $i$. The main ingredient of the proof consists of studying an auxiliary birth and death branching process with immigration, starting at time $\tin-T$ with $0$ individual, for which we can control its expectancy, and such that on $E_{i}^\pn(T)$, the process $Z_{i}^\pn (\tin-T+\cdot)$ equals this latter process. 
\begin{lemma}\label{Lem:Expectation conditional no early mutants}
Let $T_2>0$, $\varepsilon>0$, $t\geq 0$ and $i \in \mathbb{N}$. If $i\geq 2$, assume the inductive assumption for trait $i-1$. According to Lemma~\ref{Lem: no early mutant}, there exist $T>0$ and $N\in \N$ such that, $\forall n\geq N$, $\mP(E_{i}^\pn(T)) \geq 1-\eps$. Then for all $n \geq N$, $t \in [0,T_2)$, and $u,s \in \R$
\begin{align}\label{eq_majCondExp}
   & \E\Big[Z_i^\pn \big( \tin +t \log n+u \log \log n+s\big) \Big\vert E_{i}^\pn(T)\Big] \leq \frac{T_2^i C_{i}}{1-\varepsilon}  \big( \mu \cdot n^\ell\big)_{\otimes, i} \; e^{(\olambda_i-\lambda_0) T}  n^{\overline{\lambda}_i t} \log^{\overline{\lambda}_i \theta_i(t,u) } (n)e^{\olambda_i s},
\end{align}
where 
\begin{align}
    &C_i:=\prod_{j=1}^{i}\alpha_{j-1} \Big(\1_{\{\lambda_j=\overline{\lambda}_{j-1}\}} +\1_{\{\lambda_j \neq \overline{\lambda}_{j-1}\}} \frac{1}{\vert \lambda_j-\overline{\lambda}_{j-1}\vert} \Big), \\
    &\big( \mu \cdot n^\ell\big)_{\otimes,i}:=\prod_{j=0}^{i-1} \mu_{j}^\pn n^{\ell_{j}}, \\  
    &\theta_i(t,u):=u+\1_{\{\lambda_i=\olambda_{i-1}\}} \frac{\1_{\{t >0\}} }{\olambda_i}. 
\end{align} 
\end{lemma}

\begin{proof}[Proof of Lemma \ref{Lem:Expectation conditional no early mutants}]
By definition of the conditional expectancy, we have
\begin{align} \label{Eq:Conditional Expectation Zi}
   & \E \Big[ Z_{i}^\pn \big( t_i^\pn +t \log n +u \log \log n +s\big) \Big\vert E_{i}^\pn(T) \Big] \\
   & \quad\leq \frac{1}{\mP \big(  E_{i}^\pn(T)\big)} \E \Big[ Z_i^\pn \big( t_i^\pn +t\log n+u \log \log n +s\big)  \1_{E_{i}^\pn(T) }\Big] \\
   & \quad \leq \frac{1}{1- \varepsilon} \E \Big[ \widetilde{Z}_i^\pn\Big(t_i^\pn +t\log n+u \log \log n+s \Big)\Big],
\end{align}
where $\widetilde{Z}_{0}^\pn=Z_0^\pn$ and for all $i\geq 1$, $\widetilde{Z}_{i}^\pn$ is a birth and death branching process with rates $\alpha_i^\pn$ and $\beta_i$, starting with $0$ individuals, whose immigration is given by 
\begin{align}
    \Big( \1_{ \{t \geq t_i^\pn-T \} }\alpha_{i-1} \mu_{i-1}^\pn \widetilde{Z}_{i-1}^\pn (t) \Big)_{t \geq 0}.
\end{align}
We will now work on the subpopulation $\widetilde{Z}_i^\pn$ and prove the following bound on it. 
\begin{lemma}\label{Lem:Expectation widetilde Z}
Let $T_2>0$. For $n$ large enough, we have for any $t \in [0,T_2)$, and $u, s \in \R$
\begin{align}\label{eq_majExpTildeZ}
    \hspace{-0.5cm}\E \Big[ \widetilde{Z}_{i}^\pn (t_i^\pn +t\log n+u \log \log n+s) \Big] &\leq  T_2^i C_{i} \big( \mu \cdot n^\ell\big)_{\otimes, i} e^{(\olambda_i-\lambda_0) T}n^{\overline{\lambda}_i t} \log^{\olambda_i \theta(t,u)}(n) e^{\olambda_i s}.
\end{align}
\end{lemma}
\begin{proof}[Proof of Lemma \ref{Lem:Expectation widetilde Z}]
For any tuple $(t,u,s)$ such that $t_i^\pn +t\log n+u \log \log n+s \leq \tin-T$, the bound trivially holds. We now assume that $t_i^\pn +t\log n+u \log \log n+s \geq \tin-T$.  Let $\hat{Z}_{i}(\cdot)$ be the time-shifted process of $\widetilde{Z}_i^\pn$ with respect to $\tin-T$, i.e. for all $v \geq 0$,
$\hat{Z}_{i}^\pn(v):=\widetilde{Z}_{i}^\pn(t_i^\pn-T+v )$. This means that $\hat{Z}_{i}^\pn$ is a birth and death process with rates $\alpha_i^\pn$ and $\beta_i$, with immigration given by the rate $\big(\alpha_{i-1} \mu_{i-1}^\pn \widetilde{Z}_{i-1}^\pn(\tin -T+v)\big)_{v \geq 0}$, and starting with $0$ individuals. We introduce the classic martingale associated to $\hat{Z}_{i}^\pn$ (see for instance \cite[Lemma 3.5]{brouard2025genetic}) as   
$$\hat{M}_{i}^\pn(v):= \hat{Z}_{i}^\pn (v) e^{-\lambda_i^\pn v} -\int_0^v \alpha_{i-1} \mu_{i-1}^\pn \widetilde{Z}_{i-1}^\pn \big(t_i^\pn -T+w \big) e^{-\lambda_i^\pn w} dw.$$
In particular, it implies that 
\begin{align} \label{Eq: mean Z hat}
    \E \Big[ \hat{Z}_i^\pn (v)\Big]= \int_0^v \alpha_{i-1} \mu_{i-1}^\pn \E \Big[ \widetilde{Z}_{i-1}^\pn \big(\tin -T+w \big) \Big] e^{\lambda_i^\pn (v-w)} dw.
\end{align}
We will now prove \eqref{eq_majExpTildeZ} by induction. We start with the case $i=1$. Using that $\E [Z_0^\pn (w)]\leq e^{\lambda_0 w }$ for all $w \geq 0$, that $\lambda_1^\pn\leq \lambda_1$, that $t_1=\ell_0/\lambda_0$ such that $e^{\lambda t_1 \log n}=n^{\ell_0}$, and finally that $t<T_2$, we obtain that, for $n$ sufficiently large,
\begin{align}
    &\E\Big[\widetilde{Z}_{1}^\pn ((t_1+t) \log n+u \log \log n +s)\Big]=\E \Big[ \hat{Z}_{1}^\pn (t \log n+u \log \log n+T+s)\Big]\\
    & \quad  \leq \int_0^{t \log n+u \log \log n+T+s} \alpha_0 \mu_0^\pn \E \Big[Z_0^\pn \big( t_1 \log n -T +w\Big) \big] e^{\lambda_1(t \log n+u \log \log n +T +s-w)} dw \\
    & \quad \leq \alpha_0 \Big( \mu_0^\pn n^{\ell_0}\Big) n^{\lambda_1 t} \log^{\lambda_1 u}(n)  e^{(\lambda_1-\lambda_0) T} e^{\lambda_1 s}  \int_0^{t \log n+u \log \log n+T+s} e^{-(\lambda_1 -\lambda_0) w} dw \\
    & \quad  \leq \alpha_0 \Big( \mu_0^\pn n^{\ell_0}\Big)e^{(\lambda_1-\lambda_0)_+ T} \\
    & \hspace{3cm} \times \Big[\1_{\{\lambda_0 =\lambda_1\}} (t \log n+u \log \log n +T+s)+\1_{\{\lambda_0 \neq \lambda_1\}} \frac{1}{\vert \lambda_1 -\lambda_0 \vert} \Big] n^{\olambda_1 t} \log^{\olambda_1 u}(n) e^{\olambda_1 s}\\
    & \quad \leq T_2\alpha_0 \Big( \mu_0^\pn n^{\ell_0}\Big)e^{ (\lambda_1-\lambda_0)_+ T} \Big[\1_{\{\lambda_0 =\lambda_1\}} +\1_{\{\lambda_0 \neq \lambda_1\}} \frac{1}{\vert \lambda_1 -\lambda_0 \vert} \Big] n^{\olambda_1 t} \log^{\olambda_1 \theta_1(t,u)} (n) e^{\olambda_1 s},
\end{align}
where we use the notation $x_+:= x \vee 0$ for any $x \in \R$. This provides the result for $i=1$.

Let $i \geq 2$ and assume the result holds for $i-1$. From \eqref{Eq: mean Z hat} and since $\lambda_i^\pn \leq \lambda_i$, we derive 
\begin{align} \label{Eq: Eq mean Z hat 1}
    &\E[\widetilde{Z}_{i}^\pn(t_i^\pn +t\log n+u \log \log n+s)] =\E \Big[ \hat{Z}_{i}^\pn \Big(t \log n+u\log \log n+T+s\Big)\Big] \\
    & \quad \leq   n^{\lambda_i t} \log^{\lambda_i u} (n)e^{\lambda_i (T+s)}\int_0^{t \log n+u\log \log n +T+s } \alpha_{i-1} \mu_{i-1}^\pn  e^{-\lambda_i w}  \E \Big[\widetilde{Z}_{i-1}^\pn\Big(t_i^\pn -T+w\Big) \Big]  dw.
\end{align}
Observe that
\begin{align}
    t_i^\pn =t_{i-1}^\pn+\frac{\ell_{i-1}}{\olambda_{i-1}} \log n-(\theta_{i-1}-\theta_{i-2}) \log \log n,
\end{align} 
from which we derive by applying the induction assumption  
\begin{align} \label{Eq: Eq mean Z hat 2}
    \E \Big[\widetilde{Z}_{i-1}^\pn\Big(t_{i}^{(n)} -T+w\Big) \Big]&=\E \Big[\widetilde{Z}_{i-1}^\pn\Big(t_{i-1}^{(n)}+\frac{\ell_{i-1}}{\olambda_{i-1}} \log n -(\theta_{i-1} -\theta_{i-2})\log \log n -T+w\Big) \Big]  \\
    &  \leq T_2^{i-1} C_{i-1}\Big( \mu \cdot n^\ell\Big)_{\otimes, i-1}  e^{(\olambda_{i-1}-\lambda_{0})T} n^{\ell_{i-1}}  e^{\overline{\lambda}_{i-1} (w-T)}.
\end{align}
In addition, since $t<T_2$,  we have for $n$ sufficiently large 
\begin{align} \label{Eq: Eq mean Z hat 3}
    &n^{\lambda_i t} \log^{\lambda_i u} (n)  e^{(\lambda_i-\olambda_{i-1}) T}e^{\lambda_i s} \int_0^{t \log n+u \log \log n +T+s} e^{-(\lambda_i -\olambda_{i-1}) w} dw \\
    &  \quad \leq \Big[ \1_{ \{ \lambda_i=\olambda_{i-1}\} } (t \log n + u \log \log n +T+s) +\1_{ \{\lambda_i \neq \olambda_{i-1}\} } \frac{1}{
    \vert \lambda_i -\olambda_{i-1} \vert
    }\Big]\\
    & \hspace{3cm} \times n^{\olambda_i t} \log^{\olambda_i u} (n)  e^{(\lambda_i-\olambda_{i-1})_+ T}e^{\olambda_i s} \\
    &\quad  \leq T_2\Big[ \1_{ \{ \lambda_i=\olambda_{i-1}\} } +\1_{ \{\lambda_i \neq \olambda_{i-1}\} } \frac{1}{
    \vert \lambda_i -\olambda_{i-1} \vert
    }\Big] n^{\olambda_i t} \log^{\olambda_i \theta_i(t,u)} (n)  e^{(\lambda_i-\olambda_{i-1})_+ T}e^{\olambda_i s}.
\end{align}
Combining \eqref{Eq: Eq mean Z hat 1}, \eqref{Eq: Eq mean Z hat 2}, and \eqref{Eq: Eq mean Z hat 3} we obtain 
\begin{align}
     &\E[\widetilde{Z}_{i}^\pn(t_i^\pn +t\log n+u \log \log n+s)] \\
     & \quad \leq T_2^{i-1} C_{i-1} \alpha_{i-1} \Big(\mu \cdot n^\ell \Big)_{\otimes,i}e^{(\olambda_{i-1}-\lambda_0) T} \\
     & \qquad \times n^{\lambda_i t} \log^{\lambda_i u} (n) e^{(\lambda_i -\olambda_{i-1}) T} e^{\lambda_i s}\int_0^{t\log n+u \log \log n +T+s } e^{-(\lambda_i -\olambda_{i-1}) w} dw \\
     & \quad \leq T_2^i  C_{i} \Big(\mu \cdot n^\ell \Big)_{\otimes, i}e^{(\olambda_i-\lambda_0) T} n^{\olambda_i t} \log^{\olambda_i \theta_i(t,u)} (n) e^{\olambda_i s}.
\end{align}
\end{proof}
The proof is ended by plugging the bound from Lemma \ref{Lem:Expectation widetilde Z} into \eqref{Eq:Conditional Expectation Zi}.
\end{proof}

\subsection{$(Z_{i}^\pn(\tin))_{n\geq 0}$ converges in probability to a Luria-Delbrück distribution}
We define the following non-increasing process on $\N_0$
\begin{align} \label{Eq: K i-1 infty}
    K_{i-1}^\infty (t):= N_{i-1}\left(\frac{\alpha_{i-1}\mu_{i-1}}{\overline{\lambda}_{i-1}}Z_{i-1}^\infty(t_{i})e^{-\overline{\lambda}_{i-1} t}\right), \quad \forall t \geq 0,
\end{align}
and we denote its jumping times as
\begin{align}
    T_{i-1,k}^\infty:= \inf \Big\{t \geq 0: K_{i-1}^\infty (t) \leq K_{i-1}^\infty(0)-k \Big\}. 
\end{align}
From this process, we define the finite almost surely random variable
\begin{align} \label{Eq: chi i 0 infty}
    \chi_{i,0}^\infty:= \sum_{k=1}^{K_{i-1}^\infty(0)} Y_{i,K_{i-1}^\infty(0)-(k-1)}\big(T_{i-1,k}^\infty\big),
\end{align}
where $(Y_{i,j})_{j \in \N}$ is a sequence of i.i.d. birth and death branching process with rates $\alpha_i$ and $\beta_i$, constructed as \begin{align}
    \hspace{1cm}Y_{i,j}(t):=1+\int_{0}^{t}\int_{\mathbb{R}^{+}} \1_{\left\{\theta \leq \alpha_{i}Y_{i,j}(s^{-})\right\}}Q_{i,j}^{b}(ds,d\theta)-\int_{0}^{t}\int_{\mathbb{R}^{+}} \1_{\left\{ \theta \leq \beta_{i}Y_{i,j}(s^{-})\right\}} Q_{i,j}^{d}(ds,d\theta),
\end{align}
where $Q_{i,j}^{b}$ and $Q_{i,j}^{d}$ are the PPMs used in the construction of the birth and death processes $(Y_{i,j}^\pn)_{n\in \N}$; see \eqref{Eq: Yikn}. The distribution of $\chi_{i,0}^\infty$ is a Luria-Delbrück distribution. The next Lemma states that $Z_{i}^\pn (\tin)$ converges in probability to $\chi_{i,0}^\infty$. This generalizes the proof in \cite{cheek2018mutation} to a convergence in probability instead of only in distribution, and also includes a possibly non-integrable limiting intensity of the mutation process $\big(K_{i-1}^\infty(t)\big)_{t \in \R_+}$, through the possibly non-integrable random variable $Z_{i-1}^\infty(t_i)$.   
\begin{lemma}[Luria-Delbrück convergence]\label{lemma_coninitiale} Let $i\geq 1$ and, if $i\geq 2$, assume that the inductive assumption~\ref{ass: induction} is true for $i-1$. Then the number of mutant cells of trait $i$ at time $\tin$ converges in probability to $\chi^\infty_{i,0}$ as $n \to \infty$, i.e.
    \begin{align} \label{Eq:lemma_coninitiale}
        Z_{i}^\pn(\tin)\longrightarrow\chi^\infty_{i,0}, \quad \text{in probability as } n \longrightarrow \infty.
    \end{align}
\end{lemma}

\begin{proof}
    We detail the proof in the case $i\geq 2$, the case $i=1$ can be directly adapted from it by using the sets $C_{\widetilde{\varepsilon},t}$ defined for example in the proof of Lemma~\ref{Lem: no early mutant}.\\
    Recall the construction of $Z_{i,1}^\pn(\tin)$ and $K_{i-1,1}^\pn$, stated in \eqref{Eq: def Z i 1 and K i-1 1}. In order to facilitate the comparison between $Z_{i,1}^\pn(\tin)$ and $\chi_{i,0}^\infty$, we introduce a \textit{time-reversed} version (from $\tin$) of the jumping time of $K_{i-1,1}^\pn$ as 
    \begin{align} \label{Eq: T rev}
        T_{i-1,k}^{\pn,rev}&:= \inf \Big\{t \geq 0: N_{i-1,1} \Big(\int_0^{t_i^\pn -t} \alpha_{i-1} \mu_{i-1}^\pn Z_{i-1}^\pn (s) \, ds \Big) \leq K_{i-1,1}^\pn (\tin) -k \Big\}\\
        &=t_i^\pn-T^\pn_{i-1,K^\pn_{i-1,1}(t^\pn_i)-k+1}.
    \end{align}
  One can rewrite $Z_{i-1,1}^\pn (t_i^\pn)$ as
   \begin{align}
       Z_{i-1,1}^\pn (t_i^\pn)=\sum_{k=1}^{K_{i-1,1}^\pn\big(\tin \big)} Y^\pn_{i,K_{i-1,1}^\pn \big( \tin\big)-(k-1)}\Big(T_{i-1,k}^{\pn, rev}\Big),
   \end{align}
   from which the comparison with $\chi_{i,0}^\infty$ is more explicit; see \eqref{Eq: chi i 0 infty}. The proof strategy consists mainly of showing first that $K_{i-1,1}^\pn \big(\tin \big)=K_{i-1}^\infty(0)$ and that they are not too big with high probability and then on this event we prove that the time-reversed jumping times of $K_{i-1,1}^\pn$ converge in probability to those of $K_{i-1}^\infty$, i.e.
 \begin{align}
     T_{i-1,k}^{\pn,rev} \underset{n \to \infty}{\longrightarrow} T_{i-1,k}^\infty, \quad \text{ in probability,}
 \end{align}
 from which we can derive the Luria-Delbrück convergence. In addition, during the proof, we will work on a subset $\Omega_{i}^\pn:=C_{\weps,i-1}^\pn \cap E_{i}^\pn(T) \cap F_{i-1}$ defined as follows. Using the inductive assumption~\ref{ass: induction} for $i-1$ and $T_1=\widetilde{t}_i:=(t_i+t_{i-1})/2$, we have
\begin{align} \label{Eq: C widetilde(varepsilon) proba}
    \forall \widetilde{\varepsilon}>0, \forall \eps_1>0, \exists N_1 \in \N, \forall n \geq N_1, \, \mP \Big( C_{\widetilde{\varepsilon},i-1}^\pn\Big) \geq 1-\varepsilon_1,
\end{align}
where \begin{align} 
    C_{\widetilde{\varepsilon},i-1}^\pn:= \Big\{ \sup_{t \in [0,2t_i]}\Big\vert \frac{Z_{i-1}^\pn (t \log n)}{d^\pn_{i-1} (t)}-\1_{\{t \geq \widetilde{t}_i\}}Z_{i-1}^{\infty}(t)\Big\vert \leq \widetilde{\varepsilon}\Big\},
\end{align}
with 
\begin{align*}
    d^\pn_{i-1}(t):=\1_{\left\{t \in [0,\widetilde{t}_i)\right\}}n^{\overline{\lambda}_{i-1} (\widetilde{t}_i-t_{i-1})}\log^{\olambda_{i-1}\theta_{i-1}+1}(n)+\1_{\left\{t \in \left[\widetilde{t}_{i},t_{i}\right]\right\}}n^{\overline{\lambda}_{i-1} (t-t_{i-1})}\log^{\olambda_{i-1}\theta_{i-1}}(n),
\end{align*}
moreover, since $Z_{i-1}^\infty(t_i)$ is finite, there exists $M_{\eps_1}>0$ such that $\mP(F_{i-1})\geq 1-\eps_1$ with $F_{i-1}:=\{Z^\infty_{i-1}(t_i)\leq M_{\eps_1}\}$.
In Lemma \ref{Lem: no early mutant}, we have proven that 
\begin{align} \label{Eq: E i n T}
    \forall \eps_1>0, \exists N_2 \in \N, \exists \widetilde{T} >0, \forall n \geq N_2, \forall T \geq \widetilde{T}, \, \mP (E_{i}^\pn(T)) \geq 1-\eps_1,
\end{align}
where 
\begin{align}
    E_{i}^\pn(T):=  \bigcap_{j=1}^i\Big\{ K_{j-1,1}^\pn(t^\pn_j-T)=0\Big\}.
\end{align}
Let $\eps>0, \eta>0$. Our aim is to prove that there exists $N \in \N$ such that for all $n \geq N$ 
\begin{align}
    \mP\left( \left|Z^\pn_{i}(\tin)-\chi_{i,0}^{\infty}\right|\geq \eps \right) \leq \eta.
\end{align}
To this aim, for $K \in \N$, $T \geq \widetilde{T}$ and $n \geq N_1 \vee N_2$, we write
\begin{align}
    &\mP\left( \left|Z^\pn_{i}(\tin)-\chi_{i,0}^{\infty}\right|\geq \eps \right) \nonumber\\
    &=  \mP\Big( \Big|\sum_{k=1}^{K^\pn_{i-1,1}\big(\tin \big)}Y_{i,K^\pn_{i-1,1}\big(\tin \big)-(k-1)}^\pn\big(T_{i-1,k}^{\pn,rev}\big)-\sum_{k=1}^{K_{i-1}^\infty(0)} Y_{i,K_{i-1}^\infty(0)-(k-1)}\big(T_{i-1,k}^\infty\big)\Big|\geq \eps \Big) \nonumber\\
    &\leq \mP\left( \left(\Omega_{i}^\pn\right)^c\right) + \mP\left( \Omega_{i}^\pn \cap  \big\{ K_{i-1,1}^\pn(\tin ) \neq K_{i-1}^\infty(0) \big\}\right) \label{eq_majZ1} \\
    &\quad + \mP\left(  \Omega_{i}^\pn \cap  \big\{K_{i-1,1}^\pn(\tin ) = K_{i-1}^\infty(0)\geq K \big\}\right) \nonumber\\
    & \quad +\mP\left(\Big\{ \left|Z^\pn_{i}(\tin)-\chi_{i,0}^{\infty}\right|\geq \eps  \Big\} \cap  \Omega_{i}^\pn \cap  B_{i-1}^\pn(K) \right) 
\end{align}
where $B_{i-1}^\pn(K):=\big\{K_{i-1,1}^\pn(\tin ) = K_{i-1}^\infty(0)\leq K \big\}= \bigcup_{ \ell \leq K} D_\ell^\pn$, with $D_\ell^\pn:=\big\{K_{i-1,1}^\pn(\tin)= K_{i-1}^\infty(0)=\ell\big\}$ for any $\ell\in \N_0$. We will now bound every right-hand side term of \eqref{eq_majZ1}.

\noindent\textbf{First term of \eqref{eq_majZ1} :} From \eqref{Eq: C widetilde(varepsilon) proba} and \eqref{Eq: E i n T} we deduce that 
\begin{align} \label{Eq: First term}
\forall n \geq N_1 \vee N_2, \, \forall T \geq \widetilde{T}, \, \mP\left((\Omega_{i}^\pn)^c\right)=\mP\left( \left(C_{\widetilde{\varepsilon},i-1}^\pn\cap E_{i}^\pn(T)\cap F_{i-1}\right)^c\right) \leq 3\eps_1.    
\end{align} 
We can choose $\eps_1$  so that $3\eps_1 \leq \eta/4$. 

\noindent\textbf{Second term of \eqref{eq_majZ1} :} We use the fact that the r.v. $K_{i-1,1}^\pn(\tin )$ and $K_{i-1}^\infty$ are constructed with the same Poisson process $N_{i-1}$, alongside Jensen's inequality to find
\begin{align} \label{Eq:K neq K^infty}
    \mP&\left( \Omega_{i}^\pn \cap \big\{ K_{i-1,1}^\pn(\tin ) \neq K_{i-1}^\infty(0) \big\}\right)\\
    &\quad \leq \mP( \Omega_{i}^\pn) \Big(1-\E\Big[\exp\Big(-\alpha_{i-1}\Big|\int_0^{t_i^\pn}\mu_{i-1}^\pn Z_{i-1}^\pn(s)ds-\frac{\mu_{i-1}}{\olambda_{i-1}}Z^\infty_{i-1}(t_{i})\Big|\Big)  \Big| \Omega_{i}^\pn\Big]\Big)\\
    &\quad 
    \leq 1-\exp\Big(-\alpha_{i-1}\E\Big[\Big|\int_0^{t_i^\pn}\mu_{i-1}^\pn Z_{i-1}^\pn(s)ds-\frac{\mu_{i-1}}{\olambda_{i-1}}Z^\infty_{i-1}(t_{i})\Big|\Big| \Omega_{i}^\pn\Big]\Big).
\end{align}
Therefore, it remains to upper bound the conditional expectation,
\begin{align}\label{eq__condexpec}
    &\E\Big[\Big|\int_0^{t_i^\pn}\mu_{i-1}^\pn Z_{i-1}^\pn(s)ds-\frac{\mu_{i-1}}{\olambda_{i-1}}Z^\infty_{i-1}(t_{i})\Big|\Big| \Omega_{i}^\pn\Big] \nonumber\\
    &\hspace{2cm} \leq \E\Big[\int_0^{t_i^\pn-T}\mu_{i-1}^\pn Z_{i-1}^\pn(s) ds \Big| \Omega_{i}^\pn\Big] \\
    & \hspace{2cm} +\E\Big[\Big|\int_{t_i^\pn-T}^{t_i^\pn}\mu_{i-1}^\pn Z_{i-1}^\pn(s)ds-\frac{\mu_{i-1}}{\olambda_{i-1}}Z^\infty_{i-1}(t_{i})\Big|\Big| \Omega_{i}^\pn\Big].
\end{align}
To deal with the first term of the right-hand side of \eqref{eq__condexpec}, we use the same computations as in step 2 of the proof of Lemma~\ref{Lem: no early mutant} to find that on the event $C_{\widetilde{\varepsilon},i-1}^\pn\cap E_{i}^\pn(T)\supset \Omega_{i}^\pn$,
\begin{align} \label{Eq: negligible part intensity}
    \int_0^{t_i^\pn-T}\mu_{i-1}^\pn Z_{i-1}^\pn(s)ds\leq \mu^\pn_{i-1}n^{\ell_{i-1}}\left(\widetilde{t}_i\widetilde{\eps}n^{-\ell_{i-1}/2}\log^{\olambda_{i-1}\theta_{i-1}+2}(n)+\frac{\widetilde{\eps}+Z^{\infty}_{i-1}(t_{i})}{\olambda_{i-1}}e^{-\olambda_{i-1}T}\right).
\end{align}
From the definition of $F_{i-1}$, $Z^\infty_{i-1}(t_i)\leq M_{\eps_1}$ on $F_{i-1}$. We thus deduce that 
\begin{align} 
    \E\Big[\int_0^{t_i^\pn-T}\mu_{i-1}^\pn Z_{i-1}^\pn(s) ds \Big| \Omega_{i}^\pn\Big] \leq &\mu^\pn_{i-1}n^{\ell_{i-1}}\Big(\widetilde{t}_i\widetilde{\eps}n^{-\ell_{i-1}/2}\log^{\olambda_{i-1}\theta_{i-1}+2}(n) \\
    &+ \frac{\weps+M_{\eps_1}}{\olambda_{i-1}} e^{-\olambda_{i-1} T}\Big).
\end{align}
The first term $\mu^\pn_{i-1}n^{\ell_{i-1}} \widetilde{t}_i\widetilde{\eps}n^{-\ell_{i-1}/2}\log^{\olambda_{i-1}\theta_{i-1}+2}(n)$ converges to $0$ as $n \to \infty$, when the second one converges to $0$ as $T \to \infty$. We can therefore choose $T$ and $n$ large enough so that 
\begin{align} \label{Eq: negligible part mut intensity}
    \E\Big[\int_0^{t_i^\pn-T}\mu_{i-1}^\pn Z_{i-1}^\pn(s) ds \Big| \Omega_{i}^\pn\Big]  \leq \frac{\eta}{4\alpha_{i-1}}.
\end{align}
On the other hand, for the second term of \eqref{eq__condexpec}, we prove a slightly more general bound, that will also be used to bound the fourth term of \eqref{eq_majZ1}. For any $t \in [0,T]$, we have 
\begin{align} \label{Eq: diff intensity}
&\Big|\int_{t_i^\pn-T}^{t_i^\pn-t}\mu_{i-1}^\pn Z_{i-1}^\pn(s)ds-\frac{\mu_{i-1}}{\olambda_{i-1}}Z^\infty_{i-1}(t_{i}) e^{-\olambda_{i-1} t}\Big|\nonumber\\
&\quad \leq \Big|\int_{\frac{t_i^\pn-T}{\log n}}^{\frac{t_i^\pn-t}{\log n}}\mu_{i-1}^\pn n^{\ell_{i-1}}\left(\frac{Z_{i-1}^\pn(s\log n)}{n^{\olambda_{i-1}(s-t_{i-1})}\log^{\olambda_{i-1}\theta_{i-1}}(n)}-Z^\infty_{i-1}(t_{i})\right)e^{\olambda_{i-1}(s\log n-t^\pn_i)}\log (n) ds\Big|\nonumber\\
&\quad +\Big|\mu_{i-1}^\pn n^{\ell_{i-1}}\Big(1-e^{-\olambda_{i-1}(T-t)}\Big)-\mu_{i-1}\Big|\frac{Z^\infty_{i-1}(t_i)}{\olambda_{i-1}} e^{-\olambda_{i-1} t},
\end{align}
where we use that 
\begin{equation}\label{eq_inttemp}
\int_{\frac{t_i^\pn-T}{\log n}}^{\frac{t_i^\pn-t}{\log n}}e^{\olambda_{i-1}(s\log n-t^\pn_i)}\log (n) ds=\frac{1-e^{-\olambda_{i-1}(T-t)}}{\olambda_{i-1}} e^{-\olambda_{i-1} t}.
\end{equation}
In addition, according to the induction assumption~\ref{ass: induction} for $i-1$, there exists a deterministic polynomial function $P$ such that for all $s\geq t_{i-1}$, $Z^\infty_{i-1}(t_i)=\frac{P(t_i)}{P(s)}Z^\infty_{i-1}(s)$. Then, by uniform continuity, we can find $\delta\in (0,(t_{i}-t_{i-1})/2)$, such that for all $s\in [t_i-\delta,t_i+\delta]$,
$$
\left|\frac{P(s)}{P(t_i)}-1\right|\leq \weps.
$$
Now, notice that as soon as $n$ is large enough such that $(\theta_i\log\log n -T)/\log n \leq \delta$, it implies that $[ (t_i^\pn-T)/\log n, (t_i^\pn-t)/\log n ]$ is included in $[t_i-\delta,t_i+\delta]$ and thus, using this previous computations, and \eqref{eq_inttemp}, we deduce that on $C^\pn_{\widetilde{\eps},i-1}$, there exists $C>0$ such that for $n$ sufficiently large 
\begin{align} \label{Eq: diff intensity 2}
    &\Big|\int_{\frac{t_i^\pn-T}{\log n}}^{\frac{t_i^\pn-t}{\log n}}\mu_{i-1}^\pn n^{\ell_{i-1}}\left(\frac{Z_{i-1}^\pn(s\log n)}{n^{\olambda_{i-1}(s-t_{i-1})}\log^{\olambda_{i-1}\theta_{i-1}}(n)}-Z^\infty_{i-1}(t_{i})\right)e^{\olambda_{i-1}(s\log n-t^\pn_i)}\log (n) ds\Big| \\
    & \quad \leq \int_{\frac{t_i^\pn-T}{\log n}}^{\frac{t_i^\pn-t}{\log n}}\mu_{i-1}^\pn n^{\ell_{i-1}}\Big(\Big|\frac{Z_{i-1}^\pn(s\log n)}{n^{\olambda_{i-1}(s-t_{i-1})}\log^{\olambda_{i-1}\theta_{i-1}}(n)}-Z^\infty_{i-1}(s)\Big|+Z^\infty_{i-1}(t_{i})\Big|\frac{P(s)}{P(t_i)}-1\Big|\Big)\\
    & \hspace{3cm}\times e^{\olambda_{i-1}(s\log n-t^\pn_i)}\log (n) ds \\
    & \quad \leq \frac{\mu_{i-1}^\pn n^{\ell_{i-1}}}{\olambda_{i-1}}(1-e^{-\olambda_{i-1}(T-t)}) e^{-\olambda_{i-1} t} (Z^\infty_{i-1}(t_{i})+1)\widetilde{\eps} \\
    & \quad \leq C (Z^\infty_{i-1}(t_{i})+1)\widetilde{\eps}.
\end{align}
We further have that there exists $\widetilde{C}>0$ such that for $n$ large enough
\begin{align} \label{Eq: diff intensity 3}
    &\Big|\mu_{i-1}^\pn n^{\ell_{i-1}}\Big(1-e^{-\olambda_{i-1}(T-t)}\Big)-\mu_{i-1}\Big|\frac{Z^\infty_{i-1}(t_i)}{\olambda_{i-1}} e^{-\olambda_{i-1} t} \leq (\weps +\widetilde{C}e^{-\olambda_{i-1} T}) Z^\infty_{i-1}(t_i).
\end{align}
Combining the two previous computations and using the definition of $F_{i-1}$ again, we get 
\begin{align} 
    &\E\Big[\Big|\int_{t_i^\pn-T}^{t_i^\pn}\mu_{i-1}^\pn Z_{i-1}^\pn(s)ds-\frac{\mu_{i-1}}{\olambda_{i-1}}Z^\infty_{i-1}(t_{i})\Big|\Big| \Omega_{i}^\pn\Big] \\
    & \quad \leq {M_{\eps_1}}   \Big((C+1)\weps+ \widetilde{C} e^{-\olambda_{i-1} T}\Big)+C \weps.
\end{align}
We can choose $T$ large enough and then $\weps$ small enough, such that for $n$ sufficiently large
\begin{align} \label{Eq: cv intensity close tin}
    \E\Big[\Big|\int_{t_i^\pn-T}^{t_i^\pn}\mu_{i-1}^\pn Z_{i-1}^\pn(s)ds-\frac{\mu_{i-1}}{\olambda_{i-1}}Z^\infty_{i-1}(t_{i})\Big|\Big| \Omega_{i}^\pn\Big] \leq \frac{\eta}{4\alpha_{i-1}}.
\end{align}
Combining all together \eqref{Eq:K neq K^infty}, \eqref{eq__condexpec}, \eqref{Eq: negligible part mut intensity} and \eqref{Eq: cv intensity close tin} and using that $\exp(-x) \leq 1- x/2$ for $x$ small enough, we deduce 
\begin{align} \label{Eq: Second term}
    \mP \left( \Omega_{i}^\pn \cap  \big\{ K_{i-1,1}^\pn(\tin ) \neq K_{i-1}^\infty(0) \big\}\right) \leq 1-\exp(-2\eta/4) \leq \frac{\eta}{4}.
\end{align}
\noindent\textbf{Third term of \eqref{eq_majZ1} :} By noticing that 
\begin{align}
    \Omega_{i}^\pn \cap \{ K_{i-1,1}^\pn(\tin ) = K_{i-1}^\infty(0)\geq K \} \subseteq \{ \1_{E_{i-1}^\pn(T)} K_{i-1,1}^\pn(\tin ) \geq K \}
\end{align}
and by using Markov's inequality alongside Lemma \ref{Lem:Expectation conditional no early mutants}, we deduce that 
\begin{align}
    &\mP\left(  \Omega_{i}^\pn \cap  \big\{ K_{i-1,1}^\pn(\tin ) = K_{i-1}^\infty(0)\geq K \big\} \right)\leq \mP\left(  \1_{E_{i-1}^\pn(T)} K_{i-1,1}^\pn(\tin ) \geq K \right) \\
    &\hspace{2cm} \leq  K^{-1}\E \Big[\1_{E_{i-1}^\pn(T)} K_{i-1,1}^\pn(\tin )\Big] \\
    & \hspace{2cm} \leq \frac{1}{K(1-\eps_2)}  \int_0^{\tin} \alpha_{i-1} \mu_{i-1}^\pn \E[Z_{i-1}^\pn (s) \vert E_{i-1}^\pn(T)] ds\\
    & \hspace{2cm}=\frac{\alpha_{i-1} \mu_{i-1}^\pn}{K (1-\eps_2)} \int_{0}^{\tin -(t_{i-1}^\pn-T)}  \E[Z_{i-1}^\pn (t_{i-1}^\pn -T+s) \vert E_{i-1}^\pn(T)] ds \\
    & \hspace{2cm} \leq \frac{T_2^{i-1} C_{i-1}}{K(1-\eps_2)^2} \Big( \mu \cdot n^\ell\Big)_{\otimes,i-1} e^{(\olambda_{i-1}-\lambda_{0}) T} \alpha_{i-1} \mu_{i-1}^\pn  e^{-\olambda_{i-1} T}\int_{0}^{\tin -(t_{i-1}^\pn-T)} e^{\olambda_{i-1} s} ds   \\
    & \hspace{2cm} \leq \frac{T_2^{i-1} C_{i-1}}{K(1-\eps_2)^2 \olambda_{i-1}} \Big( \mu \cdot n^\ell\Big)_{\otimes,i} e^{(\olambda_{i-1}-\lambda_{0}) T} \\
    & \hspace{2cm} \underset{K \to \infty}{\longrightarrow}0.
\end{align}
Therefore, there exists $K_1 \in \mathbb{N}$ such that for any $K \geq K_1$ and any $n \in \N$
\begin{align} \label{Eq: Third term}
    \mP\left( \Omega_{i}^\pn \cap \big\{ K_{i-1,1}^\pn(\tin ) = K_{i-1,1}^\infty(0)\geq K  \big\}\right) \leq \frac{\eta}{4}.
\end{align}
\noindent\textbf{Fourth term of \eqref{eq_majZ1} :} The convergence of this last term will thus be proven for $K:=K_1$. Define 
\begin{align}
    I^\infty(t):=\frac{\alpha_{i-1} \mu_{i-1}}{\olambda_{i-1}} Z_{i-1}^\infty (t_i) e^{-\olambda_{i-1}t},
\end{align}
the intensity associated to the non-increasing process $(K_{i-1}^\infty(t))_{t \in \R_+}$, defined in \eqref{Eq: K i-1 infty}, going from $K_{i-1}^\infty(0)$ to $0$ almost surely. Recall its jumping time $T_{i,k}^\infty := \inf \{t \geq 0: N_{i-1}(I^\infty(t)) \leq k\}$. We start by comparing the intensity of the time-reversed mutation process and the limiting one. Let 
\begin{align}
    \Delta I^\pn_{\eps_2}(T):=\Big\{\sup_{t \in [0,T]} \Big\vert \int_0^{t_i^\pn-t} \alpha_{i-1} \mu_{i-1}^\pn Z_{i-1}^\pn (s) \,ds-I^\infty(t) \Big\vert \leq \eps_2\Big\}.
\end{align}
From \eqref{Eq: diff intensity}, \eqref{Eq: diff intensity 2}, and \eqref{Eq: diff intensity 3}, we have for any $t \in [0,T]$, on $C_{\widetilde{\eps}, i-1}^\pn$,
\begin{align} 
\Big|\int_{t_i^\pn-T}^{t_i^\pn-t}\mu_{i-1}^\pn Z_{i-1}^\pn(s)ds-\frac{\mu_{i-1}}{\olambda_{i-1}}Z^\infty_{i-1}(t_{i}) e^{-\olambda_{i-1} t}\Big| \leq \Big((C+1)\weps+ \widetilde{C} e^{-\olambda_{i-1} T}\Big) Z^\infty_{i-1}(t_{i}) +C \weps 
\end{align}
combined with \eqref{Eq: negligible part intensity}, it follows that on $C_{\widetilde{\eps}, i-1}^\pn$, 
\begin{align}
   &\sup_{t \in [0,T]} \Big|\int_{0}^{t_i^\pn-t}\mu_{i-1}^\pn Z_{i-1}^\pn(s)ds-\frac{\mu_{i-1}}{\olambda_{i-1}}Z^\infty_{i-1}(t_{i}) e^{-\olambda_{i-1} t}\Big| \\
   & \quad \leq \mu^\pn_{i-1}n^{\ell_{i-1}}\left(\widetilde{t}_i\widetilde{\eps}n^{-\ell_{i-1}/2}\log^{\olambda_{i-1}\theta_{i-1}+2}(n)+\frac{\widetilde{\eps}+Z^{\infty}_{i-1}(t_{i})}{\olambda_{i-1}}e^{-\olambda_{i-1}T}\right)\\
   & \quad +\Big((C+1)\weps+ \widetilde{C} e^{-\olambda_{i-1} T}\Big) Z^\infty_{i-1}(t_{i}) +C \weps.
\end{align}
Since $Z_{i-1}^\infty(t_i)<M_{\eps_1}$ on $F_{i-1}$, we can choose $\weps$ small enough and $T$ large enough such that for $n$ large enough 
\begin{align} \label{Eq: conv intensity mutation all time}
    \mP \Big(\Omega_i^\pn \cap B_{i-1}^\pn(K_1) \cap (\Delta I_{\eps_2}^\pn(T))^c\Big) \leq \frac{\eta}{12}. 
\end{align}
We define the following auxiliary non-increasing processes $K_{i-1}^{\infty,*}$, its intensity $I^{\infty,*}$ and its jumping times $T_{i-1,k}^{\infty,*}$ for any $* \in \{+,-\}$ and any $t \in [0,T]$,
\begin{align}
    &K_{i-1}^{\infty,*}(t):= N_{i-1} \big( I^{\infty,*}(t)\big) \quad \text{ with } \quad I^{\infty,*}(t):= I^\infty(t)*\eps_2, \\
    &T_{i-1, k}^{\infty,*}:= \inf \big\{ t \geq 0: K_{i-1, \eps_2}^{\infty, *} (t) \leq K_{i-1,\eps_2}^{\infty,*}(0)-k\big\}.
\end{align}
On $\Delta I_{\eps_2}^\pn (T)$ for any $t \in [0,T]$ we have
\begin{align}
    I^{\infty,-}(t) \leq \int_0^{\tin -t} \alpha_{i-1} \mu_{i-1}^\pn Z_{i-1}^\pn (s) ds\leq I^{\infty,+}(t).
\end{align}
In particular, this implies that on $E_{i}^\pn(T) \cap B_{i-1}^\pn(K_1) \cap \Delta I_{\eps_2}^\pn (T)$, for all $k \leq K_{i-1}^\infty(0)$,
\begin{align}
    \Big\vert T_{i-1,k}^{\pn, rev} -T_{i-1,k}^\infty \Big \vert \leq \Big( T_{i-1,k}^\infty - T_{i-1,k}^{\infty,-}\Big) \vee  \Big( T_{i-1,k}^{\infty,+}-T_{i-1,k}^\infty \Big).  
\end{align}
Moreover, for any $t \in [0,T]$, we have 
\begin{align}
    \Big\vert \Big( I_{\eps_2}^{\infty,-}\Big)^{-1}(I^\infty (t))-t \Big\vert  \vee \Big\vert \Big( I_{\eps_2}^{\infty,+}\Big)^{-1}(I^\infty (t))-t \Big\vert \leq \frac{1}{\olambda_{i-1}} \log \Big( 1+\frac{\olambda_{i-1}\eps_2}{\alpha_{i-1} \mu_{i-1} Z_{i-1}^\infty (t_i)} e^{\olambda_{i-1} T}\Big) \underset{\eps_2 \to 0}{\longrightarrow}0.
\end{align}
This holds for any $t \in [0,T]$, so in particular it holds for any jumping time of $K_{i-1}^\infty$. Let $F_{\eps_3}^\pn:=\Big\{ \Big\vert T_{i-1,k}^{\pn, rev} -T_{i-1,k}^\infty \Big \vert \leq \eps_3, \, \forall k \leq K_{i-1}^\infty(0) \Big\}$. Therefore, for any $\eps_3>0$, we can choose $\eps_2$ small enough such that 
\begin{align}
    \mP \Big(\Omega_{i}^\pn \cap B_{i-1}^\pn(K_1) \cap \Delta I_{\eps_2}^\pn (T)\cap (F_{\eps_3}^\pn)^c \Big) \leq \frac{\eta}{12}. 
\end{align}
From this latter equation and \eqref{Eq: conv intensity mutation all time}, we obtain 
\begin{align} \label{Eq: Fourth term 1}
    &\mP\left(\Big\{ \left|Z^\pn_{i}(\tin)-\chi_{i,0}^{\infty}\right|\geq \eps  \Big\} \cap   \Omega_{i}^\pn \cap B_{i-1}^\pn (K_1) \right) \\
    & \quad \leq \mP\left(\Omega_{i}^\pn \cap  B_{i-1}^\pn (K_1)   \cap \big(\Delta I_{\eps_2}^\pn (T)\big)^c\right) \\
    & \quad + \mP\left(\Omega_{i}^\pn \cap  B_{i-1}^\pn (K_1) \cap \Delta I_{\eps_2}^\pn (T) \cap (F_{\eps_3}^\pn)^c\right)  \\
    & \quad + \sum_{\ell=1}^{K_1} \sum_{k=1}^\ell\mP\Big(\Omega_{i}^\pn\cap D_\ell^\pn \cap  \Delta I_{\eps_2}^\pn (T) \cap F_{\eps_3}^\pn \\
    & \hspace{4cm} \cap  \Big\{\left|Y_{i,\ell -(k-1)}^\pn\big(T_{i-1,k}^{\pn,rev}\big)-Y_{i,\ell-(k-1)}\big(T_{i-1,k}^\infty\big)\right|\geq \frac{\eps}{\ell}  \Big\} \Big) \\
    & \quad \leq \frac{\eta}{6} +\sum_{\ell=1}^{K_1} \sum_{k=1}^\ell  \Big[\mP \Big( E_{i}^\pn(T) \cap \Big\{\left|Y_{i,\ell -(k-1)}^\pn\big(T_{i-1,k}^{\pn,rev}\big)-Y_{i,\ell-(k-1)}\big(T_{i-1,k}^{\pn,rev}\big)\right|\geq \frac{\eps}{2\ell}  \Big\}\Big) \\
    & \quad + \mP \Big( \Omega_{i}^\pn \cap D_\ell^\pn \cap  \Delta I_{\eps_2}^\pn (T) \cap F_{\eps_3}^\pn \cap \Big\{\left|Y_{i,\ell -(k-1)}\big(T_{i-1,k}^{\pn,rev}\big)-Y_{i,\ell-(k-1)}\big(T_{i-1,k}^\infty\big)\right|\geq \frac{\eps}{2\ell}  \Big\} \Big) \Big] \\
    & \quad \leq \frac{\eta}{6}+\sum_{\ell=1}^{K_1} \sum_{k=1}^\ell \Big[ \mP\Big(\sup_{t \leq T} \Big\vert Y_{i,k}^\pn (t)-Y_{i,k}(t) \Big\vert \geq \frac{\eps}{2 \ell} \Big)+ \mP \Big( \widetilde{N} \Big(\eps_3 (\alpha_i+\beta_i) \sup_{t \leq T+\eps_3}(Y_{i,k}(t)) \Big) \geq 1\Big)\Big],
\end{align}
where $\widetilde{N}(\cdot)$ represents a Poisson process with intensity $1$. We have
\begin{align}
    &\mP\Big(\sup_{t \leq T} \Big\vert Y_{i,k}^\pn (t)-Y_{i,k}(t) \Big\vert \geq \frac{\eps}{2 \ell} \Big) \leq \mP \Big( \sup_{t \leq T} \Big\vert Y_{i,k}^\pn (t) e^{-\lambda_i^\pn t}- Y_{i,k} (t) e^{-\lambda_i t}\Big\vert  \geq \frac{\eps}{4 \ell e^{\lambda_i T}}\Big) \\
    &\quad +\mP\Big(\sup_{t \leq T} \Big\vert Y_{i,k} (t) e^{-\lambda_i t}-Y_{i,k}(t) e^{-\lambda_i^\pn t} \Big\vert \geq \frac{\eps}{4 \ell e^{\lambda_i T}} \Big) \\
    & \quad \leq \frac{16C(\alpha_i,\beta_i)}{\eps^2} \ell^2 e^{2 \lambda_i T}\mu_{i}^\pn + \mP \Big( \sup_{t \leq T}\Big( Y_{i,k}(t) e^{-\lambda_i t} \Big)\geq \frac{\eps}{8 \ell \alpha_i \mu_i^{(n)} T e^{\lambda_i T}} \Big) \\
    & \quad \leq \frac{16C(\alpha_i,\beta_i)}{\eps^2} \ell^2 e^{2 \lambda_i T}\mu_{i}^\pn +\frac{8\alpha_i }{\eps} \ell T e^{\lambda_i T}\mu_i^\pn
\end{align}
where we use \cite[Lemma 3.1]{brouard2025genetic}, that $\sup_{t \leq T}\vert e^{\alpha_i \mu_i^\pn t}-1\vert=e^{\alpha_i \mu_i^\pn T}-1 \leq 2 \alpha_i \mu_i^\pn T$ for $n$ large enough, and Doob's inequality for the martingale $(Y_{i,k}(t) e^{-\lambda_i t})_{t \geq 0}$. Since $\mu_i^{(n)} n^{\ell_i} \to \mu_i$, there exists a constant $C(\alpha_i ,\beta_i,T,\eps)>0$ such that 
\begin{align}
    \sum_{\ell=1}^{K_1} \sum_{k=1}^\ell \mP\Big(\sup_{t \leq T} \Big\vert Y_{i,k}^\pn (t)-Y_{i,k}(t) \Big\vert \geq \frac{\eps}{2 \ell} \Big) \leq C(\alpha_i,\beta_i,T,\eps) K_1^4 n^{-\ell_i}.
\end{align}
Now using Markov inequality we derive 
\begin{align}
    \mP \Big( \widetilde{N} \Big(\eps_3 (\alpha_i+\beta_i) \sup_{t \leq T+\eps_3}(Y_{i,k}(t)) \Big) \geq 1\Big) \leq  \eps_3 (\alpha_i +\beta_i) \E[\sup_{t \leq T+\eps_3}(Y_{i,k}(t))] \underset{\eps_3 \to 0}{\longrightarrow}0.
\end{align}
Therefore, there exists a constant $\widetilde{C}(\alpha_i,\beta_i,T) >0$ such that 
\begin{align}
   & \sum_{\ell=1}^{K_1} \sum_{k=1}^\ell \Big[ \mP\Big(\sup_{t \geq T} \Big\vert Y_{i,k}^\pn (t)-Y_{i,k}(t) \Big\vert \geq \frac{\eps}{2 \ell} \Big) + \mP \Big( \widetilde{N} \Big(\weps (\alpha_i+\beta_i) \sup_{t \leq T+\eps_2}(Y_{i,k}(t)) \Big) \geq 1\Big)\Big] \\
    & \quad \leq C(\alpha_i \beta_i, T, \eps) n^{-\ell_i} K_1^4 +\widetilde{C}(\alpha_i,\beta_i,T) K_1^2 \eps_3,
\end{align}
and one can choose $\eps_3$ small enough such that for $n$ large enough with have 
\begin{align}
    &\sum_{\ell=1}^{K_1} \sum_{k=1}^\ell\mP\Big(\Omega_{i}^\pn\cap D_\ell^\pn \cap  \Delta I_{\eps_2}^\pn (T) \cap F_{\eps_3}^\pn  \cap  \Big\{\left|Y_{i,\ell -(k-1)}^\pn\big(T_{i-1,k}^{\pn,rev}\big)-Y_{i,\ell-(k-1)}\big(T_{i-1,k}^\infty\big)\right|\geq \frac{\eps}{\ell}  \Big\} \Big) \leq \frac{\eta}{12},
\end{align}
and consequently, from \eqref{Eq: Fourth term 1}, we deduce 
\begin{align}\label{Eq: Fourth term}
    \mP\left(\Big\{ \left|Z^\pn_{i}(\tin)-\chi_{i,0}^{\infty}\right|\geq \eps  \Big\} \cap   \Omega_{i}^\pn \cap B_{i-1}^\pn (K_1) \right) \leq \frac{\eta}{4}. 
\end{align}
We obtain the convergence to the Luria-Delbrück distribution by combining \eqref{eq_majZ1}, \eqref{Eq: First term}, \eqref{Eq: Second term}, \eqref{Eq: Third term}, and \eqref{Eq: Fourth term}. 
\end{proof}

\subsection{Convergence for the sequence $(Z_{i,2}^\pn(t\log n))_{n\geq 0}$ and inductive assumption for $i$}

In order to prove the limiting behavior of the population $Z_i^\pn((t_i+t) \log n)$, we will compare it with $Z_i^\pn(t_i^\pn+S)$ for $S$ large enough, using the following martingale.
\begin{lemma}[Martingale]\label{prop_martingale}
We define the process $(M_{i,2}^\pn(t))_{t \geq 0}$ as   
\begin{align} \label{Eq: Mi2nt}
    M_{i,2}^\pn(t):= {Z}_{i,2}^\pn(t)e^{-\lambda_i^\pn t}-Z^\pn_i(\tin)  -\int_0^{t} \alpha_{i-1} \mu_{i-1}^\pn Z_{i-1}^\pn(\tin+s) e^{-\lambda_i^\pn s}ds, 
\end{align}
and the filtration $({\mathcal{F}}^\pn_{i,t})_{t\geq 0}$ as the minimal filtration containing the $\sigma$-algebra generated by the processes $(Z^\pn_j(s),j\leq i,s\leq \tin)$ and such that the PPM $Q^d_i$, $Q^b_i$, $Q^m_{i-1}$ and the process $(Z^\pn_{i-1}(\tin+t))_{t\geq 0}$ are adapted to it.\\
Then $(M_{i,2}^\pn(t))_{t \geq 0}$ is a martingale for the filtration $({\mathcal{F}}^\pn_{i,t})_{t\geq 0}$. It starts from $0$, and has quadratic variation 
\begin{align}
    \langle M_{i,2}^\pn \rangle_t= \int_0^t \alpha_{i-1} \mu_{i-1}^\pn e^{-2 \lambda_i^\pn s} Z_{i-1}^\pn(\tin+s)ds+(\alpha_i^\pn+\beta_i) \int_0^t e^{-2 \lambda_i^\pn s} {Z}_{i,2}^\pn(s) ds. 
\end{align}
\end{lemma}
The proof that $(M_{i,2}^\pn(t))_{t \geq 0}$ is a martingale and the computation of its quadratic variation are rather standard, using Ito's formula; see \cite[Lemma 3.5]{brouard2025genetic} for instance. 

\medskip

The remaining of the proof has to be separated between the selective case and the deleterious and neutral cases as the proofs are quite different. We start with the selective case.

\subsubsection{Selective Case}\label{subsec:selective case Z2}
In all this subsection, we will assume that $\lambda_i>\olambda_{i-1}$.
In this case, the limiting behavior is given by the intrinsic increase of the $i$-th population. The first step consists of identifying precisely the expected limit, which is done in the following lemma.

We set for all $t\geq 0$,
\begin{align}
    &\chi^\infty_i(t):=\chi^\infty_{i,0}+K^{\infty}_{i-1,2}(t)+\int_{0}^{t} \int_{\mathbb{R}^{+}} \1_{\left\{\theta \leq \alpha_i \chi^\infty_i(s-)\right\}}Q^b_i(ds,d\theta)-\int_{0}^{t} \int_{\mathbb{R}^{+}}\1_{\left\{ \theta \leq \beta_i \chi^\infty_i(s-)\right\}} Q_i^d(ds,d\theta), \\
    &K^{\infty}_{i-1,2}(t):=\int_{0}^{t} \int_{\mathbb{R}^{+}} \1_{\left\{\theta \leq \alpha_{i-1} \mu_{i-1} Z_{i-1}^{\infty}(t_i)e^{\olambda_{i-1}s-}\right\}}Q_{i-1}^m(ds,d\theta).
\end{align}

\begin{lemma}\label{lemma_convBDPI}
    The process $(\chi^{\infty}_i(t)e^{-\lambda_i t},t\geq 0)$ converges in probability towards an a.s. finite r.v., that we denote by $Z^\infty_{i}$.
\end{lemma}

\begin{proof}
    To avoid difficulties with the potential non-integrability of $Z^\infty_{i-1}(t_i)$ and/or $\chi^\infty_{i,0}$, we set a constant $m>0$ and define,
    \begin{align}
    \label{def_chim}
    \chi^{\infty,m}_i(t):=&\chi^\infty_{i,0}\1_{\{\chi^\infty_{i,0}\leq  m\}}+ \1_{\{Z^\infty_{i-1}(t_i)\leq  m\}}\int_{0}^{t} \int_{\mathbb{R}^{+}} \1_{\left\{\theta \leq \alpha_{i-1} \mu_{i-1} Z_{i-1}^{\infty}(t_i)e^{\olambda_{i-1}s-}\right\}}Q_{i-1}^m(ds,d\theta)\\
    &+\int_{0}^{t} \int_{\mathbb{R}^{+}} \1_{\left\{\theta \leq \alpha_i \chi^{\infty,m}_i(s-)\right\}}Q^b_i(ds,d\theta)-\int_{0}^{t} \int_{\mathbb{R}^{+}}\1_{\left\{ \theta \leq \beta_i \chi^{\infty,m}_i(s-)\right\}} Q_i^d(ds,d\theta).
\end{align}
Notice that on $\{\max(Z^\infty_{i-1}(t_i),\chi^\infty_{i,0})\leq  m\}$, $\chi^{\infty,m}_i(t)=\chi^\infty_i(t)$ for all $t\geq 0$. Our first step to prove the lemma is to study the limit of the normalized process $(e^{\lambda_i t}\chi^{\infty,m}_i(t))_{t\geq 0}$ when $t$ grows to infinity, whereas $m$ is fixed.

Using It\^o Formula, we obtain that
    \begin{equation}
    \label{decom_chiinfty}
        \chi^{\infty,m}_i(t)e^{-\lambda_it}=\chi^\infty_{i,0}\1_{\{\chi^\infty_{i,0}\leq  m\}}+M^{\infty,m}_i(t)+\1_{\{Z^\infty_{i-1}(t_i)\leq  m\}}\alpha_{i-1} \mu_{i-1} Z_{i-1}^{\infty}(t_i)\frac{1- e^{-(\lambda_i-\olambda_{i-1})t} }{\lambda_i-\olambda_{i-1}},
    \end{equation}
    where $(M^{\infty,m}_i(t),t\geq 0)$ is a martingale  w.r.t the filtration $$\mathcal{F}^\infty_i(t)=\sigma(\chi^\infty_{i,0},Z^\infty_{i-1}(t_i),\{Q^m_{i-1}(s,.), Q^b_{i}(s,.), Q^d_i(s,.), s\leq t\}).
    $$
    Then 
    \begin{equation}
        \max(-M^{\infty,m}_i(t), 0)\leq |\chi^\infty_{i,0}\1_{\{\chi^\infty_{i,0}\leq  m\}}|+\left\vert\1_{\{Z^\infty_{i-1}(t_i)\leq  m\}}\alpha_{i-1} \mu_{i-1} Z_{i-1}^{\infty}(t_i)\frac{1- e^{-(\lambda_i-\olambda_{i-1})t} }{\lambda_i-\olambda_{i-1}}\right\vert,
        \end{equation}
        which gives, since $\lambda_i>\olambda_{i-1}$,
        \begin{equation}
        \sup_{t\geq 0}\EE{ \max(-M^{\infty,m}_i(t), 0)}\leq m\left(1+ \frac{\alpha_{i-1}\mu_{i-1}}{\lambda_i-\olambda_{i-1}}\right).
    \end{equation}
    Thus using Doob's martingale convergence theorem (see Theorem 3.15 in~\cite{shreve1991brownian}), we deduce that there exists a  finite r.v. $ M^{\infty,m}_i$ for which $(M^{\infty,m}_i(t),t\geq 0)$ converges to a.s. when $t\to \infty$.

    From the uniqueness of the limiting point, we can notice that the sequence of r.v. $(M^{\infty,m}_i,m\geq 0)$ is nested in the following sense: for $m_1\leq m_2$, on $\{\max(Z^\infty_{i-1}(t_i),\chi^\infty_{i,0})\leq  m_1\}$, $M^{\infty,m_1}_i=M^{\infty,m_2}_i$. Thus set $\delta,\eps>0$, we can find $m_0$ such that $\mP(\max(Z^\infty_{i-1}(t_i),\chi^\infty_{i,0})\geq m_0)\leq \eps$. Then for any $m_1,m_2\geq m_0$, 
    \begin{equation}
        \pp{|M^{\infty,m_1}_i-M^{\infty,m_2}_i|\geq \delta}\leq \pp{\max(Z^\infty_{i-1}(t_i),\chi^\infty_{i,0})\geq  m_0}\leq \eps.
    \end{equation}
    In other words, $(M^{\infty,m}_i,m\geq 0)$ is a Cauchy sequence for the convergence in probability and thus, it convergences in probability to an a.s. finite r.v. $M^\infty_i$.

    Finally, we set $Z^\infty_i:=\chi^\infty_{i,0}+M^\infty_i+\frac{\alpha_{i-1}\mu_{i-1}}{\lambda_i-\olambda_{i-1}}Z^\infty_{i-1}(t_i)$. Let us prove the convergence in probability of the initial sequence towards this r.v. Set $\delta, \eps>0$. There exists $m$ such that $\mP(\max(Z^\infty_{i-1}(t_i),\chi^\infty_{i,0})\geq m)\leq \eps/2$, and
    \begin{align}
       & \pp{|\chi^\infty_i(t)e^{-\lambda_i t}-Z^\infty_i|\geq \delta}\\
       &\leq \frac{\eps}{2}+ \pp{|\chi^{\infty,m}_i(t)e^{-\lambda_i t}-Z^\infty_i|\geq \delta, \; \max(Z^\infty_{i-1}(t_i),\chi^\infty_{i,0})\leq m}\\
       &\leq \frac{\eps}{2}+ \mP\bigg(\chi^\infty_{i,0}|\1_{\{\chi^\infty_{i,0}\leq  m\}}-1|+|M^{\infty,m}_i(t)-M^\infty_i|\\
       &\qquad+\frac{ \alpha_{i-1} \mu_{i-1} Z_{i-1}^{\infty}(t_i) }{\lambda_i-\olambda_{i-1}}\left|\1_{\{Z^\infty_{i-1}(t_i)\leq  m\}}(1- e^{-(\lambda_i-\olambda_{i-1})t})-1\right|\geq \delta, \; \max(Z^\infty_{i-1}(t_i), \chi^\infty_{i,0})\leq m\bigg)\\
       &\leq \frac{\eps}{2}+ \mP\bigg(|M^{\infty,m}_i(t)-M^{\infty,m}_i|+\frac{ \alpha_{i-1} \mu_{i-1} m }{\lambda_i-\olambda_{i-1}} e^{-(\lambda_i-\olambda_{i-1})t}\geq \delta, \; \max(Z^\infty_{i-1}(t_i), \chi^\infty_{i,0})\leq m\bigg)\\
       &\leq \eps,
    \end{align}
    as soon as $t$ is sufficiently large. This ends the proof of Lemma~\ref{lemma_convBDPI}.
\end{proof}

We are now ready to prove the first part of the inductive assumption for $i$, associated with the process on $[T_1,T_2]$ and detailed in the following lemma. 
\begin{lemma}[Inductive assumption for $i$ and $t\geq T_1$]
\label{lem: first part of inductive ass}
    Let $i\geq 1$ and  $\overline{\lambda}_i=\lambda_i> \overline{\lambda}_{i-1}$. If $i\geq 2$, assume also that the inductive assumption~\ref{ass: induction} holds for $i-1$. Then  for any $0<T_1<T_2$, and for any $\weps>0$,
\begin{align}
    \mP \Big( \sup_{t \in [T_1,T_2]} \Bigg \vert \frac{Z_i^\pn ((t_i+t) \log n)}{n^{\lambda_i t} (\log n)^{\lambda_i \theta_i}}-Z_i^\infty \Bigg\vert \geq \weps\Big) \underset{n \to \infty}{\longrightarrow}0,
\end{align}
with 
$Z_i^\infty<\infty$ a.s. is the r.v. defined in Lemma~\ref{lemma_convBDPI}.
\end{lemma}

\begin{proof}
Recall that $\overline{\lambda}_i=\lambda_i> \overline{\lambda}_{i-1}$. Hence $\theta_i=\theta_{i-1}$.
By definition $$Z_i^\pn ((t_i+t) \log n)={Z}_{i,2}^\pn ((t_i+t) \log n-\tin)={Z}_{i,2}^\pn(\theta_i \log \log n+t \log n),$$ for all $t>0$, from which we write
\begin{align}
    \frac{Z_i^\pn ((t_i+t) \log n)}{n^{\lambda_i t} (\log n)^{\lambda_i \theta_i}}&= \frac{n^{\lambda^\pn_i t} (\log n)^{\lambda^\pn_i \theta_i}}{n^{\lambda_i t} (\log n)^{\lambda_i \theta_i}}\Bigg[M_{i,2}^\pn(\theta_i\log\log n+t\log n)- M_{i,2}^\pn(S) \\
    & + \int_{S }^{\theta_i\log\log n+t\log n} \alpha_{i-1} \mu_{i-1}^\pn Z_{i-1}^\pn(\tin+s) e^{-\lambda_i^\pn s}ds + Z_i^\pn (t_i^\pn +S) e^{-\lambda_i^\pn S} \Bigg]
\end{align}
with $S>0$, which will be fixed later. It follows from $\lambda_i^\pn \leq \lambda_i$ that 
$$n^{(\lambda^\pn_i-\lambda_i) t} (\log n)^{(\lambda^\pn_i-\lambda_i) \theta_i}\leq 1.$$
Thus for any $0<T_1<T_2$ and $\weps>0$, we derive 
\begin{align}
    &\mP \Big( \sup_{t \in [T_1,T_2]} \Bigg \vert \frac{Z_i^\pn ((t_i+t) \log n)}{n^{\lambda_i t} (\log n)^{\lambda_i \theta_i}}-Z_i^\infty \Bigg\vert \geq 5 \weps\Big) \\
    & \label{Eq: martingale part} \quad \leq \mathbb{P} \Bigg( \sup_{t \in [T_1,T_2]} \bigg\vert  M_{i,2}^\pn(\theta_i\log\log n+t\log n)- M_{i,2}^\pn(S)\bigg\vert \geq \weps  \Bigg) \\
    & \label{Eq: finite variation} \qquad + \mathbb{P} \Bigg( \int_{S }^{\theta_i\log\log n+T_2\log n} \alpha_{i-1} \mu_{i-1}^\pn Z_{i-1}^\pn(\tin+s) e^{-\lambda_i^\pn s}ds \geq \weps \Bigg) \\
    & \label{Eq: Z i S}\qquad\qquad +  \mathbb{P} \Big( \Big\vert Z_i^\pn (t_i^\pn +S)e^{-\lambda_i^\pn S}-\chi_i^\infty (S) e^{-\lambda_i S} \Big\vert \geq \weps\Big) \\
    & \label{Eq: term deterministe}
    \qquad\qquad +  \mathbb{P} \Big( \Big|\frac{n^{\lambda^\pn_i t} (\log n)^{\lambda^\pn_i \theta_i}}{n^{\lambda_i t} (\log n)^{\lambda_i \theta_i}}-1\Big|\cdot \Big\vert \chi_i^\infty (S) e^{-\lambda_i S} \Big\vert \geq \weps\Big) \\
    & \label{Eq: Z i infty} \qquad \qquad +  \mathbb{P} \Big( \Big\vert \chi_i^\infty (S) e^{-\lambda_i S} -Z_i^\infty \Big\vert \geq \weps\Big).
\end{align}
We will prove that each of the terms \eqref{Eq: martingale part}-\eqref{Eq: Z i infty} converges to $0$ when $n$ goes to infinity.

\noindent
\textbf{Term~\eqref{Eq: martingale part}:} We prove that it is uniformly upper bounded in the parameter $n$ by a decreasing exponential in the parameter $S$. To this aim, we first set $T>0$ and $n \in \N$ sufficiently large such that $\mP(E_{i}^\pn(T)) \geq 1-\eps$, from which we obtain the bound
\begin{align}
    \eqref{Eq: martingale part} \leq \eps+\mathbb{P} \Bigg( E_{i}^\pn(T)  \cap \Big\{\sup_{t \in [T_1,T_2]} \bigg\vert  M_{i,2}^\pn(\theta_i\log\log n+t\log n)- M_{i,2}^\pn(S)\bigg\vert \geq \weps  \Big\}\Bigg).
\end{align}
Then define the filtration $\widetilde{\mathcal{F}}^\pn_{i,t}:= \mathcal{F}^\pn_{i,\theta_i\log\log n+t\log n}$, for any $t \geq T(n):=S/\log n -\theta_i \log \log n/\log n$. $(M_{i,2}^\pn(\theta_i\log\log n+t\log n)- M_{i,2}^\pn(S))_{t \geq T(n)}$ is a martingale for the filtration $(\widetilde{\mathcal{F}}^\pn_{i,t})_{t \geq T(n)}$. Notice that
\begin{align}
&E_{i}^\pn(T) \cap \Big\{\sup_{t \in [T_1,T_2]} \Big\vert M_{i,2}^\pn(\theta_i\log\log n+t\log n)- M_{i,2}^\pn(S) \Big\vert \geq \weps\Big\}\\
&\quad =\Big\{ \sup_{t \in [T_1,T_2] } \1_{E_{i}^\pn(T)} \Big\vert M_{i,2}^\pn(\theta_i\log\log n+t\log n)- M_{i,2}^\pn(S) \Big\vert \geq \weps\Big\},
\end{align}
and by definition of the filtration (see Lemma~\ref{prop_martingale}), $E_{i}^\pn(T)$ is $\widetilde{\mathcal{F}}^\pn_{i,T(n)}$ measurable. Consequently, $$\left(\1_{E_i^\pn(T)} \Big\vert M_{i,2}^\pn(\theta_i\log\log n+t\log n)- M_{i,2}^\pn(S) \Big\vert\right)_{t\geq T(n)}$$ is a positive submartingale for the filtration $(\widetilde{\mathcal{F}}^\pn_{i,t})_{t \geq T(n)}$, for which we apply Doob's inequality (see Theorem 3.8 in~\cite{shreve1991brownian}) to find 
\begin{align} 
    \eqref{Eq: martingale part} &\leq\eps+ \mP \Big( \sup_{t \in [T_1,T_2]} \1_{E_i^\pn(T)} \Big\vert M_{i,2}^\pn(\theta_i\log\log n+t\log n)- M_{i,2}^\pn(S) \Big\vert \geq \weps \Big) \\
    & \leq \eps+\frac{1}{\weps^2 } \E \Big[ \1_{E_i^\pn(T)} \Big( M_{i,2}^\pn(\theta_i\log\log n+T_2\log n)- M_{i,2}^\pn(S)\Big)^2\Big] \\
    & \leq \eps+\frac{1}{\weps^2} \E \Big[\langle M_{i,2}^\pn\rangle_{\theta_i\log\log n+T_2\log n}- \langle M_{i,2}^\pn \rangle_{ S} \Big\vert E_i^\pn(T)\Big] \label{Eq: Doob delta martingale}
\end{align}
where for the last inequality we used Lemma \ref{Lem: indicator quad varia}. In addition, from Lemma \ref{prop_martingale}, we have 
\begin{align}
    \E \Big[ \langle M_{i,2}^\pn\rangle_{\theta_i\log\log n+T_2\log n}-& \langle M_{i,2}^\pn \rangle_{ S} \Big\vert E_i^\pn(T)\Big]\\ \leq & \int_{S}^{\theta_i\log\log n+T_2\log n} \alpha_{i-1} \mu_{i-1}^\pn e^{-2\lambda_i^\pn s} \E \Big[ Z_{i-1}^\pn(\tin+s) \Big\vert E_i^\pn (T) \Big] ds \\
    & + (\alpha_i+ \beta_i) \int_{S}^{\theta_i\log\log n+T_2\log n} e^{-2 \lambda_i^\pn s} \E \Big[  {Z}_{i,2}^\pn (s)\Big\vert  E_i^\pn(T)\Big] ds.
\end{align}
Since $E_i^\pn(T)=E_{i-1}^\pn(T) \cap \Big\{K_{i-1,1}^\pn(t_i^\pn-T)=0 \Big\}$, by definition of the conditional expectancy, and using Lemma \ref{Lem:Expectation conditional no early mutants} applied with $i-1$ and $(t,u,s)=(\frac{\ell_{i-1}}{\overline{\lambda}_{i-1}},-(\theta_{i-1}-\theta_{i-2}),s)$, we derive for all $s\in [S,\theta_i\log\log n+T_2\log n]$,
\begin{align}
    \E \Big[ Z_{i-1}^\pn(t_i^\pn+s) \Big\vert E_i^\pn (T) \Big] &\leq \frac{1}{\mathbb{P} (E_i^\pn (T))} \E \Big[ Z_{i-1}^\pn (t_i^\pn+s) \Big\vert E_{i-1}^\pn (T)\Big] \\
    & \leq \frac{T_2^{i-1} C_{i-1}}{(1- \varepsilon)^2} \Big( \mu \cdot n^\ell\Big)_{\otimes, i-1} \; e^{ (\olambda_{i-1}-\lambda_{0}) T} n^{\ell_{i-1}} e^{\overline{\lambda}_{i-1} s},
\end{align}
where we used that $\theta_{i-1}-\theta_{i-2}=\1_{\{\lambda_{i-1}=\olambda_{i-2}\}}/\olambda_{i-1}$. Then using again Lemma \ref{Lem:Expectation conditional no early mutants} with $i$ and $(t,u,s)=(0,0,s)$,
\begin{align}
    \E \Big[  {Z}_{i,2}^\pn (s)\Big\vert  E_i^\pn(T)\Big]=\E \Big[  Z_i^\pn (t_i^\pn +s)\Big\vert  E_i^\pn(T)\Big] \leq \frac{T_2^i C_i}{1-\varepsilon} \Big( \mu \cdot n^\ell\Big)_{\otimes,i} \; e^{(\olambda_i-\lambda_{0}) T}  e^{\olambda_i s}.
\end{align}
Thus, we derive, for $n$ large enough
\begin{align}
    &\E \Big[ \langle M_{i,2}^\pn\rangle_{\theta_i\log\log n+T_2\log n}- \langle M_{i,2}^\pn \rangle_{ S} \Big\vert E_i^\pn(T)\Big]\\
    &  \leq \frac{T_2^{i-1} C_{i-1}\alpha_{i-1} \Big(\mu \cdot n^{\ell} \Big)_{\otimes, i}}{(1-\varepsilon)^2} e^{(\olambda_{i-1}-\lambda_{0}) T} 
       \int_{S}^{\theta_i\log\log n+T_2\log n} e^{-(2 \lambda_i^\pn -\overline{\lambda}_{i-1}) s} ds \\
    & \quad + (\alpha_i +\beta_i) \frac{T_2^i C_i}{1-\varepsilon} \Big( \mu \cdot n^\ell\Big)_{\otimes,i} e^{ (\olambda_i-\lambda_{0})T} 
      \int_{S}^{\theta_i\log\log n+T_2\log n} e^{-(2 \lambda_i^\pn -\lambda_{i}) s} ds\\
    &  \leq  \frac{(T_2 \vee 1)^i \Big( \mu \cdot n^\ell\Big)_{\otimes,i}} {(1-\eps)^2} \Big[ C_{i-1} \alpha_{i-1} +(\alpha_i +\beta_i) C_i \Big] e^{(\olambda_i-\lambda_{0})T} \left[  \frac{e^{-(2 \lambda_i^\pn - \olambda_{i-1}) S}  }{2 \lambda_i^\pn - \olambda_{i-1}} + \frac{e^{-( 2\lambda_i^\pn -\lambda_i)S}}{2\lambda_i^\pn -\lambda_i} \right]\\
    & \leq \frac{(T_2 \vee 1)^i \Big( \mu \cdot n^\ell\Big)_{\otimes,i}} {(1-\eps)^2} \Big[ C_{i-1} \alpha_{i-1} +(\alpha_i +\beta_i) C_i \Big] e^{ (\olambda_i-\lambda_{0}) T} \frac{4e^{-\frac{\lambda_i}{2}S}}{\lambda_i},  \label{Eq: Espectancy delta martingale}
\end{align}
where the last line is obtained by using $2\lambda_i^\pn-\olambda_{i-1}\geq 2\lambda_i^\pn-\lambda_{i}\geq \lambda_i/2$ as soon as $n$ is sufficiently large.
Finally combining \eqref{Eq: Doob delta martingale} and \eqref{Eq: Espectancy delta martingale}, there exists $C>0$ (independent from $n$, $\eps$ and $S$) such that for $n$ large enough, we have  
\begin{align}
    \eqref{Eq: martingale part}  \leq \eps + \frac{C}{\widetilde{\varepsilon}^2(1-\varepsilon)^2} e^{ (\olambda_i-\lambda_{0})T}e^{-\frac{\lambda_i}{2}S}\label{eq_termmartingale}.
\end{align}

\noindent \textbf{Term~\eqref{Eq: finite variation}:} We now deal with the term \eqref{Eq: finite variation}, that is 
\begin{align}
    \mathbb{P} \Bigg( \int_{S }^{\theta_i\log\log n+T_2\log n} \alpha_{i-1} \mu_{i-1}^\pn Z_{i-1}^\pn(\tin+s) e^{-\lambda_i^\pn s}ds \geq \weps \Bigg).
\end{align}
Introduce the event 
\begin{align}
\label{def_Ain}
    A_{i-1}^\pn(\weps):= \Bigg\{ \sup_{s \in \Big[\frac{\ell_{i-1}}{2\overline{\lambda}_{i-1}},  \frac{\ell_{i-1}}{\overline{\lambda}_{i-1}}+T_2\Big] }\Bigg\vert \frac{Z_{i-1}^\pn ((t_{i-1}+s )\log n)}{n^{\overline{\lambda}_{i-1} s} (\log n)^{\overline{\lambda}_{i-1} \theta_{i-1}}}-Z_{i-1}^\infty(s)\Bigg\vert \leq \weps\Bigg\}.
\end{align}
By the induction assumption~\ref{ass: induction} for $i-1$, $\mathbb{P}(A_{i-1}^\pn(\weps)) \to 1$ as $n \to \infty$. Then by reordering the terms, we find
\begin{align} \label{Eq: variation finie calcul intermediaire}
    & \int_{S }^{\theta_i\log\log n+T_2\log n} \alpha_{i-1} \mu_{i-1}^\pn Z_{i-1}^\pn(\tin+s) e^{-\lambda_i^\pn s}ds \\
    & \quad =\int_{S }^{\theta_i\log\log n+T_2\log n} \alpha_{i-1} \Big(\mu_{i-1}^\pn n^{\ell_{i-1}}\Big)\frac{Z_{i-1}^\pn\Big(t_{i-1} \log n+ \Big( \frac{\ell_{i-1}}{\olambda_{i-1}}-\theta_{i-1} \frac{\log \log n}{\log n} +\frac{s}{\log n}\Big)\log n \Big)}{n^{\ell_{i-1}} e^{\olambda_{i-1} s}} \\
    & \quad \hspace{5cm} \times e^{-(\lambda_i^\pn -\olambda_{i-1})s}ds.
\end{align}
Under the event $A_{i-1}^\pn(\weps)$, using that $Z_{i-1}^{\infty}(\cdot)$ is non-decreasing and that $(\mu_{i-1}^\pn n^{\ell_{i-1}}, \lambda_i^\pn ) \to (\mu_{i-1},\lambda_i)$ as $n \to \infty$, we derive that for $n$ large enough
\begin{align}
    \eqref{Eq: variation finie calcul intermediaire} &\leq  2 \alpha_{i-1} \mu_{i-1}\Big[ Z_{i-1}^{\infty}\Big( \frac{\ell_{i-1}}{\olambda_{i-1}}+T_2\Big) +\weps \Big] \int_{S }^{\theta_i\log\log n+T_2\log n}e^{-(\lambda_i^\pn -\olambda_{i-1})s}ds \\
    & \leq  2 \alpha_{i-1} \mu_{i-1} \Big[Z_{i-1}^{\infty}\Big( \frac{\ell_{i-1}}{\olambda_{i-1}}+T_2\Big) +\weps \Big]   \frac{2e^{-\frac{\lambda_i -\olambda_{i-1}}{2}S}}{\lambda_i -\olambda_{i-1}},
\end{align}
where for the last inequality we used that $\lambda_i^\pn -\olambda_{i-1} \geq (\lambda_i-\olambda_{i-1})/2$ for $n$ sufficiently large. Consequently, for $n$ large enough, in particular such that $\mP (A_{i-1}^\pn(\weps)) \geq 1-\eps$, we get
\begin{align}\label{eq_termfinitevariation}
    \eqref{Eq: finite variation} \leq \eps +\mP \Big( Z_{i-1}^\infty \Big( \frac{\ell_{i-1}}{\olambda_{i-1}}+T_2\Big) \geq \frac{(\lambda_i-\olambda_{i-1})\weps e^{\frac{\lambda_i-\olambda_{i-1}}{2} S}}{4 \alpha_{i-1} \mu_{i-1}}-\weps \Big).
\end{align}
Recall that $\lambda_i>\bar\lambda_{i-1}$ and $Z_{i-1}^\infty \Big( \frac{\ell_{i-1}}{\olambda_{i-1}}+T_2\Big)<\infty$ a.s.. We thus can set $S_0$ large enough such that for all $S\geq S_0$,
$$
\mP \Big( Z_{i-1}^\infty \Big( \frac{\ell_{i-1}}{\olambda_{i-1}}+T_2\Big) \geq \frac{(\lambda_i-\olambda_{i-1})\weps e^{\frac{\lambda_i-\olambda_{i-1}}{2} S}}{4 \alpha_{i-1} \mu_{i-1}}-\weps \Big)\leq \eps.
$$
In addition with~\eqref{eq_termmartingale} and~\eqref{eq_termfinitevariation}, this allows us to conclude that $\eqref{Eq: martingale part}+\eqref{Eq: finite variation}\leq 4\eps$ as soon as $n$ is large enough and $S$ is large enough such that $S\geq S_0$ and $\frac{C}{\widetilde{\varepsilon}^2(1-\varepsilon)^2} \prod_{j=1}^{i} e^{T (\lambda_j-\overline{\lambda}_{j-1})_+}e^{-\frac{\lambda_i}{2}S} \leq \eps$. 

\noindent \textbf{Term~\eqref{Eq: Z i infty}:} Moreover, notice that the convergence to $0$ when $S\to \infty$ for the term \eqref{Eq: Z i infty} is given by Lemma~\ref{lemma_convBDPI}. Thus, we can find $S_1\geq S_0$ such that for all $S\geq S_1$, and all $n$ large enough,
\begin{equation}
\eqref{Eq: martingale part}+\eqref{Eq: finite variation}+\eqref{Eq: Z i infty}\leq 5\eps.
\end{equation}

\noindent \textbf{Term \eqref{Eq: term deterministe} :} Let us now deal with the term~\eqref{Eq: term deterministe} for $S:=S_1$. As soon as $S$ is fixed, we obviously have that $\vert \chi_i^\infty (S) e^{-\lambda_i S} \vert<\infty$ a.s.. Adding the fact that $n^{(\lambda^\pn_i-\lambda_i) t} (\log n)^{(\lambda^\pn_i-\lambda_i) \theta_i}\to 1$, we directly deduce that for $n$ large enough,
$$
\mathbb{P} \Big( \Big|\frac{n^{\lambda^\pn_i t} (\log n)^{\lambda^\pn_i \theta_i}}{n^{\lambda_i t} (\log n)^{\lambda_i \theta_i}}-1\Big|\cdot \Big\vert \chi_i^\infty (S) e^{-\lambda_i S} \Big\vert \geq \weps\Big)\leq \eps.
$$

\noindent \textbf{Term \eqref{Eq: Z i S} :} To complete the proof, it finally remains to deal with the term~\eqref{Eq: Z i S} where we fix $S:= S_1$. Let us introduce the event
\begin{align}
    \tilde{A}_i^\pn (T,m):= A_{i-1}^\pn(\eps_0)\cap E_{i}^\pn(T) \cap \{\chi_{i,0}^\infty \leq m\} \cap \{Z_{i-1}^\infty (t_i) \leq m\} \cap \{Z_{i}^\pn (t_i^\pn) =\chi_{i,0}^\infty\},
\end{align}
where $\eps_0$ will be formally set in the following. We have $\mP (\tilde{A}_i^\pn(T,m)) \geq 1-\eps$ for $n,m$ and $T$ large enough (according to Lemma~\ref{Lem: no early mutant}, Lemma~\ref{lemma_coninitiale}, the induction assumption and the a.s. finiteness of the r.v.). First, notice that $\chi_i^\infty(\cdot)={\chi}_i^{\infty,m} (\cdot)$ on $\tilde{A}_i^\pn (T,m)$, where  the process $(\chi_i^{\infty,m}(t))_{t\geq 0}$ has been defined in the proof of Lemma~\ref{lemma_convBDPI}. Thus, as soon as $n$ is sufficiently large, using that $\lambda_i^\pn \geq \lambda_i/2$ and Markov's inequality 
\begin{align}
 \eqref{Eq: Z i S} &\leq \eps+ \mP \Big( \Big\vert Z_i^\pn (t_i^\pn +S)e^{-\lambda_i^\pn S}-\chi_i^{\infty,m} (S) e^{-\lambda_i S} \Big\vert\geq \weps,{\tilde{A}^\pn_i(T,m)}\Big), \\ 
 &\leq \eps+ \mP \Big( e^{-\lambda_i^\pn S}\Big\vert Z_{i,2}^\pn (S)-\chi_i^{\infty,m} (S)  \Big\vert\geq \frac{\weps}{2},{\tilde{A}^\pn_i(T,m)}\Big)+\mP\Big(|e^{-\lambda^\pn_i S}-e^{-\lambda_i S}| \chi_i^{\infty,m}(S)\geq \frac{\weps}{2}\Big),\\
 &\leq \eps+ \mP \Big( \Big\vert Z_{i,2}^\pn (S)-\chi_i^{\infty,m} (S)  \Big\vert\geq \frac{\weps}{2e^{-\lambda_i S/2}},{\tilde{A}^\pn_i(T,m)}\Big)+\frac{2|e^{-\lambda^\pn_i S}-e^{-\lambda_i S}|}{\weps} \E[\chi_i^{\infty,m}(S)]\label{term_amajorer}.
\end{align}
According to~\eqref{def_chim}, we directly deduce by upper bounding $\chi_{i,0}^\infty$ and $Z_{i-1}^\infty(t_i)$ by $m$, that for all $s\in(0,S)$,
\begin{align}
    \E[\chi^{\infty,m}_i(s)]\leq m\left(1+\frac{\mu_{i-1}\alpha_{i-1}}{\olambda_{i-1}}e^{\olambda_{i-1}S}\right) +\int_0^s \lambda_i \E[\chi^{\infty,m}_i(u)]du,
\end{align}
which implies with Gronwall's inequality $\E[\chi^{\infty,m}_i(s)]\leq C:= m\left(1+\frac{\mu_{i-1}\alpha_{i-1}}{\olambda_{i-1}}e^{\olambda_{i-1}S}\right)e^{\lambda_i S}$ for all $s\in(0,S)$. The last term of~\eqref{term_amajorer} thus converges to $0$ when $n\to 0$.

To deal with the second term of~\eqref{term_amajorer}, notice that, in view of the definitions~\eqref{def_Z_2} and~\eqref{def_chim}, both processes have been defined with the same Poisson point measures, in such way that, on $\tilde{A}^\pn_{i}(T,m)$, they are equals as soon as the immigration terms are equals, i.e. if 
\begin{align}
\int_{0}^{s} \int_{\mathbb{R}^{+}} &\1_{\left\{\theta \leq \alpha_{i-1} \mu_{i-1}^\pn Z_{i-1}^\pn(t_i^\pn+s-)\right\}}Q_{i-1}^m(ds,d\theta)\\
&=\1_{\{Z^\infty_{i-1}(t_i)\leq  m\}}\int_{0}^{s} \int_{\mathbb{R}^{+}} \1_{\left\{\theta \leq \alpha_{i-1} \mu_{i-1} Z_{i-1}^{\infty}(t_i)e^{\olambda_{i-1}s-}\right\}}Q_{i-1}^m(ds,d\theta),
\end{align}
for all $s\in [0,S]$, and if there is the same number of births.
Taking $\weps<2e^{-\lambda_i S/2}$, we thus deduce that 
\begin{align}
   &\mP \Big( \Big\vert Z_{i,2}^\pn (S)-\chi_i^{\infty,m} (S)  \Big\vert\geq \frac{\weps}{2e^{-\lambda_i S/2}},{\tilde{A}^\pn_i(T,m)}\Big) \\
   &\leq \mP \Big(\exists s\in[0,S],  Z_{i,2}^\pn (s)\neq\chi_i^{\infty,m} (s)  \Big|{\tilde{A}^\pn_i(T,m)}\Big)\\
   &\leq 1-\exp\left(\int_0^S\alpha_{i-1}\E\Big[|\mu_{i-1}^\pn Z_{i-1}^\pn(t_i^\pn+s)-\mu_{i-1} Z_{i-1}^{\infty}(t_i)e^{\olambda_{i-1}s}|\Big|{\tilde{A}^\pn_i(T,m)}\Big]ds\right)\\
   & \quad +1-\exp\left(\int_0^S(\alpha_i-\alpha_i^\pn)\E[\chi^{\infty,m}_i(s)]ds\right),
\end{align}
where the last line is obtained by noticing that as long as the immigration terms are equals, and since the two processes start with the same initial condition on $\tilde{A}_i^\pn (T,m)$, $Z^{\pn}_{i,2}(s)$ is a.s. bounded by $\chi^{\infty,m}_i(s)$ such that the difference between the intensities of both birth terms is a.s. upper bounded by $(\alpha_i-\alpha_i^\pn)\chi^{\infty,m}_i(s)$. And thus, with the bound $C$ given above,
\begin{align}
   &\mP \Big( \Big\vert Z_{i,2}^\pn (S)-\chi_i^{\infty,m} (S)  \Big\vert\geq \frac{\weps}{2e^{-\lambda_i S/2}},{\tilde{A}^\pn_i(T,m)}\Big) \label{eq_majterm2}\\
   &\leq 1-\exp\left(\alpha_{i-1}\E\Big[\int_0^S|\mu_{i-1}^\pn Z_{i-1}^\pn(t_i^\pn+s)-\mu_{i-1} Z_{i-1}^{\infty}(t_i)e^{\olambda_{i-1}s}|ds\Big|{\tilde{A}^\pn_i(T,m)}\Big]\right)+1-e^{CS\alpha_i\mu_i^\pn}. 
\end{align}
Then, on the event $A^\pn_{i-1}(\eps_0)$ (see Definition~\eqref{def_Ain}), we have for any $s \in [0,S]$,
\begin{align}
   \left| Z_{i-1}^\infty \Big(t_{i-1}+\frac{\ell_{i-1}}{\olambda_{i-1} }-\theta_{i-1}\frac{\log \log n}{\log n}+\frac{s}{\log n} \Big)- \frac{Z_{i-1}^\pn (\tin+s)}{n^{\ell_{i-1}} e^{\olambda_{i-1}s}}\right| \leq \eps_0.
\end{align}
In addition, since $Z_{i-1}^\infty$ is a polynomial function, there exists a constant $C_1>0$ such that for any $s \in [0,S]$, 
\begin{align}
     \Big\vert Z_{i-1}^\infty \Big(t_{i-1}+\frac{\ell_{i-1}}{\olambda_{i-1} }-\theta_{i-1}\frac{\log \log n}{\log n}+\frac{s}{\log n} \Big) -Z_{i-1}^\infty ( t_i) \Big\vert \leq C_1 \Big\vert\theta_{i-1}\frac{\log \log n}{\log n}-\frac{s}{\log n} \Big\vert.
\end{align}
The two previous equations combined give 
\begin{align}
\label{eq_combined}
   \left|  \frac{Z_{i-1}^\pn (\tin+s)}{n^{\ell_{i-1}} e^{\olambda_{i-1}s}}- Z_{i-1}^\infty (t_i)\right|\leq  \eps_0+C_1\Big\vert\theta_{i-1}\frac{\log \log n}{\log n}-\frac{s}{\log n} \Big\vert.
\end{align}
Using this equation and doing similar computations to those in \eqref{Eq: variation finie calcul intermediaire}, we obtain, on $A^\pn_{i-1}(\eps_0)$,
\begin{align}
  \int_0^S \Big\vert&\mu_{i-1}^\pn Z^\pn_{i-1}(\tin+s)-\mu_{i-1}Z_{i-1}^\infty (t_i) e^{\olambda_{i-1} s}   \Big\vert ds \\
  &= \mu_{i-1}\int_0^S \Big\vert\frac{\mu_{i-1}^\pn n^{\ell_{i-1}}}{\mu_{i-1}} \frac{Z^\pn_{i-1}(\tin+s)}{n^{\ell_{i-1}e^{\olambda_{i-1} s}}}-Z_{i-1}^\infty (t_i)\Big\vert e^{\olambda_{i-1} s}    ds \\
  &\leq \mu_{i-1}\int_0^S \bigg[\frac{\mu_{i-1}^\pn n^{\ell_{i-1}}}{\mu_{i-1}} \Big( \eps_0+C_1 \Big( \theta_{i-1} \frac{\log \log n}{\log n}+\frac{S}{\log n}\Big) \Big)+\Big\vert\frac{\mu_{i-1}^\pn n^{\ell_{i-1}}}{\mu_{i-1}} -1 \Big\vert Z_{i-1}^\infty (t_i)\bigg] e^{\olambda_{i-1} s}    ds\\
  &\leq \frac{\mu_{i-1}e^{\olambda_{i-1} S}}{\olambda_{i-1}}\bigg[\frac{\mu_{i-1}^\pn n^{\ell_{i-1}}}{\mu_{i-1}} \left(  \eps_0+C_1 \Big( \theta_{i-1} \frac{\log \log n}{\log n}+\frac{S}{\log n}\Big) \right) +  \Big\vert\frac{\mu_{i-1}^\pn n^{\ell_{i-1}}}{\mu_{i-1}} -1 \Big\vert  Z_{i-1}^\infty (t_i)  \bigg].
\end{align}
Taking the conditional expectation in both sides, we obtain
\begin{align}
  \E\Big[\int_0^S \Big\vert&\mu_{i-1}^\pn Z^\pn_{i-1}(\tin+s)e^{-\lambda_i^\pn s}-\mu_{i-1}Z_{i-1}^\infty (t_i) e^{-(\lambda_i-\olambda_{i-1}) s}   \Big\vert ds\Big|{\tilde{A}^\pn_i(T,m)}\Big] \\
  & \leq \frac{\mu_{i-1}e^{\olambda_{i-1} S}}{\olambda_{i-1}}\bigg[\frac{\mu_{i-1}^\pn n^{\ell_{i-1}}}{\mu_{i-1}} \left(  \eps_0+C_1 \Big( \theta_{i-1} \frac{\log \log n}{\log n}+\frac{S}{\log n}\Big) \right) +  \Big\vert\frac{\mu_{i-1}^\pn n^{\ell_{i-1}}}{\mu_{i-1}} -1 \Big\vert m \bigg]\\
  &\quad \underset{n\to \infty}{\longrightarrow} \frac{\mu_{i-1}e^{\olambda_{i-1} S}}{\olambda_{i-1}}\eps_0.
\end{align}
Now, by setting $\eps_0$ small enough such that $1-\exp(2\alpha_{i-1}\frac{\mu_{i-1}e^{\olambda_{i-1} S}}{\olambda_{i-1}}\eps_0)\leq \eps$, and combining the previous computations with~\eqref{eq_majterm2}, we deduce that when $n$ is sufficiently large
\begin{align}
   \mP \Big( \Big\vert Z_{i,2}^\pn (S)-\chi_i^{\infty,m} (S)  \Big\vert\geq \frac{\weps}{2e^{-\lambda_i S/2}},{\tilde{A}^\pn_i(T,m)}\Big) \leq 2\eps.
\end{align}
In other words, the second term of~\eqref{term_amajorer} converges to $0$, and consequently the term \eqref{Eq: Z i S} converges to $0$ when $n\to\infty$.

By combining the different results collected in this Section, we have proven that 
\begin{align}
    \mP \Big( \sup_{t \in [T_1,T_2]} \Bigg \vert \frac{Z_i^\pn ((t_i+t) \log n)}{n^{\lambda_i t} (\log n)^{\lambda_i \theta_i}}-Z_i^\infty \Bigg\vert \geq \weps\Big) \underset{n \to \infty}{\longrightarrow}0,
\end{align}
with 
\begin{align}
    Z_i^\infty=\lim_{t\to \infty}
\chi^\infty_i(t)e^{-\lambda_i t}<\infty  \text{ a.s.}
\end{align}
which is exactly the first part of the inductive assumption detailed in Lemma~\ref{lem: first part of inductive ass}.
\end{proof}
It remains to deal with the process in the time interval $[0,T_1)$. In other words, we prove
\begin{lemma}[Inductive assumption for $i$, $t<T_1$]\label{lem: second part of inductive ass}
Let $i\geq 1$ and  $\overline{\lambda}_i=\lambda_i> \overline{\lambda}_{i-1}$. If $i\geq 2$, assume also that the inductive assumption~\ref{ass: induction} holds for $i-1$. Then  for any $0<T_1$ with $T_1>t_i$, and for any $\weps>0$,
\begin{align}
    \mP \Big( \sup_{t \in [0,T_1)} \Bigg \vert \frac{Z_i^\pn (t \log n)}{n^{\lambda_i (T_1-t_i)} (\log n)^{\lambda_i \theta_i+1}} \Bigg\vert \geq \weps\Big) \underset{n \to \infty}{\longrightarrow}0.
\end{align}  
\end{lemma}

\begin{proof}
    We will use different techniques to obtain the result depending whether $t\log n\geq t_1^\pn$ or $t\log n < t_1^\pn$, since the definition of the process is noticeably different in these two cases. 
    
Firstly, for $t\log n \geq t_1^\pn$, we can use the martingale defined in Lemma~\ref{prop_martingale} to have
\begin{align}
    \frac{Z_i^\pn (t \log n)}{n^{\lambda_i (T_1-t_i)} (\log n)^{\lambda_i \theta_i+1}}&=\frac{Z_{i,2}^\pn (\theta_i \log \log n +(t-t_i)\log n)}{n^{\lambda_i (T_1-t_i)} (\log n)^{\lambda_i \theta_i+1}}\\
    &=\frac{n^{\lambda^\pn_i (T_1-t_i)} (\log n)^{\lambda^\pn_i \theta_i}}{n^{\lambda_i (t-t_i)} (\log n)^{\lambda_i \theta_i+1}}\Bigg[Z^\pn_i(\tin)+M_{i,2}^\pn\big(\theta_i\log\log n+(t-t_i)\log n\big)\\
    &\hspace{3cm}+ \int_{0 }^{\theta_i\log\log n+(t-t_i)\log n} \alpha_{i-1} \mu_{i-1}^\pn Z_{i-1}^\pn(\tin+s) e^{-\lambda_i^\pn s}ds  \Bigg].
\end{align}
Arguing as in the proof of lemma~\ref{lem: first part of inductive ass} to obtain~\eqref{eq_termmartingale} and~\eqref{eq_termfinitevariation} (with $S=0$), we deduce for $n$ sufficiently large
\begin{align}
    \mP &\Big( \sup_{t \in [t_1^\pn/ \log n,T_1)} \Bigg \vert \frac{Z_i^\pn (t \log n)}{n^{\lambda_i (T_1-t_i)} (\log n)^{\lambda_i \theta_i+1}} \Bigg\vert \geq 3\weps\Big)\\
    & \leq \mathbb{P} \Bigg( \sup_{t \in [t_1^\pn/ \log n,T_1)} \bigg\vert  M_{i,2}^\pn(\theta_i\log\log n+(t-t_i)\log n)\bigg\vert \geq \weps \log n  \Bigg) \\
    & \qquad + \mathbb{P} \Bigg( \int_{0 }^{\theta_i\log\log n+(T_1-t_i)\log n} \alpha_{i-1} \mu_{i-1}^\pn Z_{i-1}^\pn(\tin+s) e^{-\lambda_i^\pn s}ds \geq \weps \log n  \Bigg) \\
    &\qquad + \mP\left(Z_i^\pn(t_i^\pn)\geq \weps \log n \right)\\
    &\leq \mP\left(Z_i^\pn(t_i^\pn)\geq \weps \log n \right)+ 2\eps +\frac{C e^{ (\olambda_i-\lambda_{0})T}}{\widetilde{\varepsilon}^2(\log n)^2(1-\varepsilon)^2} \\
    &\qquad +\mP\left(2 \alpha_{i-1} \mu_{i-1} \Big[Z_{i-1}^{\infty}\Big( \frac{\ell_{i-1}}{\olambda_{i-1}}+T_1-t_i\Big) +\weps \Big]   \frac{2}{\lambda_i -\olambda_{i-1}}\geq \weps \log n\right)\underset{n\to\infty}{\longrightarrow} 2\eps.\label{eq:conv larger than ti}
\end{align}
The limit is a consequence of the fact that $Z_i^\infty(t)$ is a.s. finite for each $t\geq 0$, and $(Z_i^\pn(t_i^\pn))_{n\geq 0}$ converges in probability to a finite r.v. according to Lemma~\ref{lemma_coninitiale}. 

Secondly, when $t\log n< t_i^\pn$, recall that $Z_i^\pn(t\log n)=\sum_{k=1}^{K_{i-1,1}^\pn(t\log n)}Y_{i,k}^\pn(t\log n -T_{i-1,k}^\pn)$. Under the event $E_i^\pn(T)$, $(t\log n-T_{i-1,k}^\pn)$ is a.s. smaller than $T$, by definition of this event. Moreover, if we define the following pure birth processes $(\tilde{Y}_{i,k}(t))_{t\geq 0}$ such that 
\begin{align}
    \tilde{Y}_{i,k}(t)=1+\int_{0}^{t}\int_{\mathbb{R}^{+}} \1_{\left\{\theta \leq \alpha_i \tilde{Y}_{i,k}(s^{-})\right\}}Q_{i,k}^{b}(ds,d\theta),
\end{align}
we have for all $k,n\in \N$,
\begin{align}
    Y_{i,k}^\pn(t\log n -T_{i-1,k}^\pn)\1_{\{t\log n\geq T_{i-1,k}^\pn\}}\leq \tilde{Y}_{i,k}(T) \text{ a.s.}
\end{align}
Thus under $E_i^\pn(T)$, for all $t\leq t_i^\pn/\log n$,
\begin{align}
    \frac{Z_i^\pn (t \log n)}{n^{\lambda_i (T_1-t_i)} (\log n)^{\lambda_i \theta_i+1}}\leq \frac{1}{\log n}\sum_{k=1}^{K_{i-1,1}^\pn(t_i^\pn)}\tilde{Y}_{i,k}(T).
\end{align}
In addition with the previous computations that give the equation~\eqref{Eq: Second term}, we deduce that
\begin{align}
    \mP& \bigg( \sup_{t \in [0,t_1^\pn/\log n)} \Bigg \vert \frac{Z_i^\pn (t \log n)}{n^{\lambda_i (T_1-t_i)} (\log n)^{\lambda_i \theta_i+1}} \Bigg\vert \geq \weps\bigg)\\
    &\leq \mP\big((E_{i}^\pn)^c\big)+\mP\Big(E_i^\pn(T) \cap \big\{ K_{i-1,1}^\pn(\tin ) \neq K_{i-1}^\infty(0) \big\}\Big)+\mP\bigg( \sum_{k=1}^{K_{i-1}^\infty(0)}\tilde{Y}_{i,k}(T)\geq \weps\log n \bigg)\underset{n\to\infty}{\longrightarrow} 0,
\end{align}
where the limit to $0$ is true according to lemma~\ref{Lem: no early mutant}, Equation~\eqref{Eq: Second term} and because $\sum_{k=1}^{K_{i-1}^\infty(0)}\tilde{Y}_{i,k}(T)<\infty$ a.s.. Combining with the limit obtained in~\eqref{eq:conv larger than ti}, we end the proof of Lemma~\ref{lem: second part of inductive ass}.
\end{proof}

Lemma~\ref{lem: first part of inductive ass} and~\ref{lem: second part of inductive ass} are enough to deduce the inductive assumption for $i$, in the case where $\lambda_i> \olambda_{i-1}$. In particular, we show that in this case the explicit limiting random variable is $\hat{Z}^\infty_{i}:= Z_i^\infty$ (defined in Lemma~\ref{lemma_convBDPI}) and the limiting polynomial function is $P_i(t):=1$ for all $t\geq 0$. 

\subsubsection{Deleterious and neutral cases}
In the neutral and deleterious cases, the scenario are significantly different, as already observed in~\cite{brouard2025genetic}. In the neutral case, all mutational lineages count to obtain the final limit. In the deleterious case, only the final mutational lineages have to be taken into account. Moreover, in both cases, the stochasticity in the limit is inherited from the stochasticity of the previous type $i-1$ and martingale techniques will be sufficient to prove the induction assumption as soon as we exclude the set $E_{i}^\pn(T)$. Although the results are similar to the ones in~\cite{brouard2025genetic}, we have chosen to set them out in detail below, firstly because the precise definition of the processes differs slightly, secondly to explain how to overcome the difficulty that the expected value of the limits is infinite once a selective mutation has occurred, and finally because the new techniques we developed simplify the proofs.\\ 

We start by proving a lemma similar to the Lemma~\ref{lem: first part of inductive ass} in the neutral case. Adapting Lemma~\ref{lem: second part of inductive ass} is straightforward and follows the same reasoning so that we will not detail it. 
\begin{lemma}[Neutral case]\label{lem:neutral case}
    Let $i\geq 1$ and  $\lambda_i= \overline{\lambda}_{i-1}$. If $i\geq 2$, assume also that the inductive assumption~\ref{ass: induction} holds for $i-1$. Then  for any $0<T_1<T_2$, and for any $\weps>0$,
\begin{align}
    \mP \Big( \sup_{t \in [T_1,T_2]} \Bigg \vert \frac{Z_i^\pn ((t_i+t) \log n)}{n^{\olambda_{i} t} (\log n)^{\olambda_{i} \theta_i}}-\alpha_{i-1}\mu_{i-1}\hat{Z}_{i-1}^\infty\int_0^t P_{i-1}\left(\frac{\ell_{i-1}}{\olambda_{i-1}}+s\right)ds \Bigg\vert \geq \weps\Big) \underset{n \to \infty}{\longrightarrow}0.
\end{align}
\end{lemma}
Notice that $Z^\infty_i(t+t_i):=\alpha_{i-1}\mu_{i-1}\hat{Z}_{i-1}^\infty\int_0^t P_{i-1}\left(\frac{\ell_{i-1}}{\olambda_{i-1}}+s\right)ds$ has the form expected in the inductive assumption, that is, 
\begin{align}
    \hat{Z}^\infty_i:=\alpha_{i-1}\mu_{i-1}\hat{Z}^\infty_{i-1}<\infty \text{ a.s. and } P_i(t):=\int_0^{t}P_{i-1}\left(\frac{\ell_{i-1}}{\olambda_{i-1}}+s\right)ds,
\end{align} 
which is a polynomial function.

\begin{proof}
    In this neutral case, recall that $\lambda_i=\olambda_{i-1}=\olambda_{i}$, $\theta_i=\theta_{i-1}+\frac{1}{\olambda_{i}}$ and thus $t_i^\pn=t_i\log n-\theta_{i-1}\log \log n$. The proof relies directly on a decomposition using the martingale given in Lemma~\ref{prop_martingale}, i.e.
    \begin{align}
       & \frac{Z_i^\pn((t_i+t)\log n)}{n^{\olambda_{i} t} (\log n)^{\olambda_{i} \theta_i}}=\frac{Z_{i,2}^\pn (\theta_{i-1} \log \log n +t\log n)}{n^{\olambda_i t} (\log n)^{\olambda_i \theta_i}}\\
    &=\frac{n^{\lambda^\pn_i t} (\log n)^{\lambda^\pn_i \theta_{i-1}}}{n^{\olambda_i t} (\log n)^{\olambda_i \theta_i}}\Bigg[Z^\pn_i(\tin)+M_{i,2}^\pn\big(\theta_{i-1}\log\log n+t\log n\big)\\
    &\hspace{3cm}+ \int_{0 }^{\theta_{i-1}\log\log n+t\log n} \alpha_{i-1} \mu_{i-1}^\pn Z_{i-1}^\pn(\tin+s) e^{-\lambda_i^\pn s}ds  \Bigg].
    \end{align}
    Since $\lambda_i^\pn= \olambda_i-\alpha_i\mu_i^\pn$, we have that $
        \frac{n^{\lambda^\pn_i t} (\log n)^{\lambda^\pn_i \theta_{i-1}}}{n^{\olambda_i t} (\log n)^{\olambda_i \theta_i}}\leq \frac{1}{\log n}.
    $
    Hence, we have
    \begin{align}
       &\mP \Big( \sup_{t \in [T_1,T_2]} \Bigg \vert \frac{Z_i^\pn ((t_i+t) \log n)}{n^{\olambda_{i} t} (\log n)^{\olambda_{i} \theta_i}}-Z^\infty_i(t+t_i) \Bigg\vert \geq 3\weps\Big)\\
       &\leq \mP \Big( Z^\pn_i(\tin)\geq \weps \log n \Big)+ \mP \Big( \sup_{t \in [T_1,T_2]} \Big \vert M_{i,2}^\pn\big(\theta_{i-1}\log\log n+t\log n\big)\Big\vert \geq \weps \log n \Big)\label{eq: neutral case: easy terms}\\
       &+\mP \Big( \sup_{t \in [T_1,T_2]} \Bigg \vert \frac{n^{\lambda^\pn_i t} (\log n)^{\lambda^\pn_i \theta_{i-1}}}{n^{\olambda_i t} (\log n)^{\olambda_i \theta_i}} \\
       & \hspace{3cm}\times \int\displaylimits_{0 }^{\theta_{i-1}\log\log n+t\log n} \alpha_{i-1} \mu_{i-1}^\pn Z_{i-1}^\pn(\tin+s) e^{-\lambda_i^\pn s}ds -Z^\infty_i(t+t_i)\Bigg\vert \geq \weps\Big).\label{eq:neutral case: term int}
    \end{align}
    According to Lemma~\ref{lemma_coninitiale}, the first term of~\eqref{eq: neutral case: easy terms} converges to $0$ when $n$ grows to $\infty$, since $\chi^\infty_{i,0}$ is finite a.s.. For the second term, we follow a reasoning similar to the one used in the proof of Lemma~\ref{lem: first part of inductive ass} to deal with the term~\eqref{Eq: martingale part}. Since $\olambda_{i-1}=\lambda_i$ in this case, we can find a constant $C>0$ such that
    \begin{align}
      \mP \Big( \sup_{t \in [T_1,T_2]}& \Big \vert M_{i,2}^\pn\big(\theta_{i-1}\log\log n+t\log n\big)\Big\vert \geq \weps \log n \Big)\\
      &\leq \eps+\frac{C}{\weps^2(\log n)^{2}}\int_0^{\theta_{i-1}\log \log n +T_2\log n}e^{-(2\lambda_i^\pn-\lambda_i)s}ds.  
    \end{align}
    Now $2\lambda_i^\pn-\lambda_i\geq \lambda_i/2>0$ as soon as $n$ is large enough, thus
    \begin{align}
      \mP \Big( \sup_{t \in [T_1,T_2]}& \Big \vert M_{i,2}^\pn\big(\theta_{i-1}\log\log n+t\log n\big)\Big\vert \geq \weps \log n \Big)\leq \eps+\frac{C}{\weps^2(\log n)^{2}} \underset{n\to \infty}{\longrightarrow} \eps.
    \end{align}
    To deal with the term~\eqref{eq:neutral case: term int}, we follow the computation used for the term~\eqref{Eq: finite variation}
 in the proof of Lemma~\ref{lem: first part of inductive ass}, using the same event $A_{i-1}^\pn(\weps)$ (defined in~\eqref{def_Ain}). Firstly, notice that   $\frac{n^{\lambda^\pn_i t} (\log n)^{\lambda^\pn_i \theta_{i-1}}}{n^{\olambda_i t} (\log n)^{\olambda_i \theta_i}}$ is equivalent to $\frac{1}{\log n}$ when $n$ is large and that $$t_i^\pn+s=(t_{i-1}+\frac{\ell_{i-1}}{\olambda_{i-1}}-\theta_{i-1}\frac{\log \log n}{\log n}+\frac{s}{\log n})\log n.$$ Recalling the definition of $Z^\infty_i(t+t_i)$, we deduce that, on the event $A_{i-1}^\pn(\weps)$,
 \begin{align}
     &\Bigg|\frac{n^{\lambda^\pn_i t} (\log n)^{\lambda^\pn_i \theta_{i-1}}}{n^{\olambda_i t} (\log n)^{\olambda_i \theta_i}}\int_{0 }^{\theta_{i-1}\log\log n+t\log n}  \mu_{i-1}^\pn Z_{i-1}^\pn(\tin+s) e^{-\lambda_i^\pn s}ds -\frac{Z^\infty_{i}(t+t_i)}{\alpha_{i-1}}\Bigg|\label{eq_maj int neutral case}\\
     &\leq \Bigg|\frac{n^{\lambda^\pn_i t} (\log n)^{\lambda^\pn_i \theta_{i-1}}}{n^{\olambda_i t} (\log n)^{\olambda_i \theta_i}}\int_{0 }^{\theta_{i-1}\log\log n+t\log n}  \frac{\mu_{i-1}^\pn}{n^{-\ell_{i-1}}} \frac{Z_{i-1}^\pn(\tin+s)}{n^{\ell_{i-1}}e^{\olambda_{i-1}s}} e^{(\olambda_{i-1}-\lambda_i^\pn) s}ds \\
     &\hspace{8cm}-\mu_{i-1} \hat{Z}_{i-1}^\infty \int_0^t P_{i-1}\left(\frac{\ell_{i-1}}{\olambda_{i-1}}+s\right)ds\Bigg|\\
      &\leq \frac{1}{\log n}\int_{0 }^{\theta_{i-1}\log\log n+t\log n}  \frac{\mu_{i-1}^\pn}{n^{-\ell_{i-1}}}\weps e^{\alpha_i\mu_i^\pn s}ds \\
       &\; \;+ \hat{Z}_{i-1}^\infty \Bigg|\int_{-\theta_{i-1}\frac{\log \log n}{\log n} }^{t}  \frac{\mu_{i-1}^\pn}{n^{-\ell_{i-1}}} P_{i-1}\left(\frac{\ell_{i-1}}{\olambda_{i-1}}+u\right)  n^{\alpha_i\mu_i^\pn (u-t)}du -\mu_{i-1}  \int_0^t P_{i-1}\left(\frac{\ell_{i-1}}{\olambda_{i-1}}+s\right)ds\Bigg|,
 \end{align}
 with the change of variable $s=u\log n+\theta_{i-1}\log \log n$. Then, recalling that $\mu_{i-1}^\pn n^{\ell_{i-1}}\to\mu_{i-1}$ and $e^{\alpha_i\mu_i^\pn \log n}\to 1$ when $n$ grows to $\infty$, we obtain,
 \begin{align}
     \eqref{eq_maj int neutral case}\leq & \weps + \hat{Z}_{i-1}^\infty \overline{P_{i-1}}\cdot \max_{-\theta_{i-1}\frac{\log \log n}{\log n}\leq u\leq t}\bigg|\frac{\mu_{i-1}^\pn}{n^{-\ell_{i-1}}}  (n^{\alpha_i\mu_i^\pn (u-t)})-\mu_{i-1}\bigg|\cdot \left(t+\frac{\ell_{i-1}}{\olambda_{i-1}}\right)\\
     &+\hat{Z}_{i-1}^\infty\mu_{i-1}\bigg|\int_{-\theta_{i-1}\frac{\log \log n}{\log n} }^{0}  P_{i-1}\left(\frac{\ell_{i-1}}{\olambda_{i-1}}+u\right) du \bigg|,
 \end{align}
 with $\overline{P_{i-1}}=\max_{0\leq s\leq \frac{\ell_{i-1}}{\olambda_{i-1}}+t}|P_{i-1}(s)|$. The r.h.s converges to $0$ a.s. when $n$ grows to $\infty$, which is enough to conclude that the term~\eqref{eq:neutral case: term int} is small when $n$ is large enough, and to end the proof of Lemma~\ref{lem:neutral case}. 
\end{proof}

As mentioned above, Lemma~\ref{lem: second part of inductive ass} can be adapted easily using the same scheme of proof, which then allow us to deduce the inductive assumption~\ref{ass: induction} for $i$ in this neutral case, with $$Z_i^\infty(t)=\alpha_{i-1}\mu_{i-1}\int_{t_i}^{t \vee t_i}Z_{i-1}^\infty(s)ds.$$ 

\medskip
Finally, the case of deleterious mutation can be dealt with by using similar arguments. Consequently, we only state the following lemma without detailing its proof.
\begin{lemma}[Inductive assumption in the deleterious case]
Let $i\geq 1$ and  $\lambda_i< \overline{\lambda}_{i-1}$. If $i\geq 2$, assume also that the inductive assumption~\ref{ass: induction} holds for $i-1$. Then  for any $0<T_1<T_2$, and for any $\weps>0$,
\begin{align}
    \mP \Big( \sup_{t \in [0,T_2]} \Bigg \vert \frac{Z_i^\pn (t \log n)}{d_i^\pn(t,T_1)}-\1_{\{t \geq T_1\}}\frac{\alpha_{i-1}\mu_{i-1}}{\olambda_{i-1}-\lambda_i}\hat{Z}_{i-1}^\infty P_{i-1}\left(t-t_{i-1}\right) \Bigg\vert \geq \weps\Big) \underset{n \to \infty}{\longrightarrow}0,
\end{align}  
with 
\begin{align}
    d^\pn_{i-1}(t,T_1):=\1_{\left\{t \in [0,T_1)\right\}}n^{\overline{\lambda}_{i} (T_1-t_{i})}\log^{\olambda_{i}\theta_{i} +1}(n)+\1_{\left\{t \geq T_1\right\}}n^{\olambda_{i} (t-t_{i})}\log^{\olambda_{i}\theta_{i}}(n),
\end{align}
$\olambda_i=\olambda_{i-1}$ and $\theta_i=\theta_{i-1}$ in this case.
\end{lemma}
Hence, in this deleterious case, we obtain the following parameters at step $i$:
\begin{align}
    \hat{Z}^\infty_{i}:=\frac{\alpha_{i-1}\mu_{i-1}}{\olambda_{i-1}-\lambda_i}\hat{Z}^\infty_{i-1}<\infty \text{ a.s. and } P_i(t):=P_{i-1}\left(\frac{\ell_{i-1}}{\olambda_{i-1}}+t\right), 
\end{align}
such that $Z_i^\infty(t)=\frac{\alpha_{i-1}\mu_{i-1}}{\olambda_{i-1}-\lambda_i}Z_{i-1}^\infty(t)\1_{\{t\geq t_i\}}$.

\subsection{Identification of the limit} \label{Section: Identification limit}

The limit is well identified in the deleterious and neutral cases conditionally to $\hat{Z}^\infty_{i-1}$. 
In the selective case, we have yet to identify the law of the limit. This is the aim of this subsection, where we set $\lambda_i>\olambda_{i-1}$. 

\medskip

To prove the convergence in probability of the sequence of processes $(Z_i^\pn(t),t\geq 0)_{n\in\N}$, we used a specific construction given in Section~\ref{SubSection: Mathematical construction on line}. However, this construction is not well adapted to identify the law of the limit. Thus we will start by giving a second construction that is equal in law. From the uniqueness of the limit in law, it is obvious that whatever the construction is, the sequence will converge in law toward the same limit. 

Let $\rho\geq 0$, we can construct the population $Z_{i}^\pn(\rho,.)$ by induction on $i$ as 
\begin{equation}
    Z^\pn_i(\rho,t):=\left\{
    \begin{aligned}
    &Z^\pn_{i,1}(\rho,t) & \text{ if } t\leq t^\pn_i+\rho\\
     &Z^\pn_{i,1}(\rho,t)+Z^\pn_{i,2}(\rho,t-(t^\pn_i+\rho)) & \text{ if } t\geq t^\pn_i+\rho
    \end{aligned}
    \right.
\end{equation}
with
\begin{align}    &Z_{i,1}^\pn(\rho,t):=\sum_{k=1}^{K_{i-1,1}^\pn\Big(t\wedge (t_i^\pn+\rho)\Big)}Y_{i,k}^\pn \big( t-T_{i-1,k}^\pn\big), \\
\end{align}
and for any $t \geq 0$,
\begin{align}
&Z_{i,2}^\pn(\rho,t):=K^\pn_{i-1,2}(\rho,t)+\int_{0}^{t} \int_{\mathbb{R}^{+}} \1_{\left\{\theta \leq \alpha_i^\pn Z_{i,2}^\pn(\rho,s-)\right\}}Q^b_i(ds,d\theta)\\ 
    & \qquad \qquad \qquad-\int_{0}^{t} \int_{\mathbb{R}^{+}}\1_{\left\{ \theta \leq \beta_i Z_{i,2}^\pn(\rho,s-)\right\}} Q_i^d(ds,d\theta), \\
    &K_{i-1,2}^\pn(\rho,t):=\int_{0}^{t} \int_{\mathbb{R}^{+}} \1_{\left\{\theta \leq \alpha_{i-1} \mu_{i-1}^\pn Z_{i-1}^\pn(t_i^\pn+\rho+s-)\right\}}Q_{i-1}^m(ds,d\theta).
\end{align}
In words, the subpopulation $Z_{i,1}^\pn (\rho, \cdot)$ counts the number of cells in the progeny of all the mutant lineages generated before time $t_i^\pn +\rho$, whereas $Z_{i,2}^\pn (\rho, \cdot)$ represents the time shifted process (by a time $t_i^\pn +\rho$) counting the number of cells of the mutant lineages generated after time $t_i^\pn +\rho$. This is fundamentally different from the construction of Subsection~\ref{SubSection: Mathematical construction on line}, where $Z_{i,2}^\pn(t)$ counts all the individuals alive at time $t$. However, by construction, all processes $(Z_i^\pn(\rho,t))_{t\geq 0}$ for all $\rho\geq 0$ have the same law as the process $(Z_i^\pn(t))_{t\geq 0}$.

\medskip
Recall that we are interested in identifying the law of the limit of
\begin{align}
    \frac{Z_i^\pn(\rho,(t_i+t)\log n)}{n^{\lambda_{i} t}\log^{\lambda_{i}\theta_{i}}(n)}=\frac{Z_{i,1}^\pn(\rho,(t_i+t)\log n)}{n^{\lambda_{i} t}\log^{\lambda_{i}\theta_{i}}(n)}+\frac{Z_{i,2}^\pn(\rho,\theta_{i-1}\log \log n + t\log n-\rho)}{n^{\lambda_{i} t}\log^{\lambda_{i}\theta_{i}}(n)},  \text{ for } t\geq 0.
\end{align}

The first key ingredient is to notice that Lemma~\ref{lemma_coninitiale} can be adapted to obtain the convergence in probability of $K^\pn_{i-1,1}(t_i^\pn+\rho)$ toward $K^\infty_{i-1}(\rho,0)$, where 
\begin{align} 
    K_{i-1}^\infty (\rho,t):= N_{i-1}\left(\frac{\alpha_{i-1}\mu_{i-1}}{\overline{\lambda}_{i-1}}Z_{i-1}^\infty(t_{i})e^{-\overline{\lambda}_{i-1} (t-\rho)}\right), \quad \forall t \geq 0,
\end{align}
and that the time-reversed jumping times of $K^\pn_{i-1,1}(.)$ in $[0,t_i^\pn+\rho]$ converge in probability to those of $K^\infty_{i-1}(\rho,.)$. 

For $n$ sufficiently large, we have that
\begin{align}
    \frac{Z_{i,1}^\pn(\rho,(t_i+t)\log n)}{n^{\lambda_{i} t}\log^{\lambda_{i}\theta_{i}}(n)}&=\sum_{k=1}^{K_{i-1,1}^\pn(t_i^\pn+\rho)}\frac{Y_{i,k}^\pn \left( \theta_{i-1}\log \log n+t\log n-\rho+(t_i^\pn+\rho-T_{i-1,k}^\pn)\right)}{e^{\lambda_i(\theta_{i-1}\log \log n+t\log n-\rho)} e^{\lambda_i\rho}}.
\end{align}
Now, adapting Lemma~\ref{Lem:control primary pop}
or \cite[Lemma 3.1]{brouard2025genetic}, we can prove that there exist r.v. $(W_{i,k},k\geq 1)$  such that for all $K\geq 0$, we can find  $t_K\geq 0$ satisfying
\begin{align}
    \sup_{k\leq K}\mathbb{P}\Big{(} \sup_{t \geq t_K} \Big{\vert} W_{i,k}-e^{-\lambda_{i}^{(n)}t}Y_{i,k}^{(n)}(t)\Big{\vert} \geq \varepsilon\Big{)}  \underset{n \to \infty}{\longrightarrow}0.
\end{align}
With all this in mind and following a proof similar to the one of Lemma~\ref{lemma_coninitiale}, we prove that 
\begin{align} \label{Eq: X i 1 rho}
    \frac{Z_{i,1}^\pn(\rho,(t_i+t)\log n)}{n^{\lambda_{i} t}\log^{\lambda_{i}\theta_{i}}(n)}\underset{n\to \infty}{\longrightarrow} \sum_{k=1}^{K_{i-1}^\infty(\rho,0)}W_{i,k} e^{\lambda_i\Big(T^\infty_{i-1,k}(\rho)-\rho\Big)}=:X_{i,1}(\rho) \text{ in probability}.
\end{align}
Moreover, conditioned on $\{Z^\infty_{i-1}(t_i)>0\}$ and on $\{K^\infty_{i-1}(\rho,0)=k\}$, when the $k$-uplet of jumping times $(T^\infty_{i-1,1}(\rho),\cdots, T^\infty_{i-1,k}(\rho))$ of $K^\infty_{i-1}(\rho,.)$ is randomly mixed, it has the same law has $k$ i.i.d. r.v. distributed as exponential r.v. of parameter $\olambda_{i-1}$. This is a direct consequence of the behavior of the jumping times of $N_{i-1}$; see \cite{renyi1953theory} or \cite[Lemma 9.6]{cheek2018mutation}. Thus let $(\xi_{i,k},k\in \N)$ be iid exponential r.v. of parameter $\olambda_{i-1}$ and $(W_{i,k},k\in \N)$ be iid r.v. distributed as $Ber \Big( \lambda_i/\alpha_i \Big) \otimes Exp \Big( \lambda_i/\alpha_i \Big)$ and independent from the r.v. $(\xi_{i,k},k\in \N)$, then 
\begin{align}
    X_{i,1}(\rho)\overset{law}{=}\sum_{k=1}^{K^\infty_{i-1}(\rho,0)} W_{i,k}e^{\lambda_i(\xi_{i,k}-\rho)}.
\end{align}
Using the Laplace transform of a Poisson distribution we have for any $\theta \in\R$, where $\I$ denotes the imaginary unit,
\begin{align}
    \E[e^{-\I \theta X_{i,1}(\rho)} \vert Z_{i-1}^\infty(t_{i})]= \exp \Big\{ \frac{2 \alpha_{i-1} \mu_{i-1}}{\olambda_{i-1}} Z_{i-1}^\infty(t_{i}) e^{\olambda_{i-1}\rho} \Big(\E[e^{-\I \theta W_{i,1} \exp (\lambda_i (\xi_{i,1}-\rho)) }] -1\Big)\Big\} .
\end{align}
    We denote by $E_\rho:= \E [e^{-\I \theta W_{i,1} \exp (\lambda_i (\xi_{i,1}-\rho))}]$. Then we have
    \begin{align}
    	E_\rho&= \int_0^\infty \olambda_{i-1} e^{-\olambda_{i-1} s} \E [e^{-\I \theta W_{i,1} \exp (\lambda_i (s-\rho))}] ds \\
	&=1 -\frac{\lambda_i}{\alpha_i} + \frac{\lambda_i}{\alpha_i}\int_0^\infty \olambda_{i-1} e^{-\olambda_{i-1} s} \int_0^\infty \frac{\lambda_i}{\alpha_i} e^{-\frac{\lambda_i}{\alpha_i} u } e^{-\I \theta u \exp(\lambda_i(s-\rho))} du ds.
    \end{align} 
    Then, using that the Fourier Transform of a random variable $X \sim Exp(\lambda)$ is given by $\E[e^{-\I \theta X}]=(1-\frac{\I \theta}{\lambda})^{-1}$, we have   
    \begin{align}
    	E_\rho-1&=\frac{\lambda_i}{\alpha_i}\left[-1+\int_0^\infty \olambda_{i-1} e^{-\olambda_{i-1} s} \Big( 1- \frac{\I \alpha_i \theta e^{\lambda_i(s-\rho)}}{\lambda_i}\Big)^{-1} ds\right]\\
	&=\frac{\lambda_i}{\alpha_i}\int_0^\infty \olambda_{i-1} e^{-\olambda_{i-1} s} \frac{\I \frac{\alpha_i}{\lambda_i}\theta e^{\lambda_i(s-\rho)}}{1-\I \frac{\alpha_i}{\lambda_i} \theta e^{\lambda_i(s-\rho)}} ds.
    \end{align}
    By using the change of variable $u=e^{\lambda_i (s-\rho)}$, we obtain 
    \begin{align} 
    	e^{\olambda_{i-1} \rho}(E_\rho-1) =\frac{\lambda_i}{\alpha_i}\int_{e^{-\lambda_i \rho}}^{\infty} \frac{\olambda_{i-1}}{\lambda_i} u^{-\frac{\olambda_{i-1}}{\lambda_i}} \frac{\I \frac{\alpha_i}{\lambda_i}\theta}{1-\I \frac{\alpha_i}{\lambda_i} \theta u} du.
    \end{align}
    Finally, by taking the limit when $\rho$ goes to infinity, and using the continuity of the exponential, we deduce
\begin{align}
    \lim_{\rho\to\infty}\E[e^{-\I \theta X_{i,1}(\rho)} \vert Z_{i-1}^\infty(t_{i})]= \exp \Big\{ \frac{2 \alpha_{i-1} \mu_{i-1}}{\alpha_i} Z_{i-1}^\infty(t_{i}) J(\I)\Big\},\text{ where } J(\I):=\int_{0}^{\infty}  u^{-\frac{\olambda_{i-1}}{\lambda_i}} \frac{\I \frac{\alpha_i}{\lambda_i}\theta}{1-\I \frac{\alpha_i}{\lambda_i} \theta u} du .
\end{align}    
    One can rewrite $J(\I)$ as 
    \begin{align}
    	J(\I)=-(\frac{\alpha_i}{\lambda_i})^2 \theta^2 \int_0^\infty \big( 1+\theta^2 \big(\frac{\alpha_i}{\lambda_i})^2u^2\big)^{-1} u^{1-\frac{\olambda_{i-1}}{\lambda_i}} du+\I \frac{\alpha_i}{\lambda_i} \theta \int_0^\infty \big( 1+\theta^2 \big(\frac{\alpha_i}{\lambda_i})^2u^2\big)^{-1} u^{-\frac{\olambda_{i-1}}{\lambda_i}} du.
    \end{align}
    For $\theta>0$, the imaginary part of $J(\I)$ is equal to, using the change of variables $v=\theta^2 \frac{\alpha_i^2}{\lambda_i^2} u^2$,
    \begin{align}
    Im(J(\I))= \int_0^{\infty} \frac{1}{1+v} \big(\frac{\lambda_i}{\theta \alpha_i}\big)^{-\frac{\olambda_{i-1}}{\lambda_i}}  v^{-\frac{\olambda_{i-1}}{2 \lambda_i}} \frac{dv}{2 \sqrt{v}}.
    \end{align}
    Then by the change of variable $w=\frac{1}{1+v}$, we derive 
    \begin{align}
    	Im(J(\I))&=\frac{1}{2} \Big( \frac{\theta \alpha_i}{\lambda_i} \Big)^{\frac{\olambda_{i-1}}{\lambda_i}} \int_0^1 w^{\frac{1}{2} (\frac{\olambda_{i-1}}{\lambda_i}+1)-1} (1-w)^{-\frac{1}{2} (\frac{\olambda_{i-1}}{\lambda_i}+1)}dw\\
        &=\frac{1}{2 } \Big( \frac{\theta \alpha_i}{\lambda_i}\Big)^{\frac{\olambda_{i-1}}{\lambda_i}} \frac{\pi}{ \cos(\pi \frac{\olambda_{i-1}}{2 \lambda_i})}
    \end{align}
    where we used that the beta function $B(x,y)=\int_0^1t^{x-1}(1-t)^{y-1}dt$ satisfies $B(x,1-x)=\frac{\pi}{\sin(\pi x)}$, applied with $x=\frac{1}{2}-\frac{\olambda_{i-1}}{2 \lambda_i}$. By similar computations, the real part of $J(\I)$ satisfies 
    \begin{align}
    	Re(J(\I))=-\frac{1}{2} \Big( \frac{\theta \alpha_i}{\lambda_i}\Big)^{\frac{\olambda_{i-1}}{\lambda_i}}\frac{\pi}{\sin (\pi \frac{\olambda_{i-1}}{2 \lambda_i})}. 
    \end{align}
    Combining all the computation together we derive 
    \begin{align}
    &\lim_{\rho\to\infty}\E[e^{-\I \theta X_{i,1}(\rho)} \vert Z_{i-1}^\infty(t_{i})]\\
    	&=\exp \Big\{ - \Big( \frac{\alpha_i}{\lambda_i} \Big(\frac{\alpha_{i-1} \mu_{i-1}}{\alpha_i} \frac{\pi}{\sin(\pi\frac{\olambda_{i-1}}{2 \lambda_i})}Z_{i-1}^\infty(t_{i}) \Big)^{\frac{\lambda_i}{\olambda_{i-1}}}\Big)^{\frac{\olambda_{i-1}}{\lambda_i}} \theta^{\frac{\olambda_{i-1}}{\lambda_i}}\Big[1-\I \tan \Big(\pi \frac{\olambda_{i-1}}{2 \lambda_i}\Big)\Big]\Big\}
    \end{align}
    meaning that conditionally on $Z_{i-1}^\infty(t_{i})$, the sequence of r.v.  $(X_{i,1}(\rho))_{\rho\geq 0}$ converges in law to an $\alpha$-stable distribution with parameters $\alpha=\frac{\olambda_{i-1}}{\lambda_i}<1$, $\beta=1$, $\mu=0$, $c=\frac{\alpha_i}{\lambda_i} \Big(\frac{\alpha_{i-1} \mu_{i-1}}{\alpha_i} \frac{\pi}{\sin(\pi\frac{\olambda_{i-1}}{2 \lambda_i})}Z_{i-1}^\infty(t_{i})\Big)^{\frac{\lambda_i}{\olambda_{i-1}}} $.

\medskip 
We now look at the convergence of $\frac{Z_{i,2}^\pn(\rho,\theta_{i-1}\log \log n + t\log n-\rho)}{n^{\lambda_{i} t}\log^{\lambda_{i}\theta_{i}}(n)}$ when $n \to \infty$, for any $\rho \geq 0$, before letting $\rho$ increase to $\infty$. We prove the convergence by adapting the convergence proof of $\frac{Z_{i,2}^\pn (t \log n+\theta_{i-1} \log \log n)}{n^{\lambda_i t} \log ^{\lambda_i \theta_i} (n)}$. We start by considering a slightly different limiting process than $\chi_i^\infty$, having the same dynamic but started with no cell almost surely and with the immigration intensity at time $s$ being $\alpha_{i-1} \mu_{i-1} Z_{i-1}^{\infty}(t_i)e^{\olambda_{i-1}(\rho+s)}$. More precisely, we set for all $t\geq 0$,
\begin{align}
    &\widetilde{\chi}^\infty_i(t):=\widetilde{K}^{\infty}_{i-1,2}(t)+\int_{0}^{t} \int_{\mathbb{R}^{+}} \1_{\left\{\theta \leq \alpha_i \widetilde{\chi}^\infty_i(s-)\right\}}Q^b_i(ds,d\theta)-\int_{0}^{t} \int_{\mathbb{R}^{+}}\1_{\left\{ \theta \leq \beta_i \widetilde{\chi}^\infty_i(s-)\right\}} Q_i^d(ds,d\theta), \\
    &\widetilde{K}^{\infty}_{i-1,2}(t):=\int_{0}^{t} \int_{\mathbb{R}^{+}} \1_{\left\{\theta \leq \alpha_{i-1} \mu_{i-1} Z_{i-1}^{\infty}(t_i)e^{\olambda_{i-1}(\rho+s-)}\right\}}Q_{i-1}^m(ds,d\theta).
\end{align}
\begin{lemma}
    The process $(\widetilde{\chi}^{\infty}_i(t)e^{-\lambda_i t},t\geq 0)$ converges in probability towards an a.s. finite r.v., that we denote by $\widetilde{Z}^\infty_{i}(\rho)$.
\end{lemma}
The proof of this lemma is obtained by adapting the proof of Lemma \ref{lemma_convBDPI}. $\widetilde{Z}_i^\infty(\rho)$ is the large-time asymptotic limit of the natural martingale associated to a branching process with immigration starting with $0$ individual with birth and death rates $\alpha_i$ and $\beta_i$ respectively, and whose instantaneous immigration rate at time $t$ is $\alpha_{i-1} \mu_{i-1} Z_{i-1}^\infty(t_i) e^{\olambda_{i-1} \rho} e^{\olambda_{i-1} t}$.  Moreover we have 
\begin{align}
    \E[ \widetilde{Z}_i^\infty(\rho)\vert Z_{i-1}^\infty(t_i)]= \frac{\alpha_{i-1} \mu_{i-1}}{\lambda_i-\olambda_{i-1}} Z_{i-1}^\infty(t_i) e^{ \olambda_{i-1} \rho},
\end{align}
from \cite[Theorem 3.2 point 3]{cheek2018mutation} or \cite[Section 4.3]{antal2010exact}. We then prove the following lemma by adapting the proof of Lemma \ref{lem: first part of inductive ass}.  
\begin{lemma} \label{Lemma: Z rho 2}
    For any $\rho 
\geq 0$, $0<T_1<T_2$, and $\widetilde{\eps}>0$, 
\begin{align}
    \mP \Big( \sup_{t \in [T_1,T_2]} \Big\vert \frac{Z_{i,2}^\pn(\rho,\theta_{i-1}\log \log n + t\log n-\rho)}{n^{\lambda_{i} t}\log^{\lambda_{i}\theta_{i}}(n)} - e^{-\lambda_i \rho}\widetilde{Z}_{i}^\infty(\rho) \Big\vert \geq \widetilde{\eps}\Big) \longrightarrow 0, \quad \text{ as } n \to \infty. 
\end{align}
\end{lemma}
We have $\E[e^{-\lambda_1 \rho} \widetilde{Z}_{i}^\infty(\rho) \vert Z_{i-1}^\infty(t_i)]=\frac{ \alpha_{i-1} \mu_{i-1} Z_{i-1}^\infty(t_i) e^{\olambda_{i-1} \rho}}{\lambda_i-\olambda_{i-1}} e^{-\lambda_i \rho} \underset{\rho \to 
    \infty}{\longrightarrow} 0$. Consequently, we obtain the convergence in probability of $e^{-\lambda_i \rho} \widetilde{Z}_{i}^\infty (\rho)$ to $0$ when $\rho \to \infty$. 

Now, by combining \eqref{Eq: X i 1 rho} with Lemma \ref{Lemma: Z rho 2}, we derive that for any $0<T_1<T_2$ and $\widetilde{\eps}>0$, we have for any $\rho \geq 0$
\begin{align}
    \mP \Big( \Big \vert \frac{Z_i^\pn(\rho,(t_i+t)\log n)}{n^{\lambda_{i} t}\log^{\lambda_{i}\theta_{i}}(n)}- \Big( X_{i,1}(\rho)+e^{-\lambda_i \rho} \widetilde{Z}_i^\infty \Big)\Big\vert  \geq \widetilde{\eps}\Big) \longrightarrow 0, \quad \text{ as } n \to \infty. 
\end{align}
By uniqueness of the limits (in law), we also obtain that 
\begin{align}
    X_{i,1}(\rho)+e^{-\lambda_i \rho} \widetilde{Z}_i^\infty\overset{law}{=}\lim_{\rho \to \infty} (X_{i,1}(\rho)+e^{-\lambda_i \rho} \widetilde{Z}_i^\infty) \overset{law}{=} Z^\infty_i,
\end{align}
where $Z^\infty_i$ is the limit previously identified in the selective case, see the end of Subsection~\ref{subsec:selective case Z2}.
Conditionally on $Z_{i-1}^\infty(t_i)$, the processes $(X_{i,1}(\rho))_{\rho\geq 0}$ and $(e^{-\lambda_i \rho} \widetilde{Z}_i^\infty(\rho))_{\rho\geq 0}$ are independent. Hence, from their respective limit, we obtain for all $0<T_1<T_2$ and $\widetilde{\eps}>0$ 
\begin{align}
    \mP \Big( \sup_{t \in [T_1,T_2]} \Big\vert \frac{Z_i^\pn((t_i+t)\log n)}{n^{\lambda_{i} t}\log^{\lambda_{i}\theta_{i}}(n)}-Z_i^\infty\Big\vert \geq \widetilde{\eps} \Big) \longrightarrow 0, \quad \text{ as } n \to \infty,
\end{align}
with $Z_i^\infty$, conditionally on $Z_{i-1}^\infty (t_i)$ is an $\alpha-$stable distribution with parameters $\alpha=\frac{\olambda_{i-1}}{\lambda_i}<1$, $\beta=1$, $\mu=0$, $c=\frac{\alpha_i}{\lambda_i} \Big(\frac{\alpha_{i-1} \mu_{i-1}}{\alpha_i} \frac{\pi}{\sin(\pi\frac{\olambda_{i-1}}{2 \lambda_i})}Z_{i-1}^\infty(t_{i})\Big)^{\frac{\lambda_i}{\olambda_{i-1}}} $. Therefore, there exists an $\alpha-$stable random variable $X_i^\infty$ with parameters $\alpha=\frac{\olambda_{i-1}}{\lambda_i}$, $\beta=1$, $\mu=0$, and $c=1$ such that
\begin{align}
    Z_i^\infty\overset{law}{=} C_i( Z_{i-1}^\infty(t_i))^{\frac{\lambda_i}{\olambda_{i-1}}} X_i^\infty,
\end{align}
with $C_i=\frac{\alpha_i}{\lambda_i} \Big(\frac{\alpha_{i-1} \mu_{i-1}}{\alpha_i} \frac{\pi}{\sin\big(\pi\frac{\olambda_{i-1}}{2 \lambda_i}\big)}\Big)^{\frac{\lambda_i}{\olambda_{i-1}}} $.

\medskip
All these ingredients allow us to deduce the main theorem in the case of a path graph.

\section{Convergence proof for a general finite directed graph}

In this section we study the case of any finite directed graph $G=(V,E)$ without any self-loops or multiple edges, and with each vertex belonging to the connected component of the wild-type trait $0 \in V$. The sequence $\big(Z^{(n)}_{v}, v \in V\big)_{n \in \mathbb{N}}$ is mathematically constructed using independent Poisson processes, birth and death branching processes and PPMs. More precisely, each population of trait $v \in V\backslash \{0\}$ is decomposed as the sum of subpopulations indexed by the walks in the graph linking the wild-type to trait $v$, all constructed in a similar fashion as in Section \ref{SubSection: Mathematical construction on line}. An exact definition is stated below in Section \ref{SubSection: Mathematical construction on graph}.

We analyze the asymptotic size of a mutant trait $v$ by applying the result from Section \ref{Section: Convergence line} to each walk $\gamma$ from the wild-type to trait $v$ and by then comparing their typical asymptotic sizes to derive which walks are effectively contributing to the growth of trait $v$. However, three major issues might appear during the comparison. 

First, as we are considering a very general framework for our graph structure, we may have countably infinitely many walks in the sum defining the size of the subpopulation of trait $v$ due to potential cycles in the graph. We show that this apparent problem is easily solved as only a finite number of walks might contribute in the finite time intervals (in the $\log n$ time-scale) at which we are considering our population of trait $v$. In other words, the subpopulation of trait $v$ won't have any cell in the time interval considered from all these countably infinitely many walks excepts for a finite number of them, with high probability; see Lemma \ref{Lemma: Most walks no contribution}. 

Second, two walks who effectively contribute asymptotically might have an initial common part on which selective mutations might be present implying some asymptotic correlations between the contributions of these two walks. Therefore, one should be careful on how to properly write the asymptotic contributions derived from the application of Section \ref{Section: Convergence line} for each of the two walks so that the correlations are taken into account. We solve this problem by introducing a continuous-time \textit{tree of correlations} between the walks from the wild type to the trait $v$; see Definition \ref{Def: tree of correlations}. 

Last but not least, the set of walks which asymptotically contribute effectively might change over time, contrary to the case of neutral and deleterious mutation (see \cite[Definition 2.5]{brouard2025genetic}). Indeed, a walk from $0$ to $v$ which initially confers negligible weight compared to other walks might confers some weight at some point. The typical situation when this scenario happens is when the considered walk is "late" compared to other walks but with a larger growth rate so that at some time point its contribution will catch up with the one of the others, and therefore becomes the dominant walk. This time-dependence of the set of evolutionary pathways raises one mathematical difficulty, as at the typical times where this set changes, defined as crossing times in Definition \ref{Def: crossing times}, the $L^\infty$ convergence is automatically lost. However, as all these crossing times can be identified through variational problems, we can avoid this difficulty by considering time intervals for which these latter crossing times are excluded, see Definition \ref{Def: intervals of convergence}. We also argue in Remark \ref{RemarK post theorem}, that another approach would have been to include these times and considering a $M_1$-convergence in the adapted Skorokhod space instead. 

The rest of section is organized as follow: in Section \ref{SubSection: Mathematical construction on graph} we properly construct our subpopulations on the graph $G$ and in Section \ref{Section: Proof Theorem general} we provide the proof of Theorem \ref{Theorem: general finite graph}.

\subsection{Mathematical construction of the model} \label{SubSection: Mathematical construction on graph}
We now construct properly our subpopulations using Poisson point processes, Poisson processes and birth and death branching processes. As we are considering a general graph, there might be a cycle going back to trait $0$. Therefore, among wild-type individuals, we define the \textit{primary cell population}, denoted by $\big(Z_{(0)}^{(n)}(t)\big)_{t \geq 0}$, as the set of all cells that have no mutants in their ancestry tracing back to the initial cell. This corresponds exactly to $Z_{0}^{(n)}$ in the case of the mono-directional graph. In order to describe our subpopulations, we need first to introduce some notations for the walks in the graph and for the direct neighbors of the vertices of the graph.  

\begin{definition}[Walks and neighbors]
Define the set of all walks in the graph $G=(V,E)$ starting from trait $0$ as $W_0(G)$ and the ones that ends at trait $v \in V$ as $W_0(v)$. For a trait $v \in V$, the set of outward neighbors of $v$ is defined as $N(v):=\{u \in V: (v,u) \in E\}.$ This corresponds to the set of traits to which one of the daughter cells of a cell of trait $v$ may mutate. For a walk $\gamma=(0,\cdots,\gamma(k))\in W_0(V)$, we denote the length of the walk by $\vert \gamma\vert := k$, the last trait $\gamma(k)$ visited by $\gamma$ as $\gamma_{end}:=\gamma(k)$, and the sub-walk that does not include this last trait as $\overset{\leftarrow}{\gamma}:=\left(0,\cdots,\gamma(k-1)\right).$ Introduce the sets of tuples of the walks in $V$ starting from trait $0$, associated with one neighbor of the last trait of $\gamma$, as 
\begin{align}
    &N_{\Gamma}:=\{(\gamma,v): \gamma \in W_0(G), v \in N(\gamma_{end})\}.
\end{align}
\end{definition}
The birth and growth rates of any lineage of a cell of trait $v$ satisfies 
\begin{align}
    &\alpha^{(n)}(v):=\alpha(v)\big(1-\overline{\mu}^{(n)}(v)\big) \quad \text{ with } \quad  \overline{\mu}^{(n)}(v):=\sum_{u \in N(V)} \mu^{(n)}(v,u), \\
    &\lambda^{(n)}(v):=\alpha^{(n)}(v)-\beta(v)=\lambda(v)-\alpha(v)\overline{\mu}^{(n)}(v).
\end{align}
Let $Q_{(0)}^{b}(ds,d\theta)$, $Q_{(0)}^{d}(ds,d\theta)$, $\left(Q_{\gamma}^b(ds,d\theta) \right)_{\gamma\in W_0(G)}$, $\left(Q_{\gamma}^d(ds,d\theta) \right)_{\gamma\in W_0(G)}$, $\left(Q_{(\gamma,v)}^m(ds,d\theta) \right)_{(\gamma,v) \in N_{\Gamma}}$
be independent PPMs with intensity $dsd\theta$, $(N_{(\gamma,v)})_{(\gamma,v) \in N_\Gamma}$ be a sequence of independent Poisson processes of intensity $1$, and
\begin{align}
    &(Y_{(\gamma,v),k}^\pn)_{((\gamma,v),k,n) \in N_\Gamma  \times \N  \times \N},
\end{align}
be birth and death branching processes with rates $\alpha^\pn(v)$ and $\beta(v)$, all starting with one individual at time $0$ almost surely. More precisely, the sequences $(Y_{(\gamma,v),k}^\pn)_{((\gamma,v),k,n) \in N_\Gamma  \times \N  \times \N} $ are constructed as follows. Let $$(Q_{(\gamma,v),k}^{b}(ds,d\theta))_{((\gamma,v),k) \in N_\Gamma \times \N}, (Q_{(\gamma,v),k}^{d}(ds,d\theta))_{((\gamma,v),k) \in N_\Gamma \times \N} $$ be independent PPMs with intensity $dsd\theta$, then for all $(\gamma,v),k,n\in N_\Gamma \times \N \times \N$ and $t\geq 0$,
\begin{align} 
    Y_{(\gamma,v),k}^\pn(t)&:=1+\int_{0}^{t}\int_{\mathbb{R}^{+}} \1_{\left\{\theta \leq \alpha^\pn(v) Y_{(\gamma,v),k}^\pn(s^{-})\right\}}Q_{(\gamma,v),k}^{b}(ds,d\theta)\\
    &-\int_{0}^{t}\int_{\mathbb{R}^{+}}\1_{\left\{\theta \leq \beta(v) Y_{(\gamma,v),k}^\pn(s^{-}) \right\}}Q_{(\gamma,v),k}^{d}(ds,d\theta).
\end{align} 
We also introduce the sequence $(Y_{(\gamma,v),k})_{((\gamma,v), k) \in N_\Gamma \times  \N}$ of i.i.d birth and death branching process with rates $\alpha(v)$ and $\beta(v)$, constructed as 
\begin{align}
    \hspace{1cm}Y_{(\gamma,v),k}(t)&:=1+\int_{0}^{t}\int_{\mathbb{R}^{+}} \1_{\left\{\theta \leq \alpha(v)Y_{(\gamma,v),k}(s^{-})\right\}}Q_{(\gamma,v),k}^{b}(ds,d\theta)\\
    &-\int_{0}^{t}\int_{\mathbb{R}^{+}} \1_{\left\{ \theta \leq \beta(v) Y_{(\gamma,v),k}(s^{-})\right\}} Q_{(\gamma,v),k}^{d}(ds,d\theta).
\end{align}
The subpopulation of primary cells is
\begin{align}
    Z_{(0)}^{(n)}(t)&:=1+\int_{0}^{t}\int_{\mathbb{R}^{+}} \1_{\left\{\theta \leq \alpha^{(n)}(0)Z_{(0)}^{(n)}(s^{-})\right\}}Q_{(0)}^{b}(ds,d\theta)-\int_{0}^{t}\int_{\mathbb{R}^{+}}\1_{\left\{\theta \leq \beta(0)Z_{(0)}^{(n)}(s^{-}) \right\}}Q_{(0)}^{d}(ds,d\theta).
\end{align}
For all $\gamma=(\gamma(0), \cdots, \gamma(\vert \gamma \vert)) \in W_0(G)$, we construct the subpopulation among the cells of trait $\gamma_{end}$ whose ancestry traces back to trait $0$ with mutations occurring exactly along the edges of $\gamma$, denoted by $Z_\gamma^\pn$, in a similar fashion as in Section \ref{SubSection: Mathematical construction on line}, as
\begin{equation}
    Z^\pn_\gamma(t):=\left\{
    \begin{aligned}
    &Z^\pn_{\gamma,1}(t) & \text{ if } t\leq t^\pn(\gamma)\\
     &Z^\pn_{\gamma,2}(t-t^\pn(\gamma)) & \text{ if } t\geq t^\pn(\gamma),
    \end{aligned}
    \right.
\end{equation}
with $t^\pn(\gamma):= t(\gamma) \log n -\theta(\gamma) \log \log n $, $t(\gamma):=\sum_{i=0}^{ \vert \gamma \vert -1} \frac{\ell(\gamma(i), \gamma(i+1))}{\overline{\lambda}_\gamma(i)},$ $\overline{\lambda}_\gamma(i):= \max_{j \leq i} \lambda(\gamma(j))$, $\theta(\gamma):= \sum_{j=0}^{\vert \gamma \vert-1} \frac{1}{\olambda_\gamma(j)} \1_{\{\lambda_\gamma(j+1)=\olambda_{\gamma}(j)\}}$, and with 
\begin{align} 
    &Z_{\gamma,1}^\pn(t):=\sum_{k=1}^{K_{\overset{\leftarrow}{\gamma},1}^\pn(t)}Y_{( \overset{\leftarrow}{\gamma}, \gamma_{end}),k}^\pn \left( t-T_{(\overset{\leftarrow}{\gamma}, \gamma_{end}) ,k}^\pn\right), \\
    &K_{(\overset{\leftarrow}{\gamma}, \gamma_{end}),1}^\pn(t):=N_{(\overset{\leftarrow}{\gamma}, \gamma_{end})} \left( \int_{0}^{t }\alpha(\overset{\leftarrow}{\gamma}_{end})\mu^\pn(\overset{\leftarrow}{\gamma}_{end},\gamma_{end}) Z_{\overset{\leftarrow}{\gamma}}^\pn(s)ds\right), \\
    &\forall k \in \N, \ T_{(\overset{\leftarrow}{\gamma}, \gamma_{end}),k}^\pn:=\inf \left\{ t\geq 0: K_{(\overset{\leftarrow}{\gamma}, \gamma_{end}),1}^\pn(t)\geq k\right\}, \\
\end{align}
and for any $t \geq 0$,
\begin{align}
    &Z_{\gamma,2}^\pn(t):=Z^\pn_\gamma(t^\pn(\gamma))+K^\pn_{(\overset{\leftarrow}{\gamma},\gamma_{end}),2}(t)+\int_{0}^{t} \int_{\mathbb{R}^{+}} \1_{\left\{\theta \leq \alpha^\pn(\gamma_{end}) Z_{\gamma,2}^\pn(s-)\right\}}Q^b_{\gamma}(ds,d\theta)\\ 
    & \qquad \qquad \qquad-\int_{0}^{t} \int_{\mathbb{R}^{+}}\1_{\left\{ \theta \leq \beta(\gamma_{end}) Z_{\gamma,2}^\pn(s-)\right\}} Q_\gamma^d(ds,d\theta), \\
    &K_{(\overset{\leftarrow}{\gamma},\gamma_{end}),2}^\pn(t):=\int_{0}^{t} \int_{\mathbb{R}^{+}} \1_{\left\{\theta \leq \alpha(\overset{\leftarrow}{\gamma}_{end}) \mu^\pn(\overset{\leftarrow}{\gamma}_{end}, \gamma_{end}) Z_{\overset{\leftarrow}{\gamma}}^\pn(t_\gamma^\pn+s-)\right\}}Q_{(\overset{\leftarrow}{\gamma}, \gamma_{end})}^m(ds,d\theta).
\end{align}
The subpopulation of trait $v \in V$ is 
\begin{align}
\label{ModelConstructionZ}
    Z_{v}^{(n)}(t):=Z_{(0)}^{(n)}(t)\1_{\{v=0\}}+\sum_{\gamma\in W_0(v)} Z_{\gamma}^{(n)}(t).
\end{align} 

The large time asymptotic associated to the primary subpopulation, for which we define first the limiting birth and death branching process.
\begin{definition}[Limiting primary cell population]
Let $(Z_{(0)}(t))_{t \in \mathbb{R}^{+}}$ be the birth and death branching process with rates $\alpha(0)$ and $\beta(0)$ respectively, constructed as follows
\begin{align}
\label{def Z(0)}
    Z_{(0)}(t)&=1+\int_{0}^{t}\int_{\mathbb{R}^{+}} \1_{\left\{\theta \leq \alpha(0)Z_{(0)}(s^{-})\right\}}Q_{(0)}^{b}(ds,d\theta)-\int_{0}^{t}\int_{\mathbb{R}^{+}} \1_{\left\{ \theta \leq \beta(0)Z_{(0)}(s^{-})\right\}} Q_{(0)}^{d}(ds,d\theta).
\end{align}
Notice that with this construction, the monotone coupling $$\forall t \geq 0, Z_{(0)}^{(n)}(t)\leq Z_{(0)}(t),\,  a.s.$$ immediately follows. Introduce the almost sure limit of the positive martingale  $\left( e^{-\lambda(0) t}Z_{(0)}(t)\right)_{t \in \mathbb{R}^{+}}$ as 
\begin{align}
\label{W def general finite graph}
    Z_{(0)}^\infty:=\lim_{t \to \infty} e^{-\lambda(0) t}Z_{(0)}(t),
\end{align}
whose law is $Z_{(0)}^\infty\overset{law}{=}Ber\left(\frac{\lambda(0)}{\alpha(0)}\right)\otimes Exp \left( \frac{\lambda(0)}{\alpha(0)}\right),$ see \cite[Section 1.1]{durrett2010evolution}, or \cite[Theorem 1]{durrett2015branching}. 
\end{definition}

\subsection{Proof of Theorem \ref{Theorem: general finite graph}} \label{Section: Proof Theorem general}
Recall Definition \ref{Def: intervals of convergence}. In this section we set $\delta>0$ such that $2 \delta < \max_{0 \leq i \leq N_v^c-1 } \vert t_v^c(i+1)-t_v^c(i) \vert$ and $T> \delta$, such that $(U_v^i(\delta))_{i \leq N_v^c-1}$ and $U_v^{N_v^c}(T)$ consist of non-overlapping intervals. In the following, we will denote them by $(U_v^i)_{i \leq N_v^c}$.

As there are potentially cycles in the graph $G$, and since we write a population as the sum of the contribution from all the mutational pathways from the wild-type, we might have to control an infinite number of subpopulations through an infinite number of mutational pathways generated by the cycles. However, in the next lemma we show that there is no mutant cells of trait $v$ for any time $t(v)+t$ with $t \in U_v^i$ generated for most of the mutational pathways with high probability. More precisely, only a finite number of walks might create cells of trait $v$ during time $t(v)+U_v^i$. 

\begin{lemma}[Only a finite set of walks can contribute]\label{Lem: finite set walks contributing} The set $\{\gamma \in W_0(v): t(\gamma)\leq t_v^c(i+1)\}$ is finite and for any $\eps>0$
\begin{align}
    \mP \Big( \sup_{t \in t(v)+ U_{v}^i}\sum_{\gamma \in W_0(v): t(\gamma) > t_v^c(i+1)} Z_\gamma^\pn (t \log n)=0\Big) \underset{n \to \infty}{\longrightarrow}1. 
\end{align}
\end{lemma}

\begin{proof}
    We start by proving the first claim, i.e. $\{\gamma \in W_0(v): t(\gamma)\leq t_v^c(i+1)\}$ is finite. A simple lower bound for the time $t(\gamma)$ of a walk $\gamma \in W_0(v)$ is $t(\gamma) \geq \vert \gamma \vert \frac{\min_{(u,w) \in E} \ell(u,w)}{\max_{u \in V} \lambda(u)}$. In particular, this implies that any walk $\gamma$ whose length $\vert \gamma \vert$ is strictly larger than $t_v^c(i+1) \frac{\max_{u \in V} \lambda(u)}{\min_{(u,w) \in E} \ell(u,w)}$, automatically satisfies $t(\gamma) > t_v^c$. Therefore, only walks with maximal length $\vert \gamma \vert \leq t_v^c(i+1) \frac{\max_{u \in V} \lambda(u)}{\min_{(u,w) \in E} \ell(u,w)} <\infty$ might be in the set $\{\gamma \in W_0(v): t(\gamma)\leq t_v^c(i+1)\}$, and since we are looking at walks in a finite graph, there is only a finite number of such walks. This proves that $\{\gamma \in W_0(v): t(\gamma)\leq t_v^c(i+1)\}$ is finite. 

    We now prove the second claim. Let $\eps>0$.For any $\gamma \in W_0(v)$ such that $t(\gamma) >t_v^c(i+1)$, we have 
    \begin{align} \label{Eq: Proof Lemma finite set of walks contributing, 1}
        \mP  \Big(\sup_{t \in t(v)+ U_{v}^i}Z_\gamma^\pn (t \log n)=0\Big) \underset{n \to \infty}{\longrightarrow}1,
    \end{align}
since $t(\gamma)> t_v^c(i+1)$, for $n$ large enough we have $t^\pn(\gamma)> t_v^c(i+1) \log n$ and therefore, the claim is derived by an adaptation of the proof of \cite[Lemma 3.6]{brouard2025genetic}. Now we have to prove that this high probability estimates remains true when considering all the walks $\gamma \in W_0(v)$ satisfying $t(\gamma)>t_v^c(i+1)$. Either this set of walks is finite, and the results hold automatically from \eqref{Eq: Proof Lemma finite set of walks contributing, 1}. This situations happens if and only if there is no cycle in the graph involved in the paths from $0$ to $v$ (a consequence from our lower bound estimate on $t(\gamma)$ and the fact that the graph is finite).

Assume now there is at least one cycle involved in the paths from $0$ to $v$. The total number of such cycles is finite, as there are at most a finite number of cycles in the graph. We will exploit the tree of correlations to prove this case. If $d_{out}(G):= \max_{u \in V} \vert \{ (u,w) \in E\} \vert$ is the maximal outward degree in the graph, at time $t(v)+t$, the maximal number of branches in the tree is finite, more precisely at most $d_{out}(G)^k$, with $k:= \lfloor \max_{u \in V} \lambda(u)\frac{t(v)+t}{\min_{(u,w)\in E} \ell(u,w)} \rfloor$. Therefore, for all the branches at time $t_v^c(i+1)$, we can choose a small parameter $\widetilde{\delta}>0$ such that at time $t_v^c(i+1)+\widetilde{\delta}$ the number of branches remains the same, i.e. no branching event happened between time $t_v^c(i+1)$ ant $t_v^c(i+1)+\widetilde{\delta}$. Therefore, we still have a finite number of branches at time $t_v^c(i+1)+\widetilde{\delta}$. Applying a same reasoning as in the proof of \cite[Lemma 3.6]{brouard2025genetic}, we prove that no mutant cells of trait $v$ have been created by these branches at time $t_v^c(i+1)$. Using the tree construction implies the result. 
\end{proof}

As we know now that only at most a finite number of walks in $W_0(v)$ can contribute asymptotically with high probability, we refine our understanding by showing in the next lemma that walks in $W_0(v) \backslash \Gamma_v(i)$ (see Definition \ref{Def: evolutionary pathways}) can't contribute asymptotically in the time interval $t(v)+U_v^i$ with high probability. Heuristically, this comes from the fact that if the contribution from a walk does not have the right asymptotic power of $n$, i.e. $h_v(t)$ (Definition \ref{Def: crossing times}), then it will vanish asymptotically.
\begin{lemma}[Walks without the right power of $n$ are not contributing] \label{Lemma: Most walks no contribution}
For any $\eps>0$, 
    \begin{align}
      \mP \Big( \sup_{t \in U_v^i} \sum_{\gamma \in W_0(v) \backslash \Gamma_v(i)}  \frac{Z_\gamma^\pn ((t(v)+t) \log n)}{n^{h_v(t)} \log^{\widetilde{\lambda}^*_v(t) \widetilde{\theta}_v(t)} n} \geq \eps \Big) \underset{n \to \infty}{\longrightarrow} 0.
    \end{align}
\end{lemma}

\begin{proof}
First, by introducing $\widetilde{\eps}:= \frac{\eps}{ 2\vert \{\gamma \in W_0(v) \backslash \Gamma_v(i): t(\gamma) \leq t_v^c(i+1) \}\vert }$, we have 
\begin{align}
    &\mP \Big( \sup_{t \in U_v^i} \sum_{\gamma \in W_0(v) \backslash \Gamma_v(i)}  \frac{Z_\gamma^\pn ((t(v)+t) \log n)}{n^{h_v(t)} \log^{\widetilde{\lambda}^*_v(t) \widetilde{\theta}_v(t)} n}\geq \eps \Big) \\
    & \hspace{1cm}\leq \mP \Big( \sup_{t \in t(v)+ U_{v}^i }\sum_{\gamma \in W_0(v): t(\gamma) > t_v^c(i+1)} Z_\gamma^\pn (t \log n) \geq 1\Big) \\
    & \hspace{1cm}+\sum_{\gamma \in W_0(v) \backslash \Gamma_v(i): t(\gamma) \leq t_v^c(i+1) }  \mP \Big( \sup_{t \in U_v^i}  \frac{Z_\gamma^\pn ((t(v)+t) \log n)}{n^{h_v(t)} \log^{\widetilde{\lambda}^*_v(t) \widetilde{\theta}_v(t)} n} \geq \widetilde{\eps} \Big).
\end{align}
Let $ \gamma \in W_0(v) \backslash \Gamma_v(i)$ such that $t(\gamma) \leq t_v^c(i+1)$. By an application of the result of Section \ref{Section: Convergence line} to the line consisting of the mutational pathway given by the walk $\gamma$, we obtain 
\begin{align}
    \mP \Big( \sup_{t \in U_v^i}  \frac{Z_\gamma^\pn ((t(v)+t) \log n)}{n^{h_v(t)} \log^{\widetilde{\lambda}^*_v(t) \widetilde{\theta}_v(t)} n} \geq \widetilde{\eps} \Big) \underset{n \to \infty}{\longrightarrow}0,
\end{align}
as $h_\gamma(t)<h_v(t)$ for all $t \in U_v^i$ since $\gamma \notin \Gamma_v(i)$. As $\vert \{\gamma \in W_0(v) \backslash \Gamma_v(i): t(\gamma) \leq t_v^c(i+1) \}\vert<\infty$, we automatically derive 
\begin{align}
    \sum_{\gamma \in W_0(v) \backslash \Gamma_v(i): t(\gamma) \leq t_v^c(i+1) }  \mP \Big( \sup_{t \in U_v^i}  \frac{Z_\gamma^\pn ((t(v)+t) \log n)}{n^{h_v(t)} \log^{\widetilde{\lambda}^*_v(t) \widetilde{\theta}_v(t)} n} \geq \widetilde{\eps} \Big)\underset{n \to \infty}{\longrightarrow}0.
\end{align}
The results follows from an application of Lemma \ref{Lem: finite set walks contributing}.
\end{proof}
Among the walks in $\Gamma_v(i)$, some might not contribute. More precisely, those with a smaller power of $\log n$ than $\lambda^*_v(i) \theta_v(i)$. The next lemma proves this level of precision. 
\begin{lemma}[Walks without the right power of $\log n$ are not contributing] \label{Lem: right power of log n}
For any $\eps>0$
\begin{align}
    \mP \Big( \sup_{t \in U_v^i}  \sum_{\gamma \in \Gamma_v(i) \backslash \Gamma_v^*(i)}  \frac{Z_\gamma^\pn ((t(v)+t) \log n)}{n^{h_v(t)} \log^{\lambda^*_v(i) \theta_v(i)} n} \geq \eps\Big) \underset{n \to \infty}{\longrightarrow}0.
\end{align}
\end{lemma}

\begin{proof}
    The result follows by using that $\vert \Gamma_v(i) \backslash \Gamma_v^*(i) \vert < \infty$ and by applications of the result of Section \ref{Section: Convergence line} to any $\gamma \in \Gamma_v(i) \backslash \Gamma_v^*(i)$ for which we have 
    \begin{align}
            \mP \Big( \sup_{t \in U_v^i} \frac{Z_\gamma^\pn ((t(v)+t) \log n)}{n^{h_v(t)} \log^{\lambda^*_v(i) \theta_v(i)} n} \geq \eps\Big) \underset{n \to \infty}{\longrightarrow}0,
    \end{align}
    as $\olambda(\gamma) \theta(\gamma)< \lambda_v^*(i) \theta_v(i)$. 
\end{proof}
Now we can prove Theorem \ref{Theorem: general finite graph}.  We denote by $\Gamma_v^b(i):=\{\gamma \in W_0(v): t(\gamma) \leq t_v^c(i+1) \}$, and we have 
\begin{align}
    W_0(v):= \Gamma_v^*(i) \cup \big(\Gamma_v(i) \backslash \Gamma_v^*(i) \big)\cup \big(\Gamma_v^b(i) \backslash \Gamma_v(i) \big) \cup  \big(W_0(v) \backslash \Gamma_v^b(i) \big).
\end{align}

We introduce the limiting random process for any $t \in U_v^i$
\begin{align}
    Z_v^\infty (t(v)+t):= \sum_{\gamma \in \Gamma_v^*(i)} Z_\gamma^\infty(t(v)+t),
\end{align}
where $Z_\gamma^\infty (t(v)+t)$ is the limiting random process obtained by an application of the result from Section \ref{Section: Convergence line} to the walk $\gamma$. More precisely, we have  
\begin{align} \label{Eq: conv Z gamma in Gamma v star}
    \mP \Big( \sup_{t \in U_v^i} \Big\vert \frac{Z_\gamma^\pn ( (t(v)+t) \log n)}{n^{h_v(t)} \log^{\lambda^*_v(i) \theta_v(i)} n}- Z_\gamma^\infty(t(v)+t)\Big\vert \geq \frac{\eps}{4 \vert \Gamma_v^*(i)\vert }\Big)  \underset{n \to \infty}{\longrightarrow}0.
\end{align}
Therefore it follows that 
\begin{align}
    &\mP \Big( \sup_{t \in U_v^i} \Big\vert \frac{Z_v^\pn ( (t(v)+t) \log n)}{n^{h_v(t)} \log^{\lambda^*_v(i) \theta_v(i)} n}- Z_v^\infty(t_v+t)\Big\vert \geq \eps\Big) \\
    & \leq \sum_{\gamma \in \Gamma_v^*(i)} \mP \Big( \sup_{t \in U_v^i} \Big\vert \frac{Z_\gamma^\pn ( (t(v)+t) \log n)}{n^{h_v(t)} \log^{\lambda_v^*(i) \theta_v(i)} n}- Z_\gamma^\infty(t(v)+t)\Big\vert \geq \frac{\eps}{4 \vert \Gamma_v^*(i)\vert }\Big) \\
    &+ \mP \Big( \sup_{t \in U_v^i} \sum_{\gamma \in \Gamma_v(i) \backslash \Gamma_v^*(i)} \frac{Z_\gamma^\pn ( (t(v)+t) \log n)}{n^{h_v(t)} \log^{\lambda_v^*(i) \theta_v(i)} n} \geq \frac{\eps}{4}\Big) \\
    & + \mP \Big( \sup_{t \in U_v^i} \sum_{\gamma \in \Gamma_v^b(i) \backslash \Gamma_v(i)} \frac{Z_\gamma^\pn ( (t(v)+t) \log n)}{n^{h_v(t)} \log^{\lambda^*_v(i) \theta_v(i)} n} \geq \frac{\eps}{4}\Big) \\
    &+\mP \Big( \sup_{t \in U_v^i} \sum_{\gamma \in W_0(v) \backslash \Gamma_v^b(i)} Z_\gamma^\pn ( (t(v)+t) \log n)\geq 1\Big) ,
\end{align}
from which we deduce the convergence to $0$ using Lemmas \ref{Lem: finite set walks contributing}, \ref{Lemma: Most walks no contribution}, \ref{Lem: right power of log n}, and \eqref{Eq: conv Z gamma in Gamma v star}.

\section*{Appendix}

\begin{lemma}\label{Lem: indicator quad varia}
Let $(M_t)_{t \geq 0}$ be a square-integrable martingale for the filtration $(\mathcal{F}_t)_{t \geq 0}$ such that $M_0=0$ almost surely. Let $A \in \mathcal{F}_0$ such that $\mP(A)>0$. Then 
\begin{align}
    \frac{\E[\1_A M_t^2]}{\mP(A)}=\E[\langle M \rangle_t \vert A].
\end{align}
\begin{proof}
    By definition $M_t^2-\langle M \rangle_t$ is a martingale for $(\mathcal{F}_t)_{t \geq 0}$. Since $A \in \mathcal{F}_0$ we have 
    \begin{align}
        \E[\1_A (M_t^2-\langle M \rangle_t)]=\E[\1_A M_0^2]=0,
    \end{align}
    as $M_0$ almost surely. Therefore 
    \begin{align}
        \E[\1_A M_t^2]=\E[\1_A \langle M \rangle_t],
    \end{align}
    from which we derive the result by dividing by $\mP(A)$. 
\end{proof}
    
\end{lemma}

\section*{Acknowledgements and Fundings}
The two authors would like to thank the UMPA at ENS de Lyon, as they started this project while being hosted there. The authors would like to thank the Chair "Modélisation Mathématique et Biodiversité" of VEOLIA-Ecole Polytechnique-MNHN-F.X. This research was led with financial support from ITMO Cancer of AVIESAN (Alliance Nationale pour les Sciences de la Vie et de la Santé, National Allicance for Life Sciences Health) within the framework of the Cancer Plan and by the ANR SIFREP (ANR-25-CE40-2326). V.B. was also supported by the EPSRC project EP/X040089/1 entitled “Interplay between geometry and randomness in fitness landscapes for expanding populations".

\section*{Statement on AI use}
No generative AI was used for developing the mathematics of the present paper. Our use of generative AI is for English correctness only.  

\bibliography{bibliography}

@article{durrett2011traveling,
  title={Traveling waves of selective sweeps},
  author={Durrett, Rick and Mayberry, John},
journal={Annals of Applied Probability},
  year={2011}
}

@article{smadi2017effect,
  title={The effect of recurrent mutations on genetic diversity in a large population of varying size},
  author={Smadi, Charline},
  journal={Acta Applicandae Mathematicae},
  volume={149},
  number={1},
  pages={11--51},
  year={2017},
  publisher={Springer}
}

@article{cheek2018mutation,
  title={Mutation frequencies in a birth--death branching process},
  author={Cheek, David and Antal, Tibor},
  journal={The Annals of Applied Probability},
  volume={28},
  number={6},
  pages={3922--3947},
  year={2018},
  publisher={JSTOR}
}

@article{bovier2019crossing,
  title={CROSSING A FITNESS VALLEY AS A METASTABLE TRANSITION IN A STOCHASTIC POPULATION MODEL1},
  author={Bovier, Anton and Coquille, Loren and Smadi, Charline},
  journal={The Annals of Applied Probability},
  volume={29},
  number={6},
  pages={3541--3589},
  year={2019},
  publisher={JSTOR}
}

@article{cheek2020genetic,
  title={Genetic composition of an exponentially growing cell population},
  author={Cheek, David and Antal, Tibor},
  journal={Stochastic Processes and their Applications},
  volume={130},
  number={11},
  pages={6580--6624},
  year={2020},
  publisher={Elsevier}
}

@article{champagnat2021stochastic,
  title={Stochastic analysis of emergence of evolutionary cyclic behavior in population dynamics with transfer},
  author={Champagnat, Nicolas and M{\'e}l{\'e}ard, Sylvie and Tran, Viet Chi},
  journal={The Annals of Applied Probability},
  volume={31},
  number={4},
  pages={1820--1867},
  year={2021},
  publisher={JSTOR}
}

@article{coquille2021stochastic,
  title={Stochastic individual-based models with power law mutation rate on a general finite trait space},
  author={Coquille, Loren and Kraut, Anna and Smadi, Charline},
  journal={Electronic Journal of Probability},
  volume={26},
  pages={1--37},
  year={2021},
  publisher={The Institute of Mathematical Statistics and the Bernoulli Society}
}

@article{blath2021stochastic,
  title={A stochastic adaptive dynamics model for bacterial populations with mutation, dormancy and transfer},
  author={Blath, Jochen and Paul, Tobias and T{\'o}bi{\'a}s, Andr{\'a}s},
  journal={arXiv preprint arXiv:2105.09228},
  year={2021}
}

@article{paul2023canonical,
  title={The canonical equation of adaptive dynamics in individual-based models with power law mutation rates},
  author={Paul, Tobias},
  journal={arXiv preprint arXiv:2309.02148},
  year={2023}
}

@article{gamblin2023bottlenecks,
  title={Bottlenecks can constrain and channel evolutionary paths},
  author={Gamblin, Jasmine and Gandon, Sylvain and Blanquart, Fran{\c{c}}ois and Lambert, Amaury},
  journal={Genetics},
  volume={224},
  number={2},
  pages={iyad001},
  year={2023},
  publisher={Oxford University Press US}
}

@article{brouard2025genetic,
  title={Genetic composition of supercritical branching populations under power law mutation rates},
  author={Brouard, Vianney},
  journal={The Annals of Applied Probability},
  volume={35},
  number={6},
  pages={3717--3772},
  year={2025},
  publisher={Institute of Mathematical Statistics}
}

@article{esser2024general,
  title={A general multi-scale description of metastable adaptive motion across fitness valleys},
  author={Esser, Manuel and Kraut, Anna},
  journal={Journal of Mathematical Biology},
  volume={89},
  number={4},
  pages={46},
  year={2024},
  publisher={Springer}
}

@article{esser2025effective,
  title={Effective growth rates in a periodically changing environment: From mutation to invasion},
  author={Esser, Manuel and Kraut, Anna},
  journal={Stochastic Processes and their Applications},
  pages={104598},
  year={2025},
  publisher={Elsevier}
}

@article{esser2025crossing,
  title={Crossing a fitness valley in a changing environment: With and without pit stop},
  author={Esser, Manuel and Kraut, Anna},
  journal={arXiv preprint arXiv:2503.19766},
  year={2025}
}

@article{costa2026eco,
  title={Eco-evolutionary cycles in a matching type predator-prey interaction},
  author={Costa, Manon and Czuppon, Peter and Forien, Rapha{\"e}l},
  journal={arXiv preprint arXiv:2609.04834},
  year={2026}
}

@article{nicholson2023sequential,
  title={Sequential mutations in exponentially growing populations},
  author={Nicholson, Michael D and Cheek, David and Antal, Tibor},
  journal={PLoS Computational Biology},
  volume={19},
  number={7},
  pages={e1011289},
  year={2023},
  publisher={Public Library of Science San Francisco, CA USA}
}

@article{antal2011exact,
  title={Exact solution of a two-type branching process: models of tumor progression},
  author={Antal, Tibor and Krapivsky, PL},
  journal={Journal of Statistical Mechanics: Theory and Experiment},
  volume={2011},
  number={08},
  pages={P08018},
  year={2011},
  publisher={IOP Publishing}
}

@article{durrett2010evolution,
  title={Evolution of resistance and progression to disease during clonal expansion of cancer},
  author={Durrett, Richard and Moseley, Stephen},
  journal={Theoretical Population Biology},
  volume={77},
  number={1},
  pages={42--48},
  year={2010},
  publisher={Elsevier}
}

@book{durrett2015branching,
  title={Branching process models of cancer},
  author={Durrett, Richard and Durrett, Richard},
  year={2015},
  publisher={Springer}
}

@article{jones2008comparative,
  title={Comparative lesion sequencing provides insights into tumor evolution},
  author={Jones, Si{\^a}n and Chen, Wei-dong and Parmigiani, Giovanni and Diehl, Frank and Beerenwinkel, Niko and Antal, Tibor and Traulsen, Arne and Nowak, Martin A and Siegel, Christopher and Velculescu, Victor E and others},
  journal={Proceedings of the National Academy of Sciences},
  volume={105},
  number={11},
  pages={4283--4288},
  year={2008},
  publisher={National Academy of Sciences}
}

@article{bozic2014timing,
  title={Timing and heterogeneity of mutations associated with drug resistance in metastatic cancers},
  author={Bozic, Ivana and Nowak, Martin A},
  journal={Proceedings of the National Academy of Sciences},
  volume={111},
  number={45},
  pages={15964--15968},
  year={2014},
  publisher={National Academy of Sciences}
}

@article{shreve1991brownian,
  title={Brownian motion and stochastic calculus},
  author={Shreve, Steven E and Karatzas, Ioannis},
  journal={Graduate texts in mathematics},
  volume={113},
  year={1991}
}

@article{zhang2024accumulation,
  title={Accumulation of oncogenic mutations during progression from healthy tissue to cancer},
  author={Zhang, Ruibo and Bozic, Ivana},
  journal={Bulletin of Mathematical Biology},
  volume={86},
  number={12},
  pages={1--33},
  year={2024},
  publisher={Springer}
}

@article{vogelstein2004cancer,
  title={Cancer genes and the pathways they control},
  author={Vogelstein, Bert and Kinzler, Kenneth W},
  journal={Nature medicine},
  volume={10},
  number={8},
  pages={789--799},
  year={2004},
  publisher={Nature Publishing Group US New York}
}

@article{luria1943mutations,
  title={Mutations of bacteria from virus sensitivity to virus resistance},
  author={Luria, Salvador E and Delbr{\"u}ck, Max},
  journal={Genetics},
  volume={28},
  number={6},
  pages={491},
  year={1943}
}

@article{lea1949distribution,
  title={The distribution of the numbers of mutants in bacterial populations},
  author={Lea, Douglas E and Coulson, Charles Alfred},
  journal={Journal of genetics},
  volume={49},
  pages={264--285},
  year={1949},
  publisher={Springer}
}

@article{kendall1960birth,
  title={Birth-and-death processes, and the theory of carcinogenesis},
  author={Kendall, David G},
  journal={Biometrika},
  volume={47},
  number={1/2},
  pages={13--21},
  year={1960},
  publisher={JSTOR}
}

@article{hamon2012statistics,
  title={Statistics for the Luria-Delbr{\"u}ck distribution},
  author={Hamon, Agnes and Ycart, Bernard},
journal={Electronic Journal of Statistics},
  year={2012}
}

@article{keller2015mutant,
  title={Mutant number distribution in an exponentially growing population},
  author={Keller, Peter and Antal, Tibor},
  journal={Journal of Statistical Mechanics: Theory and Experiment},
  volume={2015},
  number={1},
  pages={P01011},
  year={2015},
  publisher={IOP Publishing}
}

@article{kessler2015scaling,
  title={Scaling solution in the large population limit of the general asymmetric stochastic Luria--Delbr{\"u}ck evolution process},
  author={Kessler, David A and Levine, Herbert},
  journal={Journal of statistical physics},
  volume={158},
  number={4},
  pages={783--805},
  year={2015},
  publisher={Springer}
}

@article{kessler2013large,
  title={Large population solution of the stochastic Luria--Delbr{\"u}ck evolution model},
  author={Kessler, David A and Levine, Herbert},
  journal={Proceedings of the National Academy of Sciences},
  volume={110},
  number={29},
  pages={11682--11687},
  year={2013},
  publisher={National Academy of Sciences}
}

@article{mandelbrot1974population,
  title={A population birth-and-mutation process, I: explicit distributions for the number of mutants in an old culture of bacteria},
  author={Mandelbrot, Benoit},
  journal={Journal of applied probability},
  volume={11},
  number={3},
  pages={437--444},
  year={1974},
  publisher={Cambridge University Press}
}

@article{zheng1999progress,
  title={Progress of a half century in the study of the Luria--Delbr{\"u}ck distribution},
  author={Zheng, Qi},
  journal={Mathematical biosciences},
  volume={162},
  number={1-2},
  pages={1--32},
  year={1999},
  publisher={Elsevier}
}

@article{armitage1952statistical,
  title={The statistical theory of bacterial populations subject to mutation},
  author={Armitage, P},
  journal={Journal of the Royal Statistical Society: Series B (Methodological)},
  volume={14},
  number={1},
  pages={1--33},
  year={1952},
  publisher={Wiley Online Library}
}

@article{angerer2010proliferation,
  title={Proliferation model dependence in fluctuation analysis: the neutral case},
  author={Angerer, Wolfgang P},
  journal={Journal of mathematical biology},
  volume={61},
  number={1},
  pages={55--93},
  year={2010},
  publisher={Springer}
}

@article{champagnat2006microscopic,
  title={A microscopic interpretation for adaptive dynamics trait substitution sequence models},
  author={Champagnat, Nicolas},
  journal={Stochastic Processes and their Applications},
  volume={116},
  number={8},
  pages={1127--1160},
  year={2006},
  publisher={Elsevier}
}

@article{champagnat2006unifying,
  title={Unifying evolutionary dynamics: from individual stochastic processes to macroscopic models},
  author={Champagnat, Nicolas and Ferri{\`e}re, R{\'e}gis and M{\'e}l{\'e}ard, Sylvie},
  journal={Theoretical Population Biology},
  volume={69},
  number={3},
  pages={297--321},
  year={2006},
  publisher={Elsevier}
}

@article{boenkost2026logarithmic,
  title={Logarithmic scaling of selective sweep curves: from tents to houses},
  author={Boenkost, Florin and Hermann, Felix and T{\'o}bi{\'a}s, Andr{\'a}s and Wakolbinger, Anton},
  journal={arXiv preprint arXiv:2605.10617},
  year={2026}
}

@article{renyi1953theory,
  title={On the theory of order statistics},
  author={R{\'e}nyi, Alfr{\'e}d},
  journal={Acta Mathematica Hungarica},
  volume={4},
  number={3-4},
  pages={191--231},
  year={1953},
  publisher={Akad{\'e}miai Kiad{\'o}, co-published with Springer Science+ Business Media BV~…}
}

@article{antal2010exact,
  title={Exact solution of a two-type branching process: clone size distribution in cell division kinetics},
  author={Antal, Tibor and Krapivsky, PL},
  journal={Journal of Statistical Mechanics: Theory and Experiment},
  volume={2010},
  number={07},
  pages={P07028},
  year={2010}
}
\bibliographystyle{plain}

\end{document}